\documentclass[11pt,a4paper]{article}
\usepackage[T1]{fontenc}
\usepackage[utf8]{inputenc}
\usepackage{lmodern,microtype}
\usepackage[a4paper,margin=0.92in]{geometry}
\usepackage{amsmath,amssymb,amsthm,mathtools,mathrsfs,bm}
\usepackage{enumitem,booktabs,longtable,array}
\usepackage{xcolor,hyperref}
\usepackage[nameinlink,noabbrev]{cleveref}
\hypersetup{colorlinks=true,linkcolor=blue!55!black,citecolor=blue!55!black,urlcolor=blue!55!black,
 pdftitle={Morse Index and Multiplicity One in One-Parameter Anisotropic Min--Max Theory},pdfauthor={Anonymous manuscript}}
\allowdisplaybreaks
\numberwithin{equation}{section}
\setlist[enumerate]{leftmargin=2em,itemsep=2pt,topsep=4pt}
\newtheorem{theorem}{Theorem}[section]
\newtheorem{proposition}[theorem]{Proposition}
\newtheorem{lemma}[theorem]{Lemma}
\newtheorem{corollary}[theorem]{Corollary}

\theoremstyle{definition}
\newtheorem{definition}[theorem]{Definition}
\newtheorem{remark}[theorem]{Remark}
\newcommand{\R}{\mathbb R}
\newcommand{\dd}{\,\mathrm d}\newcommand{\eps}{\varepsilon}
\newcommand{\Vol}{\operatorname{Vol}}
\newcommand{\dist}{\operatorname{dist}}\newcommand{\spt}{\operatorname{spt}}

\newcommand{\pair}[2]{\left\langle#1,#2\right\rangle}
\newcommand{\calF}{\mathcal F}\newcommand{\bfF}{\mathbf F}
\newcommand{\Fphi}{\mathbf F_{\Phi}}
\newcommand{\Aph}{\mathcal A_{\Phi,h}}\newcommand{\Wphi}{\mathbf W_{\Phi}}
\newcommand{\Wph}{\mathbf W_{\Phi,h}}
\newcommand{\Cacc}{\mathcal C(M)}\newcommand{\tPhi}{\widetilde\Phi}
\newcommand{\EE}{\mathscr E}\newcommand{\GG}{\mathscr G}
\newcommand{\one}{\mathbf 1}
\title{Morse Index and Multiplicity One in One-Parameter Anisotropic Min--Max Theory}
\author{XIAOXIANG JIAO AND WENDUO ZOU}
\date{}
\begin{document}
\maketitle
\begin{abstract}
Let $(M^3,g)$ be a closed  Riemannian three-manifold. We prove that every smooth even elliptic integrand $\Phi$ admits a nonempty smooth closed embedded $\Phi$-minimal surface of  Morse index at most one. For a residual set of smooth  elliptic integrands, we also show that the first anisotropic width is realized by a smooth closed embedded two-sided boundary with multiplicity one and  Morse index exactly one.

Our proof is based on the min--max theory for prescribed
anisotropic mean curvature. We establish compactness theorems
for surfaces of bounded Morse index and develop interpolation
and deformation results that preserve uniform mass-ratio bounds.
We also prove a bumpy integrand theorem and use prescribed
anisotropic mean curvature surfaces to obtain multiplicity one.
Finally, we establish the exact Morse index by ruling out stability
of the surface realizing the first width.
\end{abstract}
\medskip

\tableofcontents

\section{Introduction}
\label{sec:introduction}

The existence of closed minimal hypersurfaces is a basic problem
in geometric analysis. The min--max theory initiated by Almgren
and developed by Pitts \cite{Pit81}, together with the regularity
theory of Schoen and Simon \cite{SS81}, gives the existence of
closed embedded minimal hypersurfaces in closed Riemannian
manifolds of dimensions three through seven. Beyond existence,
a central question is to understand the variational properties
of the hypersurfaces obtained by min--max. In particular, the
Morse index measures the number of independent directions in
which the area can be decreased, while the multiplicity of the
limiting varifold determines how the min--max value is realized
by its support.

In the isotropic setting, Marques and Neves \cite{MN16}
established Morse index upper bounds for min--max minimal
hypersurfaces and studied the relation between index and
multiplicity. The min--max theory for constant and prescribed
mean curvature hypersurfaces developed by Zhou and Zhu
\cite{ZZ19,ZZ20} provided a new way to approach the multiplicity
problem. Using prescribed mean curvature approximations,
Zhou \cite{Zho20} proved the multiplicity one conjecture for
bumpy metrics. Marques and Neves \cite{MN21} subsequently
obtained the exact Morse index of multiplicity-one min--max
minimal hypersurfaces in the generic setting. Li \cite{Li23}
established an improved index upper bound without the
assumption of bumpiness. There is also a parallel approach
through the Allen--Cahn equation, introduced into the
min--max theory by Guaraco \cite{Gua18}. In dimension three,
Chodosh and Mantoulidis \cite{CM20} established multiplicity
one and the expected Morse index for generic metrics in this
setting. These results form an important part of the Morse
theory for the area functional.

In this paper, we study the corresponding questions for
anisotropic surface energies. Throughout the paper, $(M^3,g)$
is a closed Riemannian manifold.
We consider smooth positive even elliptic integrands $\Phi$
on the unit tangent bundle, with the precise assumptions given
in Section~\ref{sec:preliminaries}. The energy of a smooth
surface $\Sigma$ is
\[
\mathbf F_\Phi(\Sigma)
=\int_\Sigma\Phi(x,\nu)\,\dd\mathcal H_g^2.
\]
Its critical points are called $\Phi$-minimal surfaces.
This class of functionals includes the usual area functional
as well as geometric variational problems in Finsler geometry.
In particular, the Holmes--Thompson area of hypersurfaces
in a smooth Finsler manifold with uniformly convex tangent-space
norms is an example of an elliptic parametric surface energy;
see \cite{AT04} and \cite[Theorem~C]{DDL24}.

The study of critical points of anisotropic energies is more
difficult than that of the area functional. For general elliptic
integrands, the usual monotonicity formula for mass ratios is
not available; see \cite{All74}. Also, the classical Allard
regularity theorem \cite{All72} cannot be applied directly to
varifolds with only bounded anisotropic first variation.
The works of Allard \cite{All83,All86} and White \cite{Whi87a}
provide important regularity and compactness tools for elliptic
surface energies. More recently, De Philippis, De Rosa and
Ghiraldin \cite{DDG18} proved a rectifiability theorem for
varifolds with bounded anisotropic first variation under the
atomic condition, and De Rosa and Tione \cite{DT22} studied
the regularity of graphs with bounded anisotropic mean curvature.

De Philippis and De Rosa \cite{DD24} developed an anisotropic
min--max theory in closed three-manifolds and constructed
anisotropic minimal and constant mean curvature surfaces
that are smooth except possibly at one point. De Philippis,
De Rosa and Li \cite{DDL24} extended the theory to higher
dimensions and established the existence of smooth closed
anisotropic minimal surfaces in dimension three, answering a
conjecture of Allard \cite[p.~288]{All83}. Their main new idea
is to obtain a uniform mass-ratio upper bound through the
construction of optimal nested volume-parameterized sweepouts,
building on \cite{CLS22}. In \cite{JZ26}, the authors
extended this construction and the associated regularity theory
to surfaces with prescribed anisotropic mean curvature for
a suitable open and dense class of prescription functions.

Several other aspects of anisotropic min--max theory have been
developed recently. De Rosa and Pigati \cite{DRP25} developed
a phase-transition approach to the anisotropic min--max theory
based on the anisotropic Allen--Cahn equation. De Rosa,
Halavati and Wang \cite{DHW26} established an anisotropic
version of the Meeks--Simon--Yau theorem and developed a
Simon--Smith min--max theory with genus control, together with
removable singularity results under suitable assumptions on
the integrand. De Rosa and Halavati \cite{DH26} proved a Weyl
law for the codimension-one anisotropic volume spectrum and
obtained equidistribution results in the Grassmannian bundle
by varying the anisotropy while keeping the ambient metric
fixed. These results show that the anisotropic min--max theory
is now extending beyond existence to the study of topology
and the distribution of critical surfaces.

There has also been recent progress on the regularity side.
De Philippis and Pigati \cite{DPP26} established
Michael--Simon inequalities for anisotropic energies close
to area. Firester and Tsiamis \cite{FT26} proved such
inequalities for a broad class of anisotropies, including
convex even hypersurface anisotropies. De Rosa, Firester and
Tsiamis \cite{DFT26} obtained an Allard-type regularity
theorem in arbitrary codimension under appropriate structural
conditions on the integrand. We refer to \cite{DR26} for a
recent account of anisotropic existence and regularity theory.
In the present paper, we work with general smooth elliptic
hypersurface integrands and use the uniform mass-ratio control
available from the min--max construction.

The stability and Morse index of anisotropic critical surfaces
have also been studied in several settings. Koiso and Palmer
\cite{KP05} studied the second variation and stability of
surfaces with constant anisotropic mean curvature in Euclidean
space.
Inoue \cite{Ino24} obtained upper and lower bounds for the
Morse index of anisotropic minimal surfaces in $\mathbb R^3$
by studying their Gauss maps. In the min--max setting,
De Rosa and Pigati \cite{DRP25} constructed critical points
of regularized anisotropic Allen--Cahn functionals, studied
their Morse index with respect to these functionals, and
investigated the convergence of solutions with uniformly
bounded Morse index.

Despite these advances,
the Morse index theory for anisotropic min--max minimal
surfaces is still much less developed than its isotropic
counterpart.
Our aim is to establish an index upper bound for arbitrary smooth elliptic integrands and to identify the multiplicity and Morse index of surfaces realizing the first anisotropic width for generic integrands. We write $\operatorname{ind}_\Phi(\Sigma)$ for the  Morse index, our first main result is the following.

\begin{theorem}[Existence with index at most one]
\label{thm:main-arbitrary}
Let $(M^3,g)$ be a closed Riemannian manifold. For every smooth elliptic integrand $\Phi$ there exists a nonzero smooth closed embedded $\Phi$-minimal surface $\Sigma$ such that
\[
\operatorname{ind}_\Phi(\Sigma)\leq1.
\]

\end{theorem}

Let $\EE^\infty$ be the space of smooth even elliptic
integrands endowed with the $C^\infty$ topology.
We say that a property holds for generic integrands if
it holds on a residual subset of $\EE^\infty$.Let $\mathbf W_\Phi$ denote the first anisotropic width, defined using sweepouts from $\varnothing$ to $M$ in Section~\ref{sec:preliminaries}. Our second main result is the following.

\begin{theorem}[Generic multiplicity one and exact index]
\label{thm:main-generic}
Let $(M^3,g)$ be a closed Riemannian manifold. There is a residual set $\GG\subset\EE^\infty$ such that every smooth elliptic integrand $\Phi\in\GG$ has a smooth closed embedded two-sided $\Phi$-minimal boundary $\Gamma=\partial E$ realizing the first anisotropic width with multiplicity one and
\[
\Fphi(\Gamma)=\Wphi,
\qquad
\operatorname{ind}_\Phi(\Gamma)=1.
\]

\end{theorem}

The genericity in Theorem~\ref{thm:main-generic} is with
respect to the integrand rather than the ambient metric,
which is kept fixed. This result is an anisotropic analogue
of the isotropic multiplicity one and Morse index theorems
for the first width.

\medskip
\noindent\textbf{Strategy of the proof.}
We follow the approach of passing from prescribed mean curvature problems to the minimal surface problem, as in \cite{Zho20}. The starting point is the prescribed anisotropic min--max theorem of \cite[Theorem~4.8]{JZ26}, which produces almost embedded boundaries for the functional
\[
\mathcal A_{\Phi,h}(E)=\mathbf F_\Phi(E)-\int_E h\,\dd V_g
\]
from min--max sequences with a uniform mass-ratio upper bound. To use this theorem for Morse index and multiplicity, we need several additional results. The main difficulty is that the estimates and deformations must be carried out without a general monotonicity formula, and the local mass-ratio control cannot be lost in the process.

First, we establish a compactness theorem for anisotropic surfaces with bounded  index, area, and mass ratios. In the isotropic case, the compactness theorem of Sharp \cite{Sha17} and its prescribed mean curvature version in \cite{Zho20} rely on the regularity theory for stable hypersurfaces and the classical Allard theorem. In our setting, the index bound localizes the instability to finitely many points. Away from these points, we use curvature estimates for stable surfaces under the given mass-ratio bound. To extend the limiting surfaces across the remaining points, we prove curvature decay using stability and the mass-ratio bound in dimension two, and then use the removable singularity argument of White \cite{Whi87a}.Thus the compactness argument does not require applying the classical isotropic Allard theorem to a varifold with merely bounded anisotropic first variation.

Second, we establish an interpolation result from the
$L^1$ topology to the $\mathbf F$-topology while preserving
uniform mass-ratio bounds. The optimal nested volume-parameterized
sweepouts used in the anisotropic min--max theory are only
continuous in the $L^1$ topology, whereas the deformation argument
for establishing the Morse index upper bound requires
$\mathbf F$-continuity. Our interpolation result allows us to
obtain $\mathbf F$-continuous min--max sequences with a uniform
mass-ratio bound. We then adapt the deformation arguments of
\cite{MN16,Zho20} to the anisotropic setting while maintaining
mass-ratio control. This yields a Morse index upper bound for
surfaces with prescribed anisotropic mean curvature. Combining
this bound with our compactness theorem as the prescription
tends to zero, we prove Theorem~\ref{thm:main-arbitrary}.

Third, for a fixed prescription $h$, we establish the
nondegeneracy and self-transversality of $h$-APMC surfaces
for generic integrands, keeping the ambient metric fixed.
In particular, self-transversality implies that almost
embedded $h$-APMC surfaces are embedded.Then for integrands in a suitable residual subset of $\EE^\infty$,
we choose an appropriate prescription $h$ and consider a sequence
of surfaces with prescribed anisotropic mean curvature
$\eps_j h$, where $\eps_j\to0$. We show that these surfaces
converge with multiplicity one to a smooth closed embedded
two-sided anisotropic minimal surface realizing the first width.

Finally, to prove that the Morse index is exactly one, we show
that a strictly stable embedded minimal boundary is a strict
local minimizer of the anisotropic energy in the flat topology,
following the approach of \cite{MN21} and using the results of
White \cite{Whi94}. For generic integrands, we have a minimal surface of index zero is strictly stable.
Combining this observation with the local minimality result
and the min--max characterization, we rule out index zero
for the multiplicity-one surface realizing the first width.
This completes the proof of Theorem~\ref{thm:main-generic}.

The paper is organized as follows. Section~\ref{sec:preliminaries} fixes the notation and recalls the prescribed min--max results used here. In Section~\ref{sec:compactness}, we prove the compactness theorems for surfaces of bounded index. Section~\ref{sec:index-deformation} develops the interpolation and deformation arguments and establishes the index upper bound. In Section~\ref{sec:multiplicity}, we prove the multiplicity-one theorem, and Section~\ref{subsec:exact-index} establishes the exact Morse index.In Appendix~A, we record a result of White \cite{Whi87a}
on local foliations by APMC surfaces.
In Appendix~B, we establish nondegeneracy and self-transversality
of APMC surfaces for a fixed prescription mean curvature function and generic integrands.

\vspace{10pt}
\medskip
\noindent\textbf{Acknowledgements.}
Supported by the National Natural Science Foundation of China
(Grant no.~12371055).

\section{Geometric and variational preliminaries}
\label{sec:preliminaries}

Throughout this paper, we fix a smooth closed three-dimensional
Riemannian manifold $(M^3,g)$.This section fixes the geometric conventions, variational functionals, and topologies used throughout the paper.  The sweepout definitions and the prescribed min--max theorem from the companion paper are recalled in Section~\ref{sec:transfer}.

\subsection{Notation and terminology}

For background on geometric measure theory, we refer the reader
to \cite{Sim83}. We use the following notation:
\begin{itemize}[
    leftmargin=1.2em,
    itemsep=2pt,
    parsep=0pt,
    topsep=3pt,
    partopsep=0pt
]

\item $B_r(p)$ denotes the open geodesic ball of radius $r$
centered at $p$.

\item $\operatorname{inj}(M)$ denotes the injectivity radius
of $(M,g)$.

\item $\Vol$, $\dd V_g$, and $\mathcal H_g^k$ denote the
Riemannian volume, the Riemannian volume measure, and the
$k$-dimensional Hausdorff measure, respectively.

\item $d_H$ denotes the Hausdorff distance induced by
the Riemannian distance on $M$.

\item $\operatorname{spt}\mu$ denotes the support of a measure
$\mu$, and $\mu\llcorner E$ denotes its restriction to a
measurable set $E$.

\item $U\Subset V$ denotes that $\overline U$ is compact
and contained in $V$.

\item $E\triangle F$ denotes the symmetric difference of
the sets $E$ and $F$.

\item $UM=UT(M)$ denotes the unit tangent bundle:
\[
UM:=\{(x,\nu)\in TM:|\nu|_g=1\}.
\]

\item $G_2(M)$ denotes the unoriented two-plane bundle:
\[
G_2(M):=\{(x,T):x\in M,\ T\subset T_xM,\ \dim T=2\}.
\]

\item $\Cacc$ denotes the space of Caccioppoli sets in $M$,
identified up to $\mathcal H_g^3$-null sets and endowed
with the $L^1$ topology:
\[
\|\one_E-\one_F\|_{L^1(M)}=\Vol(E\triangle F).
\]

\item $\partial^*E$ and $\nu_E$ denote the reduced boundary
and the outer measure-theoretic unit normal of
$E\in\Cacc$, respectively. Thus
\[
D\one_E=-\nu_E\,\mathcal H_g^2\llcorner\partial^*E.
\]

\item $[E]$ and $\partial[E]$ denote the integral $3$-current
associated with $E\in\Cacc$ and its boundary integral
$2$-current, respectively, both with $\mathbb Z_2$-coefficients.

\item $\mathcal Z_n(M;\mathbb Z_2)$ denotes the space of
mod-$2$ $n$-cycles endowed with the flat topology, and
$\calF$ denotes the flat norm.

\item $\mathcal V_n(U)$ denotes the space of $n$-varifolds
in an open set $U\subset M$.

\item $|K|$ denotes the multiplicity-one rectifiable
varifold associated with a two-rectifiable set $K$
of locally finite $\mathcal H_g^2$-measure.

\item $|\partial E|:=|\partial^*E|$ denotes the boundary
varifold associated with $E\in\Cacc$.

\item $\|V\|$ denotes the weight measure of a varifold $V$.

\item $\Theta^2(\|V\|,x)$, or simply $\Theta(V,x)$, denotes
the two-dimensional density of $\|V\|$ at $x$.

\item $T_xS$ denotes the approximate tangent plane of a
rectifiable set $S$ at $x$, whenever it exists.

\item $\bfF_V$ denotes the varifold $\mathbf F$-metric,
inducing the weak varifold topology on subsets of
bounded mass.

\item $\bfF$ denotes the $\mathbf F$-metric on $\Cacc$,
defined by
\begin{equation}
\bfF(E,F):=\Vol(E\triangle F)
+\bfF_V(|\partial E|,|\partial F|).
\label{eq:pairmetric}
\end{equation}

\end{itemize}

\subsection{Anisotropic energies and derivative conventions}
\label{subsec:anisotropic-derivatives}
We first state all assumptions on the anisotropic integrand and then fix the derivative conventions used in its first variation.

\vspace{5pt}
\noindent Throughout the paper, $\Phi\colon UM\to(0,\infty)$ is smooth and even in the second variable.If $(x,T)\in G_2(M)$, choose either unit normal $\nu_T$ to $T$ and set
\[
\Phi(x,T):=\Phi(x,\nu_T);
\]
this is independent of the choice of $\nu_T$ because $\Phi$ is even. When no confusion arises, we will often switch between these points of view without explicitly acknowledging it.  

By positive homogeneous extension of degree one, we define $\tilde{\Phi}$ on $TM\setminus\{0\}$ via
\begin{equation}
\tilde{\Phi}(x,v):=|v|_g\Phi\!\left(x,\frac{v}{|v|_g}\right),
\qquad (x,v)\in TM\setminus\{0\}.
\end{equation}

\noindent For $w,z\in T_xM$, its vertical Hessian at $(x,v)\in TM\setminus\{0\}$ is the symmetric bilinear form
\[
D_{vv}^2\tPhi(x,v)[w,z]
:=\left.\frac{\partial^2}{\partial s\,\partial t}\right|_{s=t=0}
\tPhi(x,v+sw+tz).
\]
We call $\Phi$ an \emph{elliptic integrand} if
\[
D_{vv}^2\tPhi(x,\nu)[w,w]>0
\]
 for every $(x,\nu)\in UM$ and all $w\neq 0\in\nu^\perp$.
By compactness of $UM$, any smooth elliptic integrand $\Phi$ satisfies the following quantitative bounds: there exists a constant $\lambda\geq 1$ such that
\begin{equation}\tag{$H_\lambda$}\label{eq:elliptic-class}
\lambda^{-1}\leq\Phi\leq\lambda,\quad
\|\Phi\|_{C^3(UM)}\leq\lambda,\quad
\lambda^{-1}|w|_g^2\leq D_{vv}^2\tilde{\Phi}(x,\nu)[w,w]\leq\lambda|w|_g^2
\end{equation}
for all $(x,\nu)\in UM$ and $w\in\nu^\perp$.

\vspace{5pt}
\noindent For a $2$-varifold $V$ and a Borel set $U\subset M$, we define its \textit{$\Phi$-anisotropic energy on $U$} by
\[
\Fphi(V;U):=\int_{G_2(U)}\Phi(x,T)\,\mathrm{d}V(x,T).
\]
We adopt the convention that omitting the second argument $U$ means taking the energy over the whole manifold $M$, i.e., $\Fphi(V):=\Fphi(V;M)$.
For a Caccioppoli set $\Omega\subset M$, we write
$\Fphi(\Omega;U)$ as shorthand for $\Fphi(|\partial\Omega|;U)$,
and for $T\in\mathcal{Z}_n(M;\mathbb{Z}_2)$, we write
$\Fphi(T;U)$ as shorthand for $\Fphi(|T|;U)$.

\vspace{10pt}
\noindent Having defined the anisotropic energy, we  now record its first variation .  If $F_t$ is the flow of a smooth vector field $X$, the \textit{anisotropic first variation along X} is defined by
\[
\delta_\Phi V(X)=\left.\frac{\dd}{\dd t}\right|_{t=0}\Fphi((F_t)_\#V).
\]

\noindent   For $H\geq0$,a varifold $V$ is said to have \emph{$H$-bounded
$\Phi$-first variation} if
\begin{equation}
 |\delta_\Phi V(X)|\leq H\int_U |X|_g\,\dd\|V\|,
 \qquad X\in C_c^1(TM).
 \label{eq:bounded-first-variation}
\end{equation}

\subsection{Anisotropic PMC hypersurfaces}
\label{subsec:anisotropic-pmc}

For $h\in C^\infty(M)$ and a Caccioppoli set $\Omega\in\Cacc$, define
\begin{equation}
\Aph(\Omega)=\Fphi(\partial\Omega)-\int_\Omega h\,\dd V_g.
\label{eq:Aph}
\end{equation}
This is the prescribed-mean-curvature analogue of the functional in
\cite[Section~2.3]{DDL24}.  If $\Sigma=\partial\Omega$ is smooth,
$\nu_\Omega$ is its outer unit normal, and $F_t$ is the flow of a
smooth ambient vector field $X$, its first variation is
\begin{equation}
\left.\frac{\dd}{\dd t}\right|_{t=0}\Aph(F_t(\Omega))
=\int_{\partial\Omega}
\bigl(H_\Phi[\partial\Omega,\nu_\Omega]-h\bigr)
\pair{X}{\nu_\Omega}\,\dd\mathcal H_g^2.
\label{eq:first-Aph}
\end{equation}
Here $H_\Phi[\partial\Omega,\nu_\Omega]$ denotes the anisotropic mean
curvature with respect to the outer unit normal.Consequently,if $\Omega$ is a
critical point of $\Aph$ , then
\[
H_\Phi[\partial\Omega,\nu_\Omega]=h|_{\partial\Omega}.
\]
we call
$\Sigma$ an \emph{$h$-anisotropic prescribed-mean-curvature boundary}
(or an \emph{$h$-APMC boundary}).More generally, we call a smooth immersion $\psi:S\to M$ with unit normal $\nu$ satisfying $H_\Phi[\psi,\nu]=h\circ\psi$
an \emph{$h$-anisotropic prescribed-mean-curvature surface}
(or an \emph{$h$-APMC surface}).
When $h=0$, we use the terminology $\Phi$-minimal.
For an almost embedded boundary $\Sigma=\partial E$, the outer normal means the measure-theoretic outer unit normal on the embedded part, extended on each sheet of the parameter surface. The equation $H_\Phi=h$ is understood with these sheetwise normals, not with a choice of normal to the unoriented varifold.

\vspace{8pt}
We  next recall the following almost‑embedded immersion as introduced in \cite{ZZ19}.

\begin{definition}[Almost embedding]
Let $\phi\colon \Sigma \to M$ be a smooth immersion. We say that $\phi$ is an \emph{almost‑embedding} if, for any $p\in \phi(\Sigma)$ at which $\phi$ fails to be an embedding, there exists a neighborhood $U$ of $p$ such that
\begin{itemize}
    \item[(1)] $\Sigma \cap \phi^{-1}(U)$ decomposes into a disjoint union of finitely many pieces $\Sigma_i$, $i=1,\dots,l$, and $\phi$ restricted to each $\Sigma_i$ is an embedding;
    \item[(2)] for each $i$, every other image $\phi(\Sigma_j)$ with $j\neq i$ lies on one side of $\phi(\Sigma_i)$.
\end{itemize}
\end{definition}

\noindent We identify $\Sigma$ with its image and refer to the image as \emph{almost‑embedded}. Moreover, we let $\mathcal{S}(\Sigma)$ denote the set of points in $\Sigma$ where the immersion fails to be an embedding, and let $\mathcal{R}(\Sigma)$ denote $\Sigma \setminus \mathcal{S}(\Sigma)$.

Let $F:S\to M$ be a smooth immersion, let $N_S$ denote its normal
bundle, and let $\Gamma_c(N_S)$ be the space of smooth sections of
$N_FS$ compactly supported.
For a smooth two-sided $h$-APMC surface $F:S\to M$ with a chosen global
unit normal $\nu$ satisfying $H_\Phi[F,\nu]=h\circ F$, we write
$Q_{\Phi,h}^S(V,W)$ for the second variation of the prescribed
anisotropic functional, regarded as a symmetric bilinear form on
$\Gamma_c(N_S)$. In particular, we may write
$Q_{\Phi,h}^S(u\nu,v\nu)$ for $u,v\in C_c^\infty(S)$.

For a smooth $\Phi$-minimal immersion $F:S\to M$, not necessarily two-sided,
we write $Q_\Phi^S(V,W)$ for the second variation of the anisotropic
energy $\Fphi$, where $V,W\in\Gamma_c(N_S)$.
On a two-sided $\Phi$-minimal immersion, $Q_{\Phi,0}^S=Q_\Phi^S$.

\begin{definition}[Stability]
\label{def:strong-apmc-stability}
Let $U\subset M$ be open.
A smooth two-sided $h$-APMC immersion $F:S\to M$, with chosen unit
normal $\nu$ satisfying $H_\Phi[F,\nu]=h\circ F$, is called
\emph{$h$-stable in $U$} if
\[
Q_{\Phi,h}^S(u\nu,u\nu)\ge0
\qquad\text{for every }u\in C_c^\infty(F^{-1}(U)).
\]

A smooth $\Phi$-minimal immersion $F:S\to M$ is called \emph{stable in $U$} if
\[
Q_\Phi^S(V,V)\ge0
\qquad\text{for every }V\in\Gamma_c(N_S)
\text{ with }\operatorname{spt}V\subset F^{-1}(U).
\]
When $U=M$, we simply say \emph{stable}in both cases.

\end{definition}

\begin{definition}[Morse index]
The \emph{Morse index} of a smooth embedded $\Phi$-minimal surface
$S$ is
\[
\begin{aligned}
\operatorname{ind}_\Phi(\Sigma)
:=\sup\bigl\{\dim L:\;&L\subset\Gamma_c(N_S)
\text{ is a linear subspace},\\
&Q_\Phi^\Sigma(X,X)<0\text{ for every }0\ne X\in L\bigr\}.
\end{aligned}
\]
And stability of a smooth embedded $\Phi$-minimal surface is equivalent to index zero.
\end{definition}

\begin{definition}[Jacobi operator]
\label{def:jacobi-operator}
Let $F:S\to M$ be a smooth two-sided $h$-APMC immersion,
with a smooth unit normal $\nu$ along $F$ satisfying
\[
H_\Phi[F,\nu]=h\circ F.
\]
For $u\in C^\infty(S)$, let
\[
F_t(p)=\exp_{F(p)}(t u(p)\nu(p)),\qquad p\in S,
\]
and choose unit normals $\nu_t$ along $F_t$ smoothly, with
$\nu_0=\nu$.  Define the \emph{jacobi operator} for $S$ by
\begin{equation}
\begin{aligned}
(J_{\Phi,h}^S u)(p)
:=\left.\frac{\dd}{\dd t}\right|_{t=0}
\bigl(H_\Phi[F_t,\nu_t](p)-h(F_t(p))\bigr).
\end{aligned}
\label{eq:jacobi-linearization}
\end{equation}
This defines a linear differential operator
\[
J_{\Phi,h}^S:C^\infty(S)\longrightarrow C^\infty(S),
\qquad u\longmapsto J_{\Phi,h}^S u.
\]
It is the linearization of the APMC equation on $S$.
Differentiating the first variation at an $h$-APMC immersion gives
\[
Q_{\Phi,h}^S(u\nu,v\nu)
=\int_S v J_{\Phi,h}^S u\,\dd\mu_S,
\qquad \dd\mu_S=\dd V_{F^*g},
\]
for smooth compactly supported $u,v$ on $S$, where $\dd\mu_S$
is the area measure on the parameter surface. The terms from differentiating
the normal speed and the area measure vanish because $H_\Phi[F,\nu]-h\circ F=0$.
The symmetry of the second variation gives formal self-adjointness,
and the ellipticity of the normal graph equation gives ellipticity of
$J_{\Phi,h}^S$.

For a $\Phi$-minimal immersion $F:S\to M$,not necessarily two-sided,
 Define  the \emph{jacobi operator} for $S$ by
\[
\mathcal J_\Phi^S:\Gamma^\infty(N_S)
\longrightarrow\Gamma^\infty(N_S)
\]
locally by
\[
\mathcal J_\Phi^S(u\nu)=(J_{\Phi,0}^S u)\nu.
\]
These local definitions agree when $\nu$ is replaced by $-\nu$,
since $\Phi$ is even.
\end{definition}

\begin{definition}[Nondegeneracy and nullity]
\label{def:nondegeneracy}
Let $F:S\to M$ be a smooth two-sided $h$-APMC immersion, with
unit normal $\nu$ satisfying $H_\Phi[F,\nu]=h\circ F$.
Define
\begin{equation}
\operatorname{null}_{\Phi,h}(S)
:=\dim\ker\bigl(J_{\Phi,h}^S:C^\infty(S)\to C^\infty(S)\bigr).
\label{eq:jacobi-nullity}
\end{equation}
We say that $F$ is \emph{nondegenerate} if
$\operatorname{null}_{\Phi,h}(S)=0$. 

For a $\Phi$-minimal immersion $F:S\to M$,
set
\[
\operatorname{null}_\Phi(S):=\dim\ker\mathcal J_\Phi^S,
\]
and call $S$ \emph{nondegenerate} if
$\operatorname{null}_\Phi(S)=0$.
\end{definition}

For a smooth two-sided $h$-stable APMC surface $\Sigma$ in $U$,
 based on the argument of \cite[Lemma~A.5, (A.13)]{DM17} we have:
\begin{equation}
\int_\Sigma |A_\Sigma|^2\zeta^2\,\dd\mathcal H_g^2
\leq C\int_\Sigma
\bigl(|\nabla_\Sigma\zeta|^2+
(1+\|\nabla^g h\|_{C^0(U)})\zeta^2\bigr)
\,\dd\mathcal H_g^2,
\label{eq:pmc-stability-prelim}
\end{equation}
for every $\zeta\in C_c^1(\Sigma\cap U)$, where
$C=C(M,g,\lambda)$ and
$A_\Sigma(Y,Z)=g(\nabla_Y^g\nu,Z)$ is the second fundamental form.
For an immersion, the test functions and integrals are understood
on its parameter surface.

\subsection{Good prescriptions, sweepouts, and the prescribed min--max theorem}
\label{sec:good-local}
\label{sec:transfer}
We recall the following definitions and results from
\cite{JZ26}, where it is shown in Proposition~3.3
that the $\Phi$-good functions  in the following definition form a $C^3$-open and
$C^\infty$-dense subset of $C^\infty(M)$.

\begin{definition}
For a smooth $h$ having $0$ as a regular value, write
$Z(h)=h^{-1}(0)$, $\nu_h=\nabla h/|\nabla h|$, and
$K_{\Phi,h}=H_\Phi[Z(h),\nu_h]$.
A smooth $h$ is $\Phi$-good if it is Morse, $0$ is a regular value, and at every $x\in Z(h)$ with $K_{\Phi,h}(x)=0$ one has
$d(K_{\Phi,h})_x\in T_x^*Z(h)\setminus\{0\}$.
\end{definition}

\noindent We then recall the following maximum principle from \cite[Lemma~3.5]{JZ26}.
\begin{lemma}[Maximum principle for APMC sheets]
\label{lem:apmc-same-orientation}
Let $h\in C^\infty(U)$.  Let $\Sigma_1,\Sigma_2\subset U$ be
connected, smooth, properly embedded h-APMC surfaces without boundary
in $U$, with chosen unit normals $\nu_i$, and suppose that they lie
locally to one side of one another at each intersection point.
If $p\in\Sigma_1\cap\Sigma_2$ and $\nu_1(p)=\nu_2(p)$, then
$\Sigma_1=\Sigma_2$, with the same chosen normals.
\end{lemma}

We next recall the sweepout definitions and the prescribed min--max results of
\cite{JZ26}.

\begin{definition}[Sweepout]
A continuous map $\Omega:[0,1]\to\Cacc$ is called a \emph{sweepout of $M$} if
\begin{enumerate}[label=(\roman*)]
\item $\Omega(0)=\varnothing$ and $\Omega(1)=M$ ;
\item $\Omega$ has no concentration of mass,i.e
\begin{equation}
\lim_{r\downarrow0}\sup_{t\in[0,1]}\sup_{p\in M}
\Fphi(\Omega(t);B_r(p))=0.
\label{eq:no-concentration}
\end{equation}
\end{enumerate}
We denote the collection of all sweepouts by $\Pi(M)$,we then define the $\Wph$-width with respect to $\Phi$ and $h$.
\end{definition}

\begin{definition}[First prescribed width]
For $h\in C^\infty(M)$, define
\begin{equation}
\Wph:=\inf_{\Omega\in\Pi(M)}\sup_{t\in[0,1]}\Aph(\Omega(t)),
\qquad
\Wphi:=\mathbf W_{\Phi,0}.
\label{eq:width}
\end{equation}
\end{definition}

\begin{definition}[Optimal nested volume-parameterized sweepout]
A sweepout $\Omega\in\Pi(M)$ is an \emph{optimal nested volume-parameterized} (ONVP) sweepout for $(\Phi,h)$ if
\begin{enumerate}[label=(\roman*)]
\item \emph{Optimal:}
\[
\sup_{t\in[0,1]}\Aph(\Omega(t))=\Wph;
\]
\item \emph{Nested:}
\[
\Omega(s)\subset\Omega(t)\quad\text{modulo null sets}
\qquad(0\le s\le t\le1);
\]
\item \emph{Volume-parameterized:}
\[
\Vol(\Omega(t))=t\Vol(M),\qquad t\in[0,1].
\]
\end{enumerate}
\end{definition}

\begin{definition}[Mass-ratio bound]
For $V\in\mathcal V_2(M)$ and $r_0>0$, set
\begin{equation}
\operatorname{MR}_{\Phi,r_0}(V)
:=\sup_{p\in M}\sup_{0<r<r_0}
\frac{\mathbf{F}_{\Phi}(V;B_r(p))}{r^2}.
\label{eq:mass-ratio}
\end{equation}
For $E\in\Cacc$, set
\[
\operatorname{MR}_{\Phi,r_0}(E)
:=\operatorname{MR}_{\Phi,r_0}(|\partial E|).
\]
We say that $V$ (respectively $E$) has \emph{mass-ratio bound $C$ below scale $r_0$} if
$\operatorname{MR}_{\Phi,r_0}(V)\le C$ (respectively
$\operatorname{MR}_{\Phi,r_0}(E)\le C$).
\end{definition}

\begin{definition}[Min--max sequences and critical pairs]
\label{def:minmax-families}
A sequence $\{\Omega_i\}\subset\Pi(M)$ is a \emph{min--max sequence} if
\[
\lim_{i\to\infty}\sup_{t\in[0,1]}\Aph(\Omega_i(t))=\Wph.
\]
Its \emph{critical pairs} are the pairs $(E,V)\in\Cacc\times\mathcal V_2(M)$ for which there exist $i_j\to\infty$ and $t_j\in[0,1]$ such that
\[
\Omega_{i_j}(t_j)\to E,
\qquad
|\partial\Omega_{i_j}(t_j)|\rightharpoonup V,
\qquad
\Aph(\Omega_{i_j}(t_j))\to\Wph.
\]
\end{definition}

By Lemma~4.3 of \cite{JZ26}, if $h\in C^\infty(M)$
satisfies $\int_M h\,\dd V_g\geq 0$, then
\[
\Wph>0.
\]
In particular, $\Wphi>0$.

\noindent We recall the ONVP theorem from \cite[Theorem~4.6]{JZ26}.
\begin{theorem}[ONVP sweepouts with controlled mass ratio]
\label{thm:ONVP}
\label{thm:MR-ONVP}
Suppose $h$ is a smooth function,$\Phi$ be an elliptic integrand satisfying
\eqref{eq:elliptic-class}and $\|h\|_{C^0(M)}\le\Lambda$,then there is an ONVP sweepout with
 $\operatorname{MR}_{\Phi,r_0}(E)\leq C$ for any $r_0\in(0,\frac{inj(M)}{2})$,
where $C$ depend only on $M,g,\lambda$ and $\Lambda$.
\end{theorem}

We restate the main min--max theorem of \cite[Theorem~4.8]{JZ26} for convenience.
\begin{theorem}[Anisotropic PMC min--max theorem]
\label{thm:apmc-minmax}
Let $(M^3,g)$ be a closed Riemannian manifold, let $\Phi$ be an elliptic integrand satisfying
\eqref{eq:elliptic-class}, and let $h\in C^\infty(M)$ be $\Phi$-good and satisfy
$\int_M h\,\mathrm{d}V_g\geq 0$. Let $\{\Omega_i\}\subset\Pi(M)$ be a min--max sequence with one common
mass-ratio bound, i.e., there exist $C>0$ and $r_0>0$ such that
\[
\sup_{i\in\mathbb N}\sup_{t\in[0,1]}
\operatorname{MR}_{\Phi,r_0}(\Omega_i(t))
\le C.
\]

Then there exists a critical pair $(\Omega,V)$ of $\{\Omega_i\}$ such that
\[
V=|\Sigma|,
\qquad
\Sigma=\partial\Omega,
\]
where $\Sigma$ is a nontrivial, smooth, closed, almost embedded
surface with prescribed anisotropic mean curvature $h$
with respect to the outward unit normal of $\Omega$.
Moreover,
\[
\mathcal A_{\Phi,h}(\Omega)=\mathbf W_{\Phi,h}.
\]
\end{theorem}

\section{Compactness for surfaces of bounded index}
\label{sec:compactness}
In this section, we establish compactness theorems for surfaces
with prescribed anisotropic mean curvature and anisotropic
minimal surfaces under uniform bounds on the mass ratio and
the Morse index. 
We first introduce a notion of instability for almost embedded
APMC boundaries, following \cite{Zho20}. 
\begin{definition}[$k$-unstability]
\label{def:apmc-k-unstable}
Let $\Sigma=\partial E$ be a smooth closed almost-embedded
$h$-APMC boundary, $k\ge1$, and $\varepsilon\ge0$. Write
$B^k:=\{v\in\mathbb R^k:|v|\le1\}$ and
$B^{\bfF}_\varepsilon(E):=\{E'\in\Cacc:\bfF(E',E)\le\varepsilon\}$.
We say that $\Sigma$ is \emph{$k$-unstable in an
$\varepsilon$-neighborhood} if there exist $c_0\in(0,1)$ and a
smooth family $\{F_v\}_{v\in B^k}\subset\operatorname{Diff}(M)$,
with $F_0=\operatorname{Id}$ and $F_{-v}=F_v^{-1}$, such that,
for every $E'\in B^{\bfF}_{2\varepsilon}(E)$, the function
$v\mapsto\Aph(F_v(E'))$ has a unique maximizer $m(E')$ and
\begin{equation}
\label{eq:weak-unstable-concavity}
 |m(E')|<\frac{c_0}{\sqrt{10}},\qquad
 -c_0^{-1}\operatorname{Id}
 \le D_v^2\bigl[\Aph(F_v(E'))\bigr]
 \le-c_0\operatorname{Id}\quad(v\in B^k).
\end{equation}
Since $E$ is a critical point of $\Aph$,
we have $m(E)=0$.
\end{definition}

\begin{remark}
\label{rem:apmc-k-unstable-open}
For a fixed smooth family $F_v$, the area formula gives
\begin{equation}
\label{eq:weak-unstable-energy-action}
\begin{aligned}
 \Aph(F_v(E'))
 &=\int_{G_2(M)}
 \Phi(F_v(x),dF_v(x)T)J_2(dF_v|_T)\,
 \dd|\partial E'|(x,T)\\
 &\quad-\int_{E'}h(F_v(x))J_3F_v(x)\,\dd V_g(x).
\end{aligned}
\end{equation}
Consequently,
\[
 E_j\xrightarrow{\bfF}E
 \quad\Longrightarrow\quad
 \bigl[v\mapsto\Aph(F_v(E_j))\bigr]
 \longrightarrow
 \bigl[v\mapsto\Aph(F_v(E))\bigr]
 \quad\text{in }C^\infty(B^k).
\]
Thus, if $\Sigma$ is $k$-unstable in a
$0$-neighborhood, then it is $k$-unstable
in an $\varepsilon_*$-neighborhood for some
$\varepsilon_*>0$.
Hereafter, we simply say that $\Sigma$ is
$k$-unstable if it is $k$-unstable in a
$0$-neighborhood.

\end{remark}

\begin{definition}
\label{def:apmc-weak-index}
For a smooth closed almost-embedded $h$-APMC boundary
$\Sigma=\partial E$, define
\begin{equation}
\label{eq:apmc-weak-index}
 \operatorname{index}_{\Phi,h}(\Sigma)
 :=\sup\bigl(\{0\}\cup
 \{k\in\mathbb N:\Sigma\text{ is $k$-unstable in a
 $0$-neighborhood}\}\bigr).
\end{equation}
Thus
\[
 \operatorname{index}_{\Phi,h}(\Sigma)\le I
 \iff
 \Sigma\text{ is not $k$-unstable for any }k\ge I+1.
\]
When $\Phi,h$ are fixed, we also write
$\operatorname{index}(\Sigma):=\operatorname{index}_{\Phi,h}(\Sigma)$.
For $U\subset M$ open, the index in $U$ is defined by requiring
$F_v=\operatorname{Id}$ on $M\setminus U$.  We call $\Sigma$
\emph{weakly stable in $U$} when
$\operatorname{index}_{\Phi,h}(\Sigma;U)=0$.
We remark that this is weaker than $h$-stability in
Definition~\ref{def:strong-apmc-stability}.
\end{definition}

\begin{remark}
\label{rem:weak-index-equals-intrinsic}
For a smooth closed embedded $\Phi$-minimal surface $\Gamma$,
possibly one-sided, we can define the $k$-unstability  of $\Gamma$ as in
Definition~\ref{def:apmc-k-unstable}, replacing the functional
$\Aph$ by $\Fphi$ and considering varifolds in an
$\mathbf F_V$-neighborhood of $|\Gamma|$.
By the same argument as in the proof of
\cite[Proposition~4.3]{MN16}, with the anisotropic second
variation in place of the area second variation, we have
\[
\Gamma\text{ is }k\text{-unstable}
\quad\Longleftrightarrow\quad
\operatorname{ind}_\Phi(\Gamma)\ge k.
\]
\end{remark}

Denote by $\mathcal{P}^{\Phi,h}$ the class of smooth, closed, almost embedded hypersurfaces $\Sigma \subset M$, such that $\Sigma$ is represented as the boundary of some open subset $\Omega \subset M$ (in the sense of currents), and the anisotropic mean curvature of $\Sigma$ with respect to $\Phi$ is $h$,define
\[
\mathcal{P}^{\Phi,h}(\Lambda, I) := \{\Sigma \in \mathcal{P}^{\Phi,h} : \operatorname{Area}(\Sigma) \leq \Lambda,\ \operatorname{index}(\Sigma) \leq I\}.
\]

\begin{theorem}[Finite-index APMC compactness]
\label{thm:finite-index-compactness}
Let $(M^3,g)$ be closed and let $\Phi$ be an elliptic integrand. Suppose
\[
h_j\longrightarrow h_\infty\qquad\text{in }C^\infty(M),
\]
where every $h_j$ is $\Phi$-good, and let
\[
\Sigma_j=\partial\Omega_j\in\mathcal P^{\Phi,h_j}(\Lambda,I).
\]
Assume that for some $r>0$ and $C_0<\infty$,
\begin{equation}
\sup_j\operatorname{MR}_{\Phi,r}(|\Sigma_j|)\le C_0.
\label{eq:compactness-bounds}
\end{equation}
Then, after passing to a subsequence, there exists
$\mathcal Y\subset M$ with $\#\mathcal Y\le I$ such that:
\begin{enumerate}[label=(\roman*)]
\item if $h_\infty$ is $\Phi$-good, then there exists
$\Sigma_\infty\in\mathcal P^{\Phi,h_\infty}(\Lambda,I)$ such that
\[
|\Sigma_j|\rightharpoonup|\Sigma_\infty|,
\qquad
\partial[\Omega_j]\to\partial[\Omega_\infty],
\qquad
d_H(\Sigma_j,\Sigma_\infty)\to0,
\]
and the convergence is locally smooth and graphical on
$\Sigma_\infty\setminus\mathcal Y$;

\item if, in addition, $h_j=h_\infty=h$ and every
$\Sigma\in\mathcal P^{\Phi,h}$ is embedded without
self-touching, then $\mathcal Y$ may be taken to be
empty, and the convergence is smooth and graphical
everywhere with multiplicity one. Moreover, if
$\Sigma_j\ne\Sigma_\infty$ eventually, then
\[
\operatorname{null}_{\Phi,h}(\Sigma_\infty)\ge1.
\]

\item if $h_\infty\equiv0$, then
$|\Sigma_j|\rightharpoonup V$ and
$d_H(\Sigma_j,\spt\|V\|)\to0$, where
$V=\sum_{\alpha=1}^N m_\alpha|S_\alpha|,
m_\alpha\in\mathbb N,$
and $\Sigma_\infty=\spt\|V\|=\bigcup_{\alpha=1}^N S_\alpha$
is a smooth closed embedded $\Phi$-minimal surface
with $\operatorname{ind}_\Phi(\Sigma_\infty)\le I$.
The convergence is locally smooth and graphical on
$\Sigma_\infty\setminus\mathcal Y$.
Moreover, if $m_\alpha=1$ for every $\alpha$, then
$\mathcal Y=\varnothing$, that is, the convergence
is smooth and graphical everywhere.

\end{enumerate}
\end{theorem}
\begin{proof}
\mbox{}\\
\mbox{}\\
\textbf{Part 1:}We first establish the following lemma:

\vspace{6pt}
\begin{lemma}[Localization of instability]
\label{lem:instability-points}
There exists a subsequence of $\{j\}$, which we do not relabel, and for this subsequence there exists $Y\subset M$ with $\#Y\le I$ such that

\[
\forall p\in M\setminus Y\quad
\exists r_p>0,\ j_p\in\mathbb N
\quad\text{with}\quad
\Sigma_j\text{ weakly stable in }B_{r_p}(p)
\quad\forall j\ge j_p.
\]
\end{lemma}

\noindent\textbf{Remark.} The set $Y$ here is a subset of $M$, which is a stronger condition than requiring $Y\subset \Sigma_\infty$.
\begin{proof}
Choose a countable basis of  coordinate balls
$\mathcal B=\{B_m\}_{m=1}^{\infty}$ for $M$. For each $m\in\mathbb N$, set
\[
\begin{aligned}
\mathcal S_m
&:=
\left\{
j\in\mathbb N:
\Sigma_j\ \text{is weakly stable in }B_m
\right\},\\
\mathcal U_m
&:=
\mathbb N\setminus\mathcal S_m .
\end{aligned}
\]
We construct inductively infinite sets
$\mathbb N=J_0\supset J_1\supset J_2\supset\cdots$,
such that for every $m\ge1$,we have
$
J_m\subset \mathcal S_m
$ or $
J_m\subset \mathcal U_m .
$
Indeed, assuming that $J_{m-1}$ has been chosen, since
$
J_{m-1}
=
(J_{m-1}\cap\mathcal S_m)
\cup
(J_{m-1}\cap\mathcal U_m),
$ is infinite,we have at least one of the two sets on the right-hand side is infinite; choose
$J_m$ to be such an infinite set.

\vspace{5pt}
Choose a diagonal subsequence associated with the nested subsequences \(\{J_m\}_{m\ge1}\).
Since the sets \(J_m\) are nested, \(J_{m+1}\subset J_m\), we have
$
j_k\in J_k\subset J_m$
 for every $k\ge m,$
and hence, along the diagonal subsequence $\{\Sigma_{j_k}\}$,
the stability status of $B_m$ is constant for all $k\ge m$. After
relabeling this subsequence again by $\{\Sigma_j\}$, define
\[
\mathcal B_{\mathrm{st}}
:=
\left\{
B_m\in\mathcal B:
\exists\,N_m\ \text{such that}\
\Sigma_j\text{ is weakly stable in }B_m
\ \forall j\ge N_m
\right\},
\]
and set
\[
Y
:=
M\setminus
\bigcup_{B\in\mathcal B_{\mathrm{st}}}B .
\]
Equivalently,
\[
\boxed{
p\in Y
\Longrightarrow
\forall\,B_m\in\mathcal B
\ \text{with }p\in B_m,\
\exists\,N_m
\ \forall j\ge N_m:
\Sigma_j\text{ is not weakly stable in }B_m .
}
\]

We claim that $\#Y\le I$. Suppose this fails. Choose pairwise distinct points
$p_1,\ldots,p_{I+1}\in Y$ and pairwise disjoint open neighborhoods $U_1,\ldots,U_{I+1}$ with $p_\alpha\in U_\alpha$ such that for all sufficiently large $j$,
$\Sigma_j$ is not weakly stable in any of $U_1,\ldots,U_{I+1}$.
But by the same argument as in the proof of \cite[Theorem 2.6, Part 1]{Zho20}(see also \cite[lemma 3.1]{Sha17}) together with the fact that $\operatorname{index}(\Sigma_j)\leq I$, we obtain that for sufficiently large $j$, $\Sigma_j$ is weakly stable in some $U_\alpha$, which yields a contradiction.

\end{proof}

We next establish curvature estimates and compactness results
for weakly stable $h$-APMC boundaries. In the curvature estimate below,
when $U=M$ we interpret $\dist_g(x,\partial U)$ as the fixed scale $r_0$.
\begin{lemma}[Weakly stable curvature estimate]
\label{lem:weak-stable-curvature}
Let $U\subset M$ be open, and let $\Sigma=\partial\Omega$ be a
smooth almost-embedded $h$-APMC boundary, weakly stable in $U$.
Assume
\[
\mathcal H_g^2(\Sigma)\le D,\qquad
\|h\|_{C^2(U)}\le H_2,\qquad
\operatorname{MR}_{\Phi,r_0}(|\Sigma|)\le C_0
\]
for some $r_0>0$ and $C_0<\infty$.  Then
\[
|A_\Sigma(x)|\le\frac{C}{\dist_g(x,\partial U)},
\qquad x\in\Sigma\cap U,
\]
where $C=C(M,g,\lambda,H_2,r_0,C_0)$.
\end{lemma}
\begin{proof}
Suppose that the estimate fails, there exist a sequence of surfaces
$\Sigma_j=\partial\Omega_j$, points $p_j\in\Sigma_j\cap U$,
and scales $r_j=|A_{\Sigma_j}(p_j)|^{-1}\to0$ such that
\[
r_j^{-1}\dist_g(p_j,\partial U)\to\infty.
\]
After passing to a subsequence, we may assume that $p_j\to p\in M$.
Identify $T_{p_j}M$ with $\mathbb R^3$ by orthonormal frames and
rescale using $\Psi_j(y)=\exp_{p_j}(r_jy)$. Set
\[
\widetilde\Sigma_j=\Psi_j^{-1}(\Sigma_j),
\qquad
g_j=r_j^{-2}\Psi_j^*g.
\]
By our choice of $p_j$ and $r_j$, we have
\[
|A_{\widetilde\Sigma_j}^{g_j}(0)|=1,
\qquad
\sup_{\widetilde\Sigma_j\cap B_{R_j}(0)}
|A_{\widetilde\Sigma_j}^{g_j}|\leq 2
\]
for some sequence $R_j\to\infty$. 
The rescaled metrics converge to the Euclidean metric, the integrands
converge to $\Phi(p,\cdot)$  tend to zero
in $C^2$ on each compact sets.Moreover,the mass-ratio bound gives uniform quadratic
area bounds on all fixed balls.

Then the rescaled surfaces
converge locally in $C^2$, with multiplicity, to a smooth weakly stable $\Phi(p,\cdot)$-minimal
surface $\Sigma_\infty$.Strong maximum principle \cite{Ser70} implies $\Sigma_\infty$ is embedded and hence is two-sided.Moreover,
\[
|A_{\Sigma_\infty}(0)|=1,\qquad
\mathcal H^2(\Sigma_\infty\cap B_R(0))\leq C_*R^2
\quad\text{for every }R>0,
\]
where $C_*$ is independent of $R$. Since $\Sigma_\infty$
is embedded and weakly stable, by
Remark~\ref{rem:weak-index-equals-intrinsic},
$\Sigma_\infty$ is stable in the usual sense.
White's Bernstein theorem \cite[Theorem~4.1]{Whi91a}
then implies that $\Sigma_\infty$ is a plane, which
contradicts $|A_{\Sigma_\infty}(0)|=1$.
\end{proof}

\begin{lemma}[Weakly stable compactness]
\label{lem:weak-stable-compactness}
Let $U\subset M$ be open, $\{\Phi_j\}_{j\in\mathbb N}$ be a sequence of elliptic
integrands such that $\Phi_j$ smoothly converge to an elliptic integrand $\Phi_\infty$, and $h_j\to h_\infty$ in $C^\infty(U)$.
Let $\Sigma_j=\partial E_j\subset U$ be smooth almost-embedded
$h_j$-APMC boundaries with respect to $\Phi_j$, weakly stable in $U$.
Assume
\[
\sup_j\mathcal H_g^2(\Sigma_j)<\infty,\qquad
\sup_j\operatorname{MR}_{\Phi_j,r_0}(|\Sigma_j|)<C_0
\]
for some $r_0>0$ and $C_0<\infty$. After passing to a subsequence:
\begin{enumerate}[label=(\roman*)]
\item if $h_\infty$ is $\Phi_\infty$-good, then $\Sigma_j$ converges
locally smoothly in $U$ to a smooth almost-embedded, weakly stable
$h_\infty$-APMC boundary $\Sigma$ with respect to $\Phi_\infty$, with
\[
\Theta(\Sigma,x)=1\quad(x\in\mathcal R(\Sigma)),\qquad
\Theta(\Sigma,x)=2\quad(x\in\mathcal S(\Sigma));
\]
\item if $h_\infty\equiv0$, then $\Sigma_j$ converges locally
smoothly in $U$, with integer multiplicity, to a smooth embedded
$\Phi_\infty$-stable surface $\Sigma$.
\end{enumerate}
\end{lemma}

\begin{proof}
$\Phi$-goodness for $h$ would exclude the  $\Phi$-minimal
components of $\Sigma$. The proof then proceeds as in
\cite[Theorem~3.20]{ZZ20}, with
Lemma~\ref{lem:weak-stable-compactness} replacing
\cite[Theorem~3.6]{ZZ20}.
\end{proof}

\vspace{8pt}

With these preliminary results established, we now return to
the proof of Theorem~\ref{thm:finite-index-compactness}.Let $\{j\}$ be the subsequence in Lemma~\ref{lem:instability-points}.Since $\operatorname{Area}(\Sigma_j)\leq\Lambda,$ after passing to a  subsequence, there exists a $2$-varifold
$V\in\mathcal V_2(M)$ such that
$|\Sigma_j|\rightharpoonup V$
as varifolds in $M$,and $V$ satisfies the mass ratio bound as $V_j$.
We now show that $\Sigma_j \to \spt(V)$ in Hausdorff distance.
Let $\delta>0$, and let $K\subseteq M$ be a compact subset.
We divide the proof into the following two cases.

\medskip
\noindent
\textbf{Case 1.}
Assume that$
K\cap (Y\setminus \spt(V))=\emptyset,
$
where $Y$ is the finite set appearing in Lemma~\ref{lem:instability-points}.

\vspace{4pt}
Suppose that there exist points
$
q_j\in \Sigma_j\cap K
$
such that
$
\operatorname{dist}(q_j,\spt(V))>\delta.
$
After passing to a subsequence, still denoted by $\{q_j\}$, we may assume that
$
q_j\longrightarrow q\in K.$
Choose $r>0$ sufficiently small so that
$
B_{3r}(q)\cap (Y\cup \spt(V))=\emptyset.
$
Then, for all sufficiently large $j$, $\Sigma_j$ is weakly stable in
$B_{3r}(q)$.

\vspace{4pt}
Since
\[
|H_{\Sigma_j}|^2\leq 2|A_{\Sigma_j}|^2,
\]
where $H_{\Sigma_j}$ denotes the isotropic mean curvature of $\Sigma_j$,
the curvature estimate in Lemma~\ref{lem:weak-stable-curvature} implies that, for all sufficiently
large $j$, the isotropic mean curvatures of $\Sigma_j$ are uniformly bounded
in $B_{2r}(q)$.

Hence, by the usual monotonicity formula, there exists a constant $C>0$
such that, for all sufficiently large $j$,
\[
\frac{\mathcal H^2(\Sigma_j\cap B_r(q))}{r^2}
\geq
\frac{\mathcal H^2(\Sigma_j\cap B_{r/2}(q_j))}
{r^2}
\geq C.
\]
On the other hand,
\[
B_r(q)\cap \spt(V)=\emptyset,
\]
which contradicts the varifold convergence
$
|\Sigma_j|\rightharpoonup V.
$

\medskip
\noindent
\textbf{Case 2.}
Assume that
$
K\cap (Y\setminus \spt(V))\neq\emptyset.
$

\vspace{8pt}
It sufficient  to consider the case
$
K=\overline{B_{r_0}(y)}
$
for some $y\in Y\setminus \spt(V)$, where $r_0>0$ is sufficiently
small and will be fixed below.First choose $r_0>0$ sufficiently small so that
\[
\overline{B_{\frac{3r_0}{2}}(y)}\cap Y=\{y\},
\qquad
\overline{B_{\frac{3r_0}{2}}(y)}\cap \spt(V)=\emptyset,
\]
and, by the anisotropic mean curvature formula in \cite[(2.7)]{JZ26},
for every $r<r_0/2$,
\[
H_\Phi[\partial B_r(y)]
>
\lambda\sup_j\|h_j\|_{C^0}.
\]
Set
\[
\operatorname{dist}
\left(
\overline{B_{\frac{3r_0}{2}}(y)},
\spt(V)
\right)
=\delta_0.
\]
Without loss of generality, we may assume that
$
\delta<\delta_0.
$
Thus it remains to prove that, for all sufficiently large $j$,
$
\Sigma_j\cap \overline{B_{r_0}(y)}=\emptyset.
$

Suppose, to the contrary, that this conclusion fails. Passing to a
subsequence, still denoted by $\{j\}$, we may assume that
$
\Sigma_j\cap \overline{B_{r_0}(y)}\neq\emptyset
$
for every $j$.
By Case~1, for all sufficiently large $j$,
$
\Sigma_j\cap
\overline{B_{\frac{3r_0}{2}}(y)}
\subset
B_{\frac{r_0}{2}}(y).
$
Consequently, there exists some
$
\rho<\frac{r_0}{2}
$
such that $\Sigma_j$ touches $\partial B_\rho(y)$ from the inside. More
precisely,for some sufficiently small $\varepsilon>0$,
\[
\Sigma_j\cap B_{\frac{r_0}{2}}(y)\cap\partial B_\rho(y)\neq\emptyset,\quad \Sigma_j\cap B_{\frac{r_0}{2}}(y)\cap \bigl[\overline{B_{\rho+\varepsilon}(y)}\setminus\overline{B_\rho(y)}\bigr]=\emptyset.
\]

But \cite[Lemma 4.5]{DRKS20} implies that $\Sigma_j\cap B_{\frac{r_0}{2}}(y)$ satisfies the maximum principle condition in \cite[Proposition~2(iii)]{DDH19},which is a contradiction. 
Therefore,
$
\Sigma_j\cap\overline{B_{r_0}(y)}=\emptyset
$
for all sufficiently large $j$.
Finally, the reverse Hausdorff convergence follows directly from the
varifold weak convergence.We thus conclude the proof of Hausdorff convergence.

\vspace{8pt}
By the lemma above and Lemma~\ref{lem:weak-stable-compactness} as well as  the argument in \cite[Theorem 2.6, Part 2]{Zho20},all conclusions in (i) hold, except that points in $\mathcal{Y}\bigcap \spt(V)$ are removable singularities of $\spt(V)$ and the index bounded for $\spt(V)$.

\vspace{5pt}
Let $\Omega_\infty$ be the limit of $\Omega_j$ and set
$\Sigma_\infty=\spt\|V\|$,then we have
$\Sigma_\infty=\partial\Omega_\infty$ and $V=|\Sigma_\infty|$.
Fix $y_i\in\mathcal Y\cap\Sigma_\infty$.  By the same argument in the proof of
\cite[Claim~2, p.~326]{Sha17}, there exists $\rho>0$ such that
$\Sigma_\infty$ is weakly stable in
$B_{2\rho}(y_i)\setminus\{y_i\}$.Applying Lemma~\ref{lem:weak-stable-curvature} gives
\[
|A_{\Sigma_\infty}(x)|\le\frac{C}{d_g(x,y_i)},
\qquad x\in\Sigma_\infty\cap(B_\rho(y_i)\setminus\{y_i\}).
\]

We claim that
\begin{equation}
\lim_{r\downarrow0}\
\sup_{x\in\Sigma_\infty\cap(B_r(y_i)\setminus\{y_i\})}
d_g(x,y_i)|A_{\Sigma_\infty}(x)|=0.
\label{eq:weak-removable-curvature-decay}
\end{equation}
Suppose that \eqref{eq:weak-removable-curvature-decay} fails,
then there exist $\delta>0$ and points $x_j\to y_i$
such that
$d_g(x_j,y_i)|A_{\Sigma_\infty}(x_j)|\ge\delta$,
set $r_j:=d_g(x_j,y_i)$ and rescale $\Sigma_\infty$ around $y_i$
by $r_j^{-1}$.
Lemma~\ref{lem:weak-stable-compactness} then implies that the rescaled surfaces converge locally
smoothly and graphically away from $0$, with integer
multiplicity, to a varifold $V_0$ in
$\mathbb R^3\setminus\{0\}$ and the support of $V_0$ is a smooth embedded stable $\Phi(y_i,\cdot)$-minimal surfaces $\Gamma$ in $\mathbb R^3\setminus\{0\}$.
Moreover, there exists
$q\in\Gamma\cap\partial B_1(0)$
such that $|A_{\Gamma}(q)|
\ge\delta/2>0$.

For $R>e$, define the radial cutoff function
\[
\eta_R(x):=
\begin{cases}
0, & |x|\le R^{-2},\\[2mm]
\dfrac{\log(R^2|x|)}{\log R},
& R^{-2}<|x|<R^{-1},\\[3mm]
1, & R^{-1}\le |x|\le R,\\[2mm]
\dfrac{\log(R^2/|x|)}{\log R},
& R<|x|<R^2,\\[3mm]
0, & |x|\ge R^2.
\end{cases}
\]

The mass-ratio bound gives
\[
\int_{\Gamma}|\nabla\eta_R|^2
\le \frac{C}{\log R},
\qquad
\int_{\Gamma}\eta_R^2\le CR^4.
\]

Set $\tau_R:=R^{-3}$ and
$\Gamma^R:=\tau_R\Gamma$.
Define a test function $u_R$ on $\Gamma^R$ by
$u_R(\tau_Rx):=\eta_R(x)$ for $x\in\Gamma$.
Applying the stability inequality
\eqref{eq:pmc-stability-prelim} to $\Gamma^R$
with $h=0$ and the test function $u_R$, we obtain
\[
\int_{\Gamma^R}
|A_{\Gamma^R}|^2u_R^2
\le C\int_{\Gamma^R}
\left(|\nabla_{\Gamma^R}u_R|^2+u_R^2\right).
\]
Here the constant $C$ is independent of $R$.
Scaling back to $\Gamma$, we obtain
\[
\begin{aligned}
\int_{\Gamma}|A_{\Gamma}|^2\eta_R^2
&\le C\int_{\Gamma}|\nabla_{\Gamma}\eta_R|^2
+C\tau_R^2\int_{\Gamma}\eta_R^2\\
&\le\frac{C}{\log R}+\frac{C}{R^2}.
\end{aligned}
\]

\noindent As $R\to\infty$, the right-hand side tends
to zero, while $\eta_R$ equals $1$ eventually on
every compact subset of $\Gamma$.
Consequently, $A_{\Gamma}\equiv0$,
contradicting $|A_\Gamma(q)|\ge\delta/2>0$.
This proves \eqref{eq:weak-removable-curvature-decay}.

However,\eqref{eq:weak-removable-curvature-decay} is precisely the curvature decay condition
obtained in \cite[Theorem~2, equation~(4),
p.~251]{Whi87a}.
We may therefore apply the argument following
equation~(4) in the proof of
\cite[Theorem~2]{Whi87a}, with the corresponding
modifications for almost-embedded
$h_\infty$-APMC boundaries, to extend each
punctured sheet smoothly across $y_i$.
Now by the same argument of \cite[Theorem~2.6, Part~2]{Zho20},
$\operatorname{index}_{\Phi,h_\infty}(\Sigma_\infty)\le I$.
This proves (i).

\mbox{}\\
\mbox{}\\
\textbf{Part 2:} Assume the hypotheses of (ii). By (i),
$\Sigma_j=\partial\Omega_j$ and $\Sigma_\infty=\partial\Omega_\infty$
are embedded, and the convergence has multiplicity one. We first
show that the convergence is smooth near each
$y\in\mathcal Y\cap\Sigma_\infty$.

Fix such a $y$ and $0<\alpha<1$,use the exponential normal coordinates
$(x,z)\in\Sigma_\infty\times(-\delta,\delta)$. Let
$\varepsilon>0$ be given by
Proposition~\ref{prop:local-apmc-foliations},choose
$0<\eta<\min\{\varepsilon,\delta/4\}$ so that, writing
$B_\eta^2(y)$ for the coordinate disk in $\Sigma_\infty$ and
$C_\eta=B_\eta^2(y)\times(-\delta,\delta)$, one has
$\overline{C_\eta}\cap\mathcal Y=\{y\}$.

Since the convergence is smooth and graphical away from $\mathcal Y$,
for all sufficiently large $j$ we may write $\Sigma_j$ as
$\operatorname{Graph}(u_j)$ near $\partial B_\eta^2(y)$ and extend
$u_j$ to $w_j\in C^\infty(\overline{B_\eta^2(y)})$ such that
\[
 w_j=u_j\quad\text{near }\partial B_\eta^2(y),\qquad
 w_j\longrightarrow0\text{ in }C^\infty,\qquad
 \|w_j\|_{C^{2,\alpha}}<\varepsilon\eta.
\]
Proposition~\ref{prop:local-apmc-foliations} gives a family
$v_{j,t}:B_\eta^2(y)\to\R$, $t\in[-\eta,\eta]$, satisfying
\[
 \begin{cases}
 H_\Phi[\operatorname{Graph}(v_{j,t}),\nu_{j,t}]
       =h|_{\operatorname{Graph}(v_{j,t})},\\[2pt]
 v_{j,t}(x)=w_j(x)+t,\quad x\in\partial B_\eta^2(y),
 \end{cases}
\]
and the graphs $\{\operatorname{Graph}(v_{j,t})\}_{t\in[-\eta,\eta]}$
form a local APMC foliation.

By the Hausdorff convergence in (i), $\Sigma_j\cap C_\eta$ lies in
this foliated neighborhood for all sufficiently large $j$.
Thus, applying the maximum principle
Lemma~\ref{lem:apmc-same-orientation}
to the local foliation gives
\[
\Sigma_j\cap C_\eta
=\operatorname{Graph}(v_{j,0}).
\]

For $(r,t,h,w)=(\eta,0,h,0)$, the corresponding
solution is $v_{\infty,0}=0$.Thus  Proposition~\ref{prop:local-apmc-foliations} and  the fact
$w_j\to0$ in $C^{2,\alpha}$ yields
\[
 v_{j,0}\longrightarrow0
 \qquad\text{in }C^{2,\alpha}(\overline{B_\eta^2(y)}).
\]
Then elliptic  estimates upgrade this to smooth convergence on $B_{\eta/2}^2(y)$. Thus the
convergence is smooth across every point of $\mathcal Y$, and hence
$\mathcal Y=\emptyset$.

We now construct a nonzero Jacobi field, following
\cite[proof of Theorem~2.6, Part~3]{Zho20}.
For all sufficiently large $j$, the global multiplicity-one smooth
convergence gives
\[
 \Sigma_j=\operatorname{Graph}(u_j),\qquad
 u_j\ne0 \in C^\infty(\Sigma_\infty),\qquad
 u_j\longrightarrow0\text{ in }C^\infty(\Sigma_\infty).
\]
Here graphs are taken in the normal bundle of $\Sigma_\infty$.
For $u\in C^\infty(\Sigma_\infty)$ sufficiently small in $C^2$, set
\[
F_u(x)=\exp_x(u(x)\nu_\infty(x)),\qquad
\Sigma_u=F_u(\Sigma_\infty),
\]
and let $\nu_u$ be the unit normal of $\Sigma_u$ chosen continuously
from $\nu_\infty$. Define
\[
\mathcal H_\Phi(u)(x)
=
H_\Phi[\Sigma_u,\nu_u](F_u(x)).
\]
We denote its linearization at $u=0$ by
\[
J_\Phi^{\Sigma_\infty}:=D\mathcal H_\Phi(0).
\]
And the Jacobi operator associated with
the second variation $Q_{\Phi,h}^{\Sigma_\infty}$ is
\[
 J_{\Phi,h}^{\Sigma_\infty}\psi
 =J_\Phi^{\Sigma_\infty}\psi
       -(\partial_{\nu_\infty}h)\psi;
\]
In the exponential normal coordinates of $\Sigma_\infty$,write
$h(x,z)=h(\exp_x(z\nu_\infty(x)))$. Then we have
\[
 \mathcal H_\Phi(u_j)-\mathcal H_\Phi(0)
       =h(x,u_j(x))-h(x,0).
\]
For $\psi\in C^\infty(\Sigma_\infty)$, set
\[
 \begin{split}
 (L_j\psi)(x)
 &:=\int_0^1\bigl(D\mathcal H_\Phi(su_j)[\psi]\bigr)(x)\,\dd s,\\
 c_j(x)&:=\int_0^1\partial_z h(x,su_j(x))\,\dd s.
 \end{split}
\]
The fundamental theorem of calculus therefore gives the exact equation
$(L_j-c_j)u_j=0$.

Since the coefficients of $L_j$ and $c_j$ depend smoothly on the two-jet of $su_j$,
thus in the sense of $C^\infty$ convergence of coefficients,
\[
 L_j\longrightarrow J_\Phi^{\Sigma_\infty},\qquad
 c_j\longrightarrow\partial_{\nu_\infty}h,\qquad
 L_j-c_j\longrightarrow J_{\Phi,h}^{\Sigma_\infty}.
\]

Because $\Sigma_j\ne\Sigma_\infty$, we have
$\|u_j\|_{L^2(\Sigma_\infty)}>0$. Define
$\widetilde u_j=u_j/\|u_j\|_{L^2(\Sigma_\infty)}$. Then
\[
 (L_j-c_j)\widetilde u_j=0,\qquad
 \|\widetilde u_j\|_{L^2(\Sigma_\infty)}=1.
\]
Standard Harnack and elliptic estimates
together with a diagonalization process give one
$\varphi\in C^\infty(\Sigma_\infty)$ such that
$
 \widetilde u_j$ converge locally smooth to a function $\varphi
$.
Passing to the limit in the equation and in the $L^2$ normalization yields
\[
 J_{\Phi,h}^{\Sigma_\infty}\varphi=0,\qquad
 \|\varphi\|_{L^2(\Sigma_\infty)}=1.
\]
Hence $\varphi\nu_\infty$ represents a nonzero element of
$\ker Q_{\Phi,h}^{\Sigma_\infty}$,which
proves (ii).

\mbox{}\\
\mbox{}\\
\textbf{Part 3:}
Suppose that $h_\infty=0$, and let $V$ be the limiting varifold
with support $\Sigma_\infty$, which is smooth and embedded away
from the finite set $\mathcal{Y}$. Since $V$ is $\Phi$-stationary, the
constancy theorem \cite[Proposition~5]{DDH19} gives
\[
V\llcorner(M\setminus \mathcal{Y})=\sum_a m_a|S_a|,
\qquad m_a\in\mathbb N,
\]
where $S_a$ are the connected components of
$\Sigma_\infty\setminus \mathcal{Y}$.
Consequently, on each component, the second variation of the
anisotropic energy of $V$ equals $m_a$ times that of
$\Sigma_\infty$. The same argument as in (i) gives
the smoothness and index conclusions of $V$ in (iii).
Moreover, if $m_a=1$ for every $a$, the same local
foliation argument as in Part~2, with $h_j$ in place
of $h$ and the maximum principle applied to the
corresponding local sheets of $\partial\Omega_j$,
shows that the convergence is smooth and graphical
across every point of $\mathcal Y$.
Hence $\mathcal Y$ may be taken to be empty,
and (iii) follows.

\end{proof}

There is also a version of the preceding compactness theorem
in which the elliptic integrand is allowed to vary.
Indeed, the constants in the local curvature estimates and
regularity results used in the proof can be chosen uniformly
for  a sequence of elliptic integrands
converging smoothly to an elliptic integrand.
The proof therefore proceeds in the same way, and we record
the following variant.

\begin{theorem}[Finite-index APMC compactness for varying
elliptic integrands]
\label{thm:varying_integrands_compactness}
Let $(M^3,g)$ be closed, and let
$\{\Phi_j\}_{j\in\mathbb N}$ be a sequence of elliptic
integrands such that $\Phi_j$ smoothly converge to an elliptic integrand $\Phi$,
 suppose
\[
    h_j \longrightarrow h_\infty
    \quad \text{in } C^\infty(M),
\]
where every $h_j$ is $\Phi_j$-good, and let
\[
    \Sigma_j=\partial\Omega_j
    \in \mathcal{P}^{\Phi_j,h_j}(\Lambda,I).
\]
Assume that for some $r>0$ and $C_0<\infty$,
\[
    \sup_j
    \mathrm{MR}_{\Phi_j,r}(|\Sigma_j|)
    \le C_0.
\]
Then, after passing to a subsequence, there exists
$\mathcal{Y}\subset M$ with $\#\mathcal{Y}\le I$
such that:
\begin{enumerate}
    \item[(i)]
    If $h_\infty$ is $\Phi_\infty$-good, then there
    exists
    \[
        \Sigma_\infty=\partial\Omega_\infty
        \in
        \mathcal{P}^{\Phi_\infty,h_\infty}
        (\Lambda,I)
    \]
    such that
    \[
        |\Sigma_j|\to|\Sigma_\infty|,
        \qquad
        \partial[\Omega_j]\to
        \partial[\Omega_\infty],
        \qquad
        d_H(\Sigma_j,\Sigma_\infty)\to0,
    \]
    and the convergence is locally smooth and
    graphical on $\Sigma_\infty\setminus\mathcal{Y}$.

    \item[(ii)]
    If $h_\infty=0$, then
    $|\Sigma_j|\to V$ and $ d_H(\Sigma_j,\spt(V))\to0$, where
    $\operatorname{spt}\|V\|=\Sigma_\infty$
    is a smooth, closed, embedded
    $\Phi_\infty$-minimal surface,
    possibly with integer multiplicity.
    The convergence is locally smooth and
    graphical on
    $\Sigma_\infty\setminus\mathcal{Y}$, and
    \[
        \operatorname{ind}_{\Phi_\infty}
        (\Sigma_\infty)\le I,
    \]
    where multiplicity is not counted in the index.
\end{enumerate}
\end{theorem}

We next establish a compactness theorem for anisotropic
minimal surfaces.

\begin{theorem}[Finite-index compactness for anisotropic minimal surfaces]
\label{thm:minimal-index-compactness}
Let $(M^3,g)$ be closed, and let $\Phi$ be a smooth elliptic
integrand. Let $\{S_j\}$ be connected, smooth, closed, embedded
$\Phi$-minimal surfaces satisfying, for some $L,C_0>0$,
$I\in\mathbb N$, and $0<r_0<\operatorname{inj}(M)/2$,
\begin{equation}\label{eq:minimal-compactness-bounds}
\Fphi(|S_j|)\le L,\qquad
\operatorname{ind}_\Phi(S_j)\le I,\qquad
\operatorname{MR}_{\Phi,r_0}(|S_j|)\le C_0.
\end{equation}
After passing to a subsequence, there exist a connected, smooth,
closed, embedded $\Phi$-minimal surface $S$, an integer $m\ge1$,
and a finite set $Y\subset S$, $\#Y\le I$, such that
\begin{equation}\label{eq:minimal-compactness-limit}
|S_j|\rightharpoonup m|S|,\qquad
 d_H(S_j,S)\longrightarrow0,\qquad
 \operatorname{ind}_\Phi(S)\le I,
\end{equation}
and the convergence is smooth and graphical with $m$ sheets on
$S\setminus Y$. Moreover, the following hold:

\begin{enumerate}[label=\textup{(\roman*)}]
\item If $S$ is two-sided and $m\ge2$, then there exists
$z\in C^\infty(S)$ such that
\[
J_\Phi^S z=0,\qquad z>0.
\]
In particular, $\operatorname{ind}_\Phi(S)=0$ and
$\operatorname{null}_\Phi(S)=1$.
If $m=1$, then $Y$ may be taken to be empty, and
$S_j\to S$ smoothly and graphically everywhere
with multiplicity one. Moreover, if $S_j\ne S$
eventually, then $\ker J_\Phi^S\ne\{0\}$.

\item If $S$ is one-sided, let
$\pi:\widetilde S\to S$ be its orientation
double cover and $\tau$ its deck transformation.
If $m\ge2$, then there exists
$z\in C^\infty(\widetilde S)$ such that
\[
J_\Phi^{\widetilde S}z=0,\qquad z>0,
\qquad z\circ\tau=z.
\]
If $m=1$, then $Y$ may be taken to be empty, and
$S_j\to S$ smoothly and graphically everywhere
with multiplicity one. Moreover, if $S_j\ne S$
eventually, then there exists
$0\ne z\in C^\infty(\widetilde S)$ satisfying
\[
J_\Phi^{\widetilde S}z=0,\qquad z\circ\tau=-z.
\]
\end{enumerate}

\end{theorem}

\begin{proof}
\noindent
By the minimal alternative in
Lemma~\ref{lem:weak-stable-compactness} and the same argument
as in Part~1 of the proof of
Theorem~\ref{thm:finite-index-compactness}, with
$h_j\equiv h_\infty\equiv0$, the bounds in
\eqref{eq:minimal-compactness-bounds} imply that,
after passing to a subsequence,
\[
|S_j|\rightharpoonup V
=\sum_{\alpha=1}^N m_\alpha|S_\alpha|,
\qquad m_\alpha\in\mathbb N,
\]
where
$\Sigma_\infty=\operatorname{spt}\|V\|
=\bigcup_{\alpha=1}^N S_\alpha$
is a smooth closed embedded $\Phi$-minimal surface with
$\operatorname{ind}_\Phi(\Sigma_\infty)\le I$.
Moreover, there exists a finite set
$Y\subset\Sigma_\infty$, with $\#Y\le I$, such that
the convergence is locally smooth and graphical with
integer multiplicity on $M\setminus Y$, and
\[
d_H(S_j,\Sigma_\infty)\longrightarrow0.
\]
Since each $S_j$ is connected and the Hausdorff limit
of connected compact sets is connected,
$\Sigma_\infty$ is connected. Hence $N=1$, and
we may write
\[
V=m|S|,\qquad m\in\mathbb N,
\]
where $S$ is a smooth closed connected embedded
$\Phi$-minimal surface.

If $S$ is two-sided and $m\ge2$,
we follow the height argument of \cite[Claims~5--6]{Sha17},
using the local anisotropic foliation. 
Fix a smooth unit normal field $\nu$ on $S$ and
a point $q_0\in S\setminus Y$. Use the exponential
normal coordinates $(x,t)\in S\times(-\delta,\delta)$,
where $(x,t)$ represents $\exp_x(t\nu(x))$.
For every connected open set
$U\Subset S\setminus Y$ containing $q_0$,
by the smooth graphical convergence, for all
sufficiently large $j$, we may write

\[
S_j\cap(U\times(-\delta,\delta))
=\bigcup_{k=1}^m\operatorname{Graph}(u_j^k),
\]
where $\operatorname{Graph}(u)
=\{(x,u(x)):x\in U\}$ and
$u_j^k\in C^\infty(U)$ satisfy
$u_j^1\le\cdots\le u_j^m$ and
$u_j^k\to0$ in $C^\infty_{\mathrm{loc}}(U)$.
By the strong maximum principle \cite{SW89}
we have $u_j^1<\cdots<u_j^m$.
Let
$w_j:=u_j^m-u_j^1>0.$
Writing $\mathcal H_\Phi(u)$ for the anisotropic mean
curvature of the normal graph of $u$, we have
$\mathcal H_\Phi(u_j^1)=\mathcal H_\Phi(u_j^m)=0$.
Consequently,
\begin{equation}\label{eq:minimal-compactness-height}
L_jw_j=0,\qquad
L_j\psi:=\int_0^1
D\mathcal H_\Phi(u_j^1+t w_j)[\psi] \,\dd t,
\qquad L_j\longrightarrow J_\Phi^S
\end{equation}
locally smoothly in the coefficients on $S\setminus Y$.
Set $z_j:=w_j/w_j(q_0)$. Harnack's inequality and
elliptic estimates give, after a subsequence,
\begin{equation}\label{eq:minimal-compactness-punctured-jacobi}
z_j\longrightarrow z>0
\quad\text{in }C^\infty_{\mathrm{loc}}(S\setminus Y),
\qquad J_\Phi^S z=0,\qquad z(q_0)=1.
\end{equation}

We show that $z$ extends across $Y$. Fix $p\in Y$ and
$0<\alpha<1$. In the exponential normal coordinates fixed above,
let $\varepsilon>0$ be given by
Proposition~\ref{prop:local-apmc-foliations} with reference
prescription $f=0$. Choose
$0<\rho<\min\{\varepsilon,\delta/4\}$ such that the closed
coordinate disk $\overline{D_{2\rho}}\subset S$ centered at $p$
is contained in the coordinate neighborhood and, setting
$C_\rho=D_\rho\times(-\delta,\delta)$, one has
$\overline{D_{2\rho}}\cap Y=\{p\}$ and
$\overline{C_\rho}\cap Y=\{p\}$.
By the smooth graphical convergence near $\partial D_\rho$,
let $b_j^+=u_j^m|_{\partial D_\rho}$ and
$b_j^-=u_j^1|_{\partial D_\rho}$. Extend these boundary values
(using the same notation for the extensions) to smooth functions on
$\overline{D_\rho}$ with
\[
\|b_j^\pm\|_{C^{2,\alpha}(\overline{D_\rho})}\longrightarrow0,
\qquad
\|b_j^\pm\|_{C^{2,\alpha}(\overline{D_\rho})}<\varepsilon\rho
\]
for all sufficiently large $j$.

By Proposition~\ref{prop:local-apmc-foliations}
with $h=0$, there exist two families
$v_{j,t}^\pm:D_\rho\to\mathbb R$,
$t\in[-\rho,\rho]$, satisfying
\[
\begin{cases}
\mathcal H_\Phi(\operatorname{Graph}(v_{j,t}^\pm))=0
&\text{in }D_\rho,\\
v_{j,t}^\pm=b_j^\pm+t
&\text{on }\partial D_\rho.
\end{cases}
\]
The graphs $\{\operatorname{Graph}(v_{j,t}^\pm)\}_
{t\in[-\rho,\rho]}$ form two local $\Phi$-minimal
foliations. Set $v_j^\pm=v_{j,0}^\pm$.
Then $v_j^\pm\to0$ in $C^{2,\alpha}(\overline{D_\rho})$.

By the Hausdorff convergence, $S_j\cap C_\rho$
lies in these foliated neighborhoods for all
sufficiently large $j$. 
Sliding the leaves $\operatorname{Graph}(v_{j,t}^+)$
downward from $t>0$, any first contact with
$S_j\cap C_\rho$ before $t=0$ 
would occur at an interior point of
$\operatorname{Graph}(u_j^m)\cap C_\rho$
 since
$v_{j,t}^+=b_j^++t>b_j^+$ on $\partial D_\rho$.
Such a contact is ruled out by the strong maximum
principle \cite{SW89}. Hence $v_j^+\ge u_j^m$
and similarly we have  $v_j^-\le u_j^1$ .
Consequently,
\[
v_j^-\le u_j^1<u_j^m\le v_j^+,
\qquad
0<w_j=u_j^m-u_j^1\le v_j^+-v_j^-,
\]

However,the difference $v_j^+-v_j^-$ solves a uniformly elliptic
linear equation with uniformly bounded coefficients.
Taking $\rho$ sufficiently small, the maximum principle
and Harnack's inequality on $S\setminus Y$ give
\begin{equation}\label{eq:minimal-compactness-height-bound}
\begin{split}
\sup_{D_\rho}(v_j^+-v_j^-)
&\le C\sup_{\partial D_\rho}(b_j^+-b_j^-)\\
&=C\sup_{\partial D_\rho}w_j
\le C w_j(q_0).
\end{split}
\end{equation}
Passing to the limit  gives
$\sup_{D_\rho\setminus\{p\}}z\le C$.
So $z$ is uniform bounded and hence extends smoothly across $y$.
Since $z\ge0$ on $S$ and $z(q_0)=1$,
the Harnack inequality gives $z>0$ on $S$.
Since $J_\Phi^S$ is self-adjoint and uniformly elliptic,
a positive eigenfunction corresponding to the
zero eigenvalue is a first eigenfunction.
Thus $\operatorname{ind}_\Phi(S)=0$ and
$\operatorname{null}_\Phi(S)=1$.

\vspace{8pt}

If $S$ is one-sided and $m\ge2$, let
$\pi:\widetilde S\to S$ be its orientation
double cover, $\tau$ its deck transformation,
and $\widetilde\nu$ the tautological unit normal
on $\widetilde S$.
For every relatively compact open set
$U\Subset S\setminus Y$, the smooth graphical
convergence implies that, for all sufficiently
large $j$, $S_j$ can be locally represented by
$m$ smooth sections
$\xi_j^1,\ldots,\xi_j^m$ of $NS|_U$,
with $\xi_j^i\to0$ smoothly.
More precisely, for each $x\in U$, let
\[
\mathcal V_j(x):=
\{v\in N_xS:|v|<\delta,\ \exp_x(v)\in S_j\}.
\]
then locally we have
$\mathcal V_j(x)=\{\xi_j^1(x),\ldots,\xi_j^m(x)\}$,
which is independent of the choice and ordering
of the local sections.
Let $\widetilde U=\pi^{-1}(U)$.
For each $\widetilde x\in\widetilde U$, 
define $u_j^k(\widetilde x)$ to be the $k$-th
smallest element of
\[
\{g(v,\widetilde\nu(\widetilde x)):
v\in\mathcal V_j(\pi(\widetilde x))\}.
\]
Then we obtain smooth functions
$u_j^1<\cdots<u_j^m$ on $\widetilde U$, with
$u_j^k\to0$ in $C^\infty_{\mathrm{loc}}(\widetilde U)$
for each $k=1,\ldots,m$.
As $U$ enlarges, these functions are compatible
under restriction and thus are defined on every
relatively compact subset of
$\widetilde S\setminus\pi^{-1}(Y)$
for all sufficiently large $j$.

Since 
$\widetilde\nu\circ\tau=-\widetilde\nu$,
we have
$u_j^k\circ\tau=-u_j^{m+1-k}
.$
Hence $w_j:=u_j^m-u_j^1>0$ satisfies
$w_j\circ\tau=w_j$.
Applying the same argument as in the two-sided
case to $w_j$ on $\widetilde S$, we obtain
a nontrivial positive  function
$z\in C^\infty(\widetilde S)$ satisfying
$J_\Phi^{\widetilde S}z=0$.
Since $w_j\circ\tau=w_j$, the normalized
functions $z_j=w_j/w_j(q_0)$ are also
$\tau$-invariant. Passing to the limit gives
$z\circ\tau=z$.

\vspace{9pt}

Now suppose $m=1$. By the same local foliation argument
as in Part~2 of the proof of
Theorem~\ref{thm:finite-index-compactness}, with
$h_j\equiv h_\infty\equiv0$, the convergence is smooth
and graphical across every point of $Y$.
This argument also applies when $S$ is one-sided,
since the foliation and maximum principle are local.
Thus $Y$ may be taken to be empty, and
$S_j\to S$ smoothly and graphically everywhere
with multiplicity one.

\vspace{6pt}
Suppose further that $S_j\ne S$ eventually.
If $S$ is two-sided, the same normalization
argument as in Part~2 of the proof of
Theorem~\ref{thm:finite-index-compactness},
with $h=0$, gives a nonzero Jacobi function
$z\in C^\infty(S)$ satisfying $J_\Phi^S z=0$.
If $S$ is one-sided, let
$\pi:\widetilde S\to S$ be its orientation
double cover, $\tau$ its deck transformation,
and $\widetilde\nu$ the tautological unit normal
on $\widetilde S$.
The smooth multiplicity-one convergence implies
that, for all sufficiently large $j$, $S_j$
can be represented by a global smooth section
$\xi_j\in\Gamma(NS)$, with $\xi_j\to0$ smoothly.
Using the global unit normal $\widetilde\nu$
on the orientation double cover $\widetilde S$,
define
\[
u_j(x):=
g\bigl(\xi_j(\pi(x)),\widetilde\nu(x)\bigr).
\]
Then $u_j\in C^\infty(\widetilde S)$,
$u_j\not\equiv0$, and $u_j\to0$ smoothly.

Since 
$\widetilde\nu\circ\tau=-\widetilde\nu$,
we have $u_j\circ\tau=-u_j$.
Applying the same normalization argument as in
the two-sided case to $u_j$ on $\widetilde S$,
we obtain, after passing to a subsequence,
\[
\frac{u_j}{\|u_j\|_{L^2(\widetilde S)}}
\longrightarrow z
\quad\text{in }C^\infty(\widetilde S),
\]
where $J_\Phi^{\widetilde S}z=0$ and
$\|z\|_{L^2(\widetilde S)}=1$.
Since $u_j\circ\tau=-u_j$, passing to the limit gives
$z\circ\tau=-z$.This proves all the assertions.

\end{proof}

\section{One-parameter Morse index bound for anisotropic PMC boundaries}
\label{sec:index-deformation}

\hspace*{2em}In this section, we use the notion of index introduced in
Definition~\ref{def:apmc-weak-index} to establish an index
bound for anisotropic PMC boundaries obtained by the
one-parameter min--max construction, following the
strategies of \cite[Theorems~3.4 and~3.6]{Zho20}
and \cite[Theorems~5.1 and~6.1]{MN16}.

We first establish an interpolation result that allows
us to approximate $L^1$-continuous sweepouts by
$\mathbf F$-continuous ones while preserving a uniform
mass-ratio upper bound. We then develop an index
deformation that also preserves a uniform mass-ratio
upper bound and use it to establish the desired
index bound.

\subsection{Interpolation with mass-ratio control}

The ONVP sweepouts constructed in Section~\ref{sec:transfer}
are $L^1$-continuous. In this subsection, we establish
an interpolation result that yields $\bfF$-continuous
approximations of these sweepouts while preserving
a uniform mass-ratio upper bound.

\begin{lemma}[Localized joint interpolation]
\label{lem:localized-interpolation}

Fix $C_0<\infty$, $r_0>0$, $\lambda\geq1$,
and $H\geq0$. Suppose that $\Phi$ satisfies
\eqref{eq:elliptic-class} and
$h\in C^\infty(M)$ satisfies
$\|h\|_{C^0(M)}\leq H$.
Then there exist constants $\delta_0>0$, 
$C_I<\infty$, and a function
$\omega:(0,\delta_0)\to[0,\infty)$
such that $\omega(\delta)\to0$ as $\delta\downarrow0$.
These constants and the function $\omega$ depend only on
$(M,g,\lambda,C_0,r_0,H)$,
such that the following holds:

If $E_0,E_1\in\Cacc$ satisfy
\begin{equation}\label{eq:interp-hyp}
 \operatorname{MR}_{\Phi,r_0}(E_j)\le C_0\quad(j=0,1),
 \qquad\Vol(E_0\triangle E_1)<\delta<\delta_0,
\end{equation}
then there is a $\bfF$-continuous path
$[0,1]\ni s\mapsto E_s\in\Cacc$ with endpoints $E_0,E_1$ and
\begin{align}
 \sup_s\Fphi(E_s)
 &\le\max\{\Fphi(E_0),\Fphi(E_1)\}+\omega(\delta),
 \label{eq:interp-energy}\\
 \sup_s\Vol(E_s\triangle E_0)&\le\omega(\delta),
 \label{eq:interp-volume}\\
 \sup_s\operatorname{MR}_{\Phi,r_0}(E_s)&\le C_I.
 \label{eq:interp-MR}
\end{align}
The constants $r_0,C_I$ are independent of $\delta$. Moreover,

\begin{equation}\label{eq:interp-prescribed-energy}
 \sup_s\Aph(E_s)
 \le\max\{\Aph(E_0),\Aph(E_1)\}
       +(1+H)\omega(\delta).
\end{equation}

\end{lemma}

\begin{proof}
Throughout this proof, $\mathcal H_g^k$ denotes the $k$-dimensional Hausdorff measure on the Riemannian manifold $(M,g)$, whereas $\mathcal H^k$ denotes the $k$-dimensional Euclidean Hausdorff measure in local coordinate spaces.

Put $G:=E_0\triangle E_1$ with
 $\Vol(G)<\delta$ and $\rho:=\delta^{1/3},$
For a measurable set $A\subset M$, write
\[
 \Theta(A,x):=\lim_{r\downarrow0}
   \frac{\Vol(A\cap B_r(x))}{\Vol(B_r(x))}
 \quad\text{when the limit exists},\qquad
 A^{(i)}:=\{x:\Theta(A,x)=i\}\quad(i=0,1).
\]
Throughout this proof $C>0$ may change from line to line, but
depends only on $(M,g,\lambda,C_0,L_0,r_0)$.

\smallskip\noindent
\textbf{Step 1. Choice of the cells.}

Fix a finite smooth triangulation of $M$.
For each sufficiently small $\rho>0$ to be fixed later, choose a subdivision
$\mathcal T_\rho$ whose simplices have diameters comparable
to $\rho$ and satisfy uniform geometric estimates
independent of $\rho$ (see \cite{EG00}).
More precisely, there exist constants $0<a\le b<\infty$,
independent of $\rho$, such that every three-dimensional
simplex $Q\in\mathcal T_\rho$ admits a bi-Lipschitz
parametrization $f_Q:\Delta^3\to\overline Q$ satisfying
\[
a\rho|u-v|
\le d_g(f_Q(u),f_Q(v))
\le b\rho|u-v|,
\qquad u,v\in\Delta^3,
\]
where $\Delta^3$ is a standard simplex.

Let $S_0=S_0(\rho):=\mathcal T_\rho^{(2)}$ denote the
two-dimensional skeleton of $\mathcal T_\rho$, and let
$\mathcal Q_\rho$ denote the collection of its open
three-dimensional cells. For simplicity, we suppress
the dependence of $S_0$ on $\rho$ in what follows.

The uniform bi-Lipschitz bounds above imply the following
geometric estimates.
For every fixed $\widetilde C\ge1$, there exist
constants $C>0$ and $\rho_0>0$, depending only on
$\widetilde C$ and $(M,g)$, such that for every
$0<\rho<\rho_0$ the following estimates hold:

\begin{equation}\label{eq:interp-v13-mesh}
\begin{gathered}
C^{-1}\rho
\le \operatorname{diam}_g Q
\le C\rho,
\qquad
C^{-1}\rho^3
\le \Vol(Q)
\le C\rho^3,\\
\mathcal H_g^2(S_0\cap B_r(p))
\le Cr^2
\quad(p\in M,\ 0<r\le\rho),\\
\sup_{p\in M}
\mathcal H_g^2(S_0\cap B_{\widetilde{C}\rho}(p))
\le C\rho^2.
\end{gathered}
\end{equation}
Here $C$ may depend on $C_0$, but not on $\rho$.

Indeed, the diameter and volume bounds follow directly
from the uniform bi-Lipschitz parametrizations.
For every $p\in M$ and $0<r\le\rho$, the ball
$B_r(p)$ intersects at most $N$ cells, where
$N$ is independent of $p$, $r$, and $\rho$.
Moreover, the uniform bi-Lipschitz bounds and the
area formula imply
\[
\mathcal H_g^2(\partial Q\cap B_r(p))\le Cr^2
\]
for every $Q\in\mathcal Q_\rho$, where $C$
is independent of $Q$, $\rho$, $r$, and $p$.
Since $B_r(p)$ intersects at most $N$ cells,
this proves the second estimate in
\eqref{eq:interp-v13-mesh}.
Finally, for each fixed $\widetilde{C}\ge1$, if $\rho$ is
sufficiently small depending on $\widetilde{C}$ and $(M,g)$,
then $B_{\widetilde{C}\rho}(p)$ can be covered by at most
$N$ balls of radius $\rho$, where $N$ depends
only on $(M,g,\widetilde{C})$. Combining this covering
property with the second estimate in
\eqref{eq:interp-v13-mesh} yields the last estimate.

Fix smooth vector fields $X_1,\ldots,X_J$ on $M$ such that
$\operatorname{span}\{X_1(x),\ldots,X_J(x)\}=T_xM$ for every $x$.
Compactness of $M$ gives
\begin{equation}\label{eq:interp-v14-spanning}
 c_*:=\min_{x\in M}\max_{1\le i_1<i_2<i_3\le J}
 \bigl|\det_g(X_{i_1}(x),X_{i_2}(x),X_{i_3}(x))\bigr|>0.
\end{equation}
Let $\varphi_t^j$ be the flow of $X_j$.
Let $\delta_0\le1$,then we have
$0<\rho=\delta^{1/3}<1$. Define

\begin{equation}\label{eq:interp-v14-flows}
 \begin{gathered}
 U_\rho:=(-\rho,\rho)^J\subset \mathbb{R}^J,\qquad
 \Psi_u:=\varphi_{u_J}^{J}\circ\cdots\circ\varphi_{u_1}^{1},
 \qquad S_u:=\Psi_u(S_0),\\
 \sup_{u\in U_\rho}
 \bigl(\|\Psi_u-\operatorname{Id}\|_{C^1}
 +\|\Psi_u^{-1}-\operatorname{Id}\|_{C^1}\bigr)\le C\rho,\\
 \sup_{u\in U_\rho}\bigl(
 \operatorname{Lip}(\Psi_u)+\operatorname{Lip}(\Psi_u^{-1})\bigr)\le C.
 \end{gathered}
\end{equation}
Here the $C^1$ norms are taken in a fixed finite atlas.

The smoothness of the flows and compactness of $M$ give $\rho_{\mathrm{exp}}>0$
and $C_1,C_2<\infty$, independent of $y$, such that for
$0<\rho<\rho_{\mathrm{exp}}$ and $u\in U_\rho$,
\[
 d_g(\Psi_u(y),y)\le C_1|u|<\frac{\operatorname{inj}(M)}{2},\qquad
 \mathcal F_y(u):=\exp_y^{-1}(\Psi_u(y))\in T_yM,
 \qquad \sup_{y\in M,\,u\in U_\rho}\|D_u^2\mathcal F_y(u)\|\le C_2.
\]
For the standard basis
$\{e_i\}_{i=1}^J$ of $\mathbb R^J$, the flow equation gives
\[
 \Psi_0(y)=y,\qquad
 \left.\partial_{u_i}\Psi_u(y)\right|_{u=0}=X_i(y),\qquad
 D(\exp_y^{-1})_y=\operatorname{Id}_{T_yM},
 \qquad D_u\mathcal F_y(0)e_i=X_i(y).
\]
Thus, by the fundamental theorem of calculus,
\[
 \begin{aligned}
 D_u\mathcal F_y(u)e_i-X_i(y)
 &=\int_0^1D_u^2\mathcal F_y(\tau u)[u,e_i] \,\dd\tau,\\
 |D_u\mathcal F_y(u)e_i-X_i(y)|_g
 &\le C_2|u|\le C_2\sqrt J\,\rho.
 \end{aligned}
\]
For $y\in S_0$, use \eqref{eq:interp-v14-spanning} to choose
$I(y)=\{i_1,i_2,i_3\}$ with
$|\det_g(X_{i_1}(y),X_{i_2}(y),X_{i_3}(y))|\ge c_*$.
Write $u=(s,z)$, where $s=(u_{i_1},u_{i_2},u_{i_3})$ and
$z=(u_j)_{j\notin I(y)}$. Define
\[
 A_y:\mathbb R^3\to T_yM,\qquad
 A_yv:=\sum_{k=1}^3v_kX_{i_k}(y),\qquad
 F_{y,z}(s):=\mathcal F_y(s,z).
\]

There is $C_3<\infty$, independent of $y,z,s$, with
\[
\|D_sF_{y,z}(s)-A_y\|_{\mathrm{op}}\le C_3\rho,
\]
where $\|\cdot\|_{\mathrm{op}}$ denotes the operator norm
induced by the Euclidean norm on $\mathbb R^3$ and
the metric $g_y$ on $T_yM$.
In particular, this estimate holds for every choice of $I(y)$.
Set
\[
 K:=\sqrt3\max_{1\le j\le J}\|X_j\|_{C^0(M)},
 \qquad \kappa:=\frac{c_*}{K^2}>0.
\]
If $\sigma_1\ge\sigma_2\ge\sigma_3$ are the singular values of
$A_y$, then
\[
 \sigma_1,\sigma_2\le K,\qquad
 c_*\le |\det_gA_y|=\sigma_1\sigma_2\sigma_3
 \le K^2\sigma_3,
 \qquad \sigma_{3}(A_y)\ge\kappa.
\]
Since $\|A_y\|_{\mathrm{op}}\le K$, the determinant is Lipschitz
on the fixed bounded set of these matrices. Thus there is a
constant $C_4<\infty$, independent of $y,z,s$, such that
\[
 |\det D_sF_{y,z}(s)-\det A_y|\le C_4\rho.
\]

\noindent By \eqref{eq:interp-v13-mesh} and
\eqref{eq:interp-v14-flows}, there exists a constant
$C_{\mathrm{cell}}\ge1$, independent of $\rho$ and $u$,
such that
$\operatorname{diam}_g(\Psi_u(Q))
\le C_{\mathrm{cell}}\rho$
for every $Q\in\mathcal Q_\rho$ and $u\in U_\rho$.
Now choose $\delta_0>0$ sufficiently small so that
\[
\begin{gathered}
\delta_0^{1/3}<\rho_{\mathrm{exp}},\qquad
C_3\delta_0^{1/3}\le\kappa/2,\qquad
C_4\delta_0^{1/3}\le c_*/2,\\
C_{\mathrm{cell}}\delta_0^{1/3}
<\min\left\{r_0,\frac12\operatorname{inj}(M)\right\}.
\end{gathered}
\]

\noindent We then obtain

\begin{equation}\label{eq:interp-v14-jacobian}
 \begin{gathered}
 D_s\bigl(\exp_y^{-1}\Psi_{(s,z)}(y)\bigr)
 =A_y+R_{y,z}(s),\qquad
 \|R_{y,z}(s)\|_{\mathrm{op}}\le C_3\rho,\\
 \left|\det D_s\bigl(\exp_y^{-1}\Psi_{(s,z)}(y)\bigr)\right|
 \ge\tfrac12c_*,\qquad (s,z)\in U_\rho.
 \end{gathered}
\end{equation}
Both bounds, including the remainder in the first line,
are uniform in $y\in S_0$ and $z$.

For $s,s'\in(-\rho,\rho)^3$, writing $v=s-s'$ gives
\[
 \begin{aligned}
 F_{y,z}(s)-F_{y,z}(s')
 &=A_yv+\int_0^1R_{y,z}(s'+\tau v)v\,\dd\tau,\\
 |F_{y,z}(s)-F_{y,z}(s')|_g
 &\ge(\kappa-C_3\rho)|v|
 \ge\tfrac12\kappa|s-s'|.
 \end{aligned}
\]
Hence $s\mapsto\Psi_{(s,z)}(y)$ is injective on $U_\rho$.

By the injectivity established above, the determinant
bound in \eqref{eq:interp-v14-jacobian}, the uniform
bounds on the volume element in normal coordinates,
and the  estimate
$d_g(\Psi_u(y),y)\le C\rho$ gives
\[
\int_{(-\rho,\rho)^3}
\one_A(\Psi_{(s,z)}(y))\,\dd s
\le C\Vol(A\cap B_{C\rho}(y))
\]
for every Borel set $A\subset M$, uniformly in $y,z$,
where $\one_A$ denotes the characteristic function of $A$.
Then Fubini's theorem yields
\begin{align}
 \int_{U_\rho}\one_A(\Psi_u(y))\,\dd u
 &=\int_{(-\rho,\rho)^{J-3}}
    \int_{(-\rho,\rho)^3}
      \one_A(\Psi_{(s,z)}(y))\,\dd s\,\dd z\notag\\
 &\le C\rho^{J-3}\Vol(A\cap B_{C\rho}(y)).
 \label{eq:interp-v14-fubini}
\end{align}

\noindent Fix $\widetilde C\ge1$ sufficiently large
so that it is greater than both $C$ in
\eqref{eq:interp-v14-fubini} and the uniform
Lipschitz bound in \eqref{eq:interp-v14-flows}.
Decrease $\delta_0$ if necessary so that
the last estimate in \eqref{eq:interp-v13-mesh}
holds with this choice of $\widetilde C$
for every $\rho=\delta^{1/3}$ with
$0<\delta<\delta_0$.

Now fix any $0<\delta<\delta_0$.
The corresponding scale $\rho=\delta^{1/3}$
and triangulation $\mathcal T_\rho$ are fixed
throughout the remainder of the proof.
By the area formula and the last estimate in
\eqref{eq:interp-v13-mesh}, we obtain

\begin{align}
 \int_{U_\rho}\mathcal H_g^2(S_u\cap G^{(1)})\,\dd u
 &=\int_{S_0}\int_{U_\rho}
     \one_{G^{(1)}}(\Psi_u(y))
     J_2(\Psi_u|_{T_yS_0})\,\dd u\,\dd\mathcal H_g^2(y)
     \notag\\
 &\le C\rho^{J-3}\int_{S_0}
     \Vol(G\cap B_{C\rho}(y))\,\dd\mathcal H_g^2(y)
     \notag\\
 &=C\rho^{J-3}\int_G
     \mathcal H_g^2(S_0\cap B_{C\rho}(x))\,\dd V_g(x)
     \notag\\
 &\le C\rho^{J-1}\Vol(G)
 \le C\rho^{J-1}\delta.
 \label{eq:interp-grid-average}
\end{align}

\noindent Since $\Vol(\partial^*E_j)=0$, the same argument gives
\begin{equation}\label{eq:interp-v14-null-intersections}
 \int_{U_\rho}
 \mathcal H_g^2(S_u\cap\partial^*E_j)\,\dd u=0,
 \qquad j=0,1.
\end{equation}
Since $|U_\rho|=(2\rho)^J$,by \eqref{eq:interp-grid-average} and \eqref{eq:interp-v14-null-intersections}we can choose
$u_*\in U_\rho$ such that, for $S:=S_{u_*}$,
\begin{equation}\label{eq:interp-interface-size}
 \begin{gathered}
 \mathcal H_g^2(S\cap G^{(1)})\le C\delta/\rho,
 \qquad\mathcal H_g^2(S\cap\partial^*E_j)=0\quad(j=0,1),\\
 \mathcal H_g^2(S\cap B_r(p))\le Cr^2
 \qquad(p\in M,\ 0<r\le\rho).
 \end{gathered}
\end{equation}

\noindent We now verify the last estimate in
\eqref{eq:interp-interface-size}.
By \eqref{eq:interp-v14-flows} and the area formula,
we have

\[
\mathcal H_g^2(S_u\cap B_r(p))
\le C\mathcal H_g^2
(S_0\cap B_{\widetilde C r}(\Psi_u^{-1}(p))).
\]
If $r\le\rho/\widetilde C$, the second estimate in
\eqref{eq:interp-v13-mesh} gives
\[
\mathcal H_g^2(S_u\cap B_r(p))\le Cr^2.
\]
If $\rho/\widetilde C<r\le\rho$, the last estimate in
\eqref{eq:interp-v13-mesh} gives
\[
\mathcal H_g^2(S_u\cap B_r(p))
\le C\rho^2\le Cr^2.
\]
Thus the last inequality in
\eqref{eq:interp-interface-size} holds uniformly
in $u$, $p$, $r$, and $\rho$.

Let $Q_1,\ldots,Q_N$ denote the images under
$\Psi_{u_*}$ of the open three-dimensional cells
of $\mathcal T_\rho$.
 Thus $Q_a\cap Q_b=\varnothing$
for $a\ne b$ and
$M\setminus S=\bigcup_{a=1}^N Q_a$.
Choose $p_a\in Q_a$.
By \eqref{eq:interp-v13-mesh} and
\eqref{eq:interp-v14-flows}, we have
\begin{equation}\label{eq:interp-cell-geometry}
Q_a\subset B_{C_{\mathrm{cell}}\rho}(p_a),
\qquad
\partial Q_a\subset S.
\end{equation}
Since $C_{\mathrm{cell}}\rho<r_0'$,
\eqref{eq:interp-hyp} gives
\begin{equation}\label{eq:interp-cell-perimeter}
\Fphi(E_j;Q_a)
\le\Fphi(E_j;B_{C_{\mathrm{cell}}\rho}(p_a))
\le CC_0\rho^2,\qquad j=0,1.
\end{equation}

\smallskip\noindent
\textbf{Step 2. Perimeter changes under cellwise replacement.}
For $R\subset M$ of finite perimeter, assume
$\mathcal H_g^2(\partial^*R\cap\partial^*E_j)=0$
for $j=0,1$, and put
$E^R:=(E_1\cap R)\cup(E_0\setminus R)$.
Then \cite[Theorems~16.2 and~16.3]{Mag12}
imply the following identity of unoriented varifolds:
\begin{equation}\label{eq:interp-v13-boundary-formula}
|\partial E^R|
=|\partial E_1|\llcorner R^{(1)}
+|\partial E_0|\llcorner R^{(0)}
+|\partial R|\llcorner G^{(1)}.
\end{equation}
In particular,
\begin{equation}\label{eq:interp-v13-perimeter-formula}
\Fphi(E^R)
=\Fphi(|\partial E_1|;R^{(1)})
+\Fphi(|\partial E_0|;R^{(0)})
+\Fphi(|\partial R|;G^{(1)}).
\end{equation}
Define $\Delta_a:=\Fphi(E_1;Q_a)-\Fphi(E_0;Q_a)$.
Relabel the cells by
\begin{equation}\label{eq:interp-v13-order}
 \Delta_1,\ldots,\Delta_m\le0,
 \qquad\Delta_{m+1},\ldots,\Delta_N>0.
\end{equation}

Since $|\partial E_j|(S)=0$ for $j=0,1$,
\begin{equation}\label{eq:interp-v13-partial-sums}
 \begin{gathered}
  \sum_{a=1}^N\Delta_a=\Fphi(E_1)-\Fphi(E_0),\\
  \sum_{a=1}^q\Delta_a
  \le\max\{0,\Fphi(E_1)-\Fphi(E_0)\}
  \qquad(0\le q\le N).
 \end{gathered}
\end{equation}
Put $R_q:=\bigcup_{a\le q}Q_a$ and $E^q:=E^{R_q}$,
then $R_0=\varnothing$, $R_N=M$ .
Applying \eqref{eq:interp-v13-perimeter-formula} and
\eqref{eq:interp-interface-size},
\begin{align}
 \Fphi(E^q)
 &\le\Fphi(E_0)+\sum_{a=1}^q\Delta_a
      +\lambda\mathcal H_g^2(S\cap G^{(1)})\notag\\
 &\le\max\{\Fphi(E_0),\Fphi(E_1)\}+C\delta/\rho.
 \label{eq:interp-vertex-energy}
\end{align}

\smallskip\noindent
\textbf{Step 3. Replace on one cell continuously.}

For each $a\in\{1,\ldots,N\}$, since
$\operatorname{diam}_g(Q_a)
\le C_{\mathrm{cell}}\rho
<\frac{\operatorname{inj}(M)}{2},$
we fix a normal coordinate chart
$\psi_a:U_a\subset\mathbb R^3\to M$
such that $\overline{Q_a}\subset\psi_a(U_a)$.
Since $M$ is compact, these charts can be chosen
so that the pullback metrics $\psi_a^*g$ are
uniformly equivalent to the Euclidean metric,
and the maps $\psi_a$ have uniformly bounded
$C^k$ norms for every fixed $k\ge1$,
with constants independent of $a$ and $\rho$.
In what follows, we write $\psi=\psi_a$ for simplicity
and identify $Q_a$ and $E_j$ with their pullbacks
under $\psi$.

Choose $e\in\mathbb S^2$ and set
$f(\psi(z)):=e\cdot z$.
We require, for every $t\in\mathbb R$,
\begin{equation}\label{eq:interp-v13-generic-direction}
 \mathcal H_g^2\bigl((S\cup\partial^*E_0\cup\partial^*E_1)
                 \cap\{f=t\}\cap\overline{Q_a}\bigr)=0.
\end{equation}
Such $e$ exists. Indeed, let $A\subset\mathbb R^3$
be a countably $2$-rectifiable set with
$\mathcal H^2(A)<\infty$, and let $\nu_A$
denote a measurable choice of unit normal
to its approximate tangent plane, defined
$\mathcal H^2$-almost everywhere on $A$.
Then
\begin{equation}\label{eq:interp-v13-normal-criterion}
\mathcal H^2(A\cap\{e\cdot x=t\})>0
\ \Longrightarrow\
\mathcal H^2\bigl(A\cap\{\nu_A=\pm e\}\bigr)>0.
\end{equation}
Since $\mathcal H^2(A)<\infty$, the right-hand
condition holds for at most countably many
directions $e\in\mathbb S^2$.
Applying this observation to
$S$, $\partial^*E_0$, and $\partial^*E_1$
in the chosen coordinates, we obtain the
desired direction $e$.

Choose $b_a^-<\inf_{Q_a}f\le\sup_{Q_a}f<b_a^+$.
For each $t\in[b_a^-,b_a^+]$, define
\begin{equation}\label{eq:interp-moving-cut}
\begin{aligned}
Q_{a,t}&:=Q_a\cap\{f<t\},\\
R_{a,t}&:=R_{a-1}\cup Q_{a,t},\\
E^{a,t}&:=(E_1\cap R_{a,t})
\cup(E_0\setminus R_{a,t}).
\end{aligned}
\end{equation}
This defines a map
$t\mapsto E^{a,t}$ from $[b_a^-,b_a^+]$
into $\mathcal C(M)$.

Then $E^{a,b_a^-}=E^{a-1}$,
$E^{a,b_a^+}=E^a$, and
\begin{equation}\label{eq:interp-v13-symmetric-difference}
 E^{a,t}\triangle E_0\subset G,
 \quad E^{a,t}\triangle E_1\subset G,
 \quad\Vol(E^{a,t}\triangle E_j)\le\delta.
\end{equation}
Let $T_{a,t}:=\psi(\psi^{-1}(Q_a)\cap\{e\cdot z=t\})$.
Since maps $\psi$ have uniformly bounded
$C^2$ norms,then for all $p\in M$ and $r>0$ we have,
\begin{equation}\label{eq:interp-moving-face-area}
 \mathcal H_g^2(T_{a,t}\cap B_r(p))\le Cr^2,
 \qquad\mathcal H_g^2(T_{a,t})\le C\rho^2.
\end{equation}
Since $\partial^*R_{a,t}\subset S\cup T_{a,t}$ , formula
\eqref{eq:interp-v13-perimeter-formula} yields
\begin{align}
 \Fphi(E^{a,t})
 &\le\Fphi(E_0)+\sum_{b<a}\Delta_b
   +\Fphi(E_1;Q_{a,t})-\Fphi(E_0;Q_{a,t})\notag\\
 &\quad+\lambda\mathcal H_g^2(S\cap G^{(1)})
   +\lambda\mathcal H_g^2(T_{a,t})\notag\\
 &\le\max\{\Fphi(E_0),\Fphi(E_1)\}
      +C\bigl(\delta/\rho+(C_0+1)\rho^2\bigr).
 \label{eq:interp-intermediate-energy}
\end{align}
Here the second inequality follows from
\eqref{eq:interp-v13-partial-sums},
\eqref{eq:interp-cell-perimeter}, and
\eqref{eq:interp-moving-face-area},
using $Q_{a,t}\subset Q_a$.

\smallskip\noindent
\textbf{Step 4. $\mathbf F$-continuity.}
Keep the coordinate map $\psi:U\subset\mathbb R^3\to M$ and
$e\in\mathbb S^2$ from Step~3. Set
\[
 \widehat Q_a:=\psi^{-1}(Q_a),\qquad
 \widehat E_j:=\psi^{-1}(E_j\cap\psi(U))\quad(j=0,1),\qquad
 \widehat G:=\widehat E_0\triangle\widehat E_1.
\]
We regard these as subsets of $\mathbb R^3$;
$\widehat Q_a\Subset U$ is a Lipschitz domain.
For a measurable $A\subset\mathbb R^3$, define
\[
 A^{(i)}:=\left\{z:\lim_{r\downarrow0}
   \frac{\mathcal L^3(A\cap B_r(z))}{\mathcal L^3(B_r(z))}=i\right\}
 \quad(i=0,1),\qquad
 \partial^e A:=\mathbb R^3\setminus(A^{(0)}\cup A^{(1)}).
\]
By \cite[Theorems~16.2]{Mag12},
$\mathcal H^2(\partial^e A\setminus\partial^*A)=0$
for every Caccioppoli set.

Let
$w^\sharp:=(\one_{\widehat E_1^{(1)}}-\one_{\widehat E_0^{(1)}})
\one_{\widehat Q_a^{(1)}},$
and let $w$ denote the $L^1(\mathbb R^3)$
equivalence class of $w^\sharp$.
Then $w\in BV(\mathbb R^3)$, and its
distributional derivative $Dw$ is an
$\mathbb R^3$-valued Radon measure.
Set
\[
D_e w:=e\cdot Dw,\qquad
\mu:=|D_e w|,\qquad
P_t:=\{z\in\mathbb R^3:e\cdot z=t\}
\quad(t\in\mathbb R).
\]
then we have,
\[
\mu\ll\mathcal H^2\llcorner
\Big(
\big[(\partial^*\widehat E_0
\cup\partial^*\widehat E_1)
\cap\overline{\widehat Q_a}\big]
\cup\partial\widehat Q_a
\Big).
\]
Thus by \eqref{eq:interp-v13-generic-direction} and \cite[Theorems~16.2]{Mag12} we obtain

\begin{equation}\label{eq:interp-v13-no-atomic-slices}
\mu(P_t)=0,\qquad
\mathcal H^2\bigl(
P_t\cap\overline{\widehat Q_a}\cap
(\partial^e\widehat E_0\cup\partial^e\widehat E_1
\cup\partial^e\widehat Q_a)
\bigr)=0,
\quad\text{for every }t\in\mathbb R.
\end{equation}

Recall that $w$ has an approximate limit $c$ at $z$
if
\[
\lim_{r\downarrow0}
\frac{1}{\mathcal L^3(B_r(z))}
\int_{B_r(z)}|w-c|\,\dd\mathcal L^3=0.
\]

Let $S_w$ be the set of points where $w$ has no approximate
limit, and let $\widetilde w(z)$ be this limit for $z\notin S_w$.
For $\nu\in\mathbb S^2$, set
$B_r^\pm(z,\nu):=B_r(z)\cap\{x:\pm(x-z)\cdot\nu>0\}$.
The approximate jump set $J_w\subset S_w$ consists of the points
$z$ for which there exist $\nu_w(z)\in\mathbb S^2$ and
$w^+(z),w^-(z)\in\mathbb R$, with $w^+(z)\ne w^-(z)$, such that
\[
 \lim_{r\downarrow0}
 \frac{1}{\mathcal L^3(B_r^\pm(z,\nu_w(z)))}
 \int_{B_r^\pm(z,\nu_w(z))}
 |w(x)-w^\pm(z)|\,\dd\mathcal L^3(x)=0.
\]
We now introduce the precise representative of $w$ appear in
\cite[Corollary~3.80]{AFP00}. Define
\[
 w^*(z):=\begin{cases}
  \widetilde w(z),&z\notin S_w,\\
  \dfrac{w^+(z)+w^-(z)}{2},&z\in J_w.
 \end{cases}
\]
By \cite[Theorem~3.78]{AFP00}, the set
$N_w:=S_w\setminus J_w$ satisfies $\mathcal H^2(N_w)=0$.
Thus $w^*$ is defined on $\mathbb R^3\setminus N_w$.
With $\pi_e(z):=z-(e\cdot z)e$, we have
$\mathcal H^2(\pi_e(N_w))=0$ .
In particular, $w^*(y+\tau e)$ is defined for every
$\tau\in\mathbb R$ whenever $y\in e^\perp\setminus\pi_e(N_w)$.

We next show that $w^*$ and $w^\sharp$ agree on each $P_t$
up to an $\mathcal H^2$-null set. For
$q\in L^1_{\mathrm{loc}}(\mathbb R^3)$, write
$\langle q\rangle_{r,z}:=\mathcal L^3(B_r(z))^{-1}
\int_{B_r(z)}q\,\dd\mathcal L^3$.
Fix $t\in\mathbb R$ and set
$Z_t:=P_t\cap\overline{\widehat Q_a}\cap
(\partial^e\widehat E_0\cup\partial^e\widehat E_1
\cup\partial^e\widehat Q_a)$.
By the preceding estimate, $\mathcal H^2(Z_t)=0$.
For $z\in(P_t\cap\overline{\widehat Q_a})\setminus Z_t$,
we have
\[
 \begin{aligned}
 \langle|w-(\one_{\widehat E_1^{(1)}}(z)-\one_{\widehat E_0^{(1)}}(z))\one_{\widehat Q_a^{(1)}}(z)|\rangle_{r,z}
 &\le\sum_{j=0}^1
   \langle|\one_{\widehat E_j}-\one_{\widehat E_j^{(1)}}(z)|\rangle_{r,z}
   +\langle|\one_{\widehat Q_a}-\one_{\widehat Q_a^{(1)}}(z)|\rangle_{r,z}
   \xrightarrow[r\downarrow0]{}0.
 \end{aligned}
\]
Hence $\widetilde w(z)=(\one_{\widehat E_1^{(1)}}(z)-\one_{\widehat E_0^{(1)}}(z))\one_{\widehat Q_a^{(1)}}(z)=w^\sharp(z)$ and
$w^*(z)=w^\sharp(z)$. If $z\notin\overline{\widehat Q_a}$,
then $w=0$ in a neighborhood of $z$, so
$w^*(z)=w^\sharp(z)=0$. Thus
$S_w\cap P_t\subset Z_t$, and, since $J_w\subset S_w$,
\[
 \mathcal H^2(J_w\cap P_t)
 \le\mathcal H^2(S_w\cap P_t)
 \le\mathcal H^2(Z_t)=0.
\]
Thus we have proved
\[
 w^*|_{P_t}=w^\sharp|_{P_t}
 \quad\mathcal H^2\text{-a.e. on }P_t,
 \qquad\text{for every }t\in\mathbb R.
\]

By the BV slicing theorem and the precise representative result
\cite[Theorems~3.103 ]{AFP00}, there exists
$Y_0\subset e^\perp$, independent of $s,t\in\mathbb R$, with
$\mathcal H^2(e^\perp\setminus Y_0)=0$, such that for every
$y\in Y_0$ the pointwise function
$v_y(\tau):=w^*(y+\tau e)$ belongs to $BV(\mathbb R)$ and for every Borel
$B\subset\mathbb R$,
\[
 \int_{e^\perp}|Dv_y|(B)\,\dd\mathcal H^2(y)
 =\mu(\{z\in\mathbb R^3:e\cdot z\in B\}),
\]
Thus for every fixed $t\in\mathbb R$, \eqref{eq:interp-v13-no-atomic-slices}
yields
\[
 0=\mu(P_t)
 =\int_{e^\perp}|Dv_y|(\{t\})\,\dd\mathcal H^2(y).
\]
Moreover, by \cite[Corollary~3.80]{AFP00},
for every $y\in Y_0$, $v_y$ is a good representative
of its one-dimensional $L^1$ equivalence class
(see \cite[p.~136]{AFP00} for the definition).
Consequently, for every $s<t$,
\[
 \begin{aligned}
 |Dv_y|((s,t))
 &=\sup_{\substack{m\ge2\\s<\tau_1<\cdots<\tau_m<t}}
   \sum_{i=1}^{m-1}|v_y(\tau_{i+1})-v_y(\tau_i)|.
 \end{aligned}
\]By \cite[Theorem~3.28(b)]{AFP00}, $v_y$ is continuous at
$t$ whenever $|Dv_y|(\{t\})=0$.
Combining this with the fact $
 w^*|_{P_t}=w^\sharp|_{P_t}$
 $\mathcal H^2\text{-a.e. on }P_t$
 for every $t\in\mathbb R$,we deduce that for any fixed $s<t$
 there is a set
$Y_{t,s}\subset Y_0$ with $\mathcal H^2(e^\perp\setminus Y_{t,s})=0$
, with
$w_t(y):=w^\sharp(y+te)$,for every $y\in Y_{t,s}$ we have
\[
 |w_t(y)-w_s(y)|=|v_y(t)-v_y(s)|
 \le |Dv_y|((s,t)).
\]
Integrating in $y$, we obtain
\begin{equation}\label{eq:interp-slice-continuity}
 \begin{aligned}
 \|w_t-w_s\|_{L^1(e^\perp)}
 &\le\int_{e^\perp}|Dv_y|((s,t))\,\dd\mathcal H^2(y)\\
 &=\mu(\{z:s<e\cdot z<t\}).
 \end{aligned}
\end{equation}
Since $\mu(P_t)=0$ for every $t$,we have
\begin{equation}\label{eq:I4 convergence}
\|w_{t_n}-w_t\|_{L^1(e^\perp)}\to0 \qquad \text{whenever} \quad t_n\to t.
\end{equation}
It is easy to see $E^{a,t}$ is continuous in
$L^1(M)$ .To show the $\mathbf{F}$-continuity of $E^{a,t}$ is,it suffice to prove $|\partial E^{a,t_n}|\rightarrow|\partial E^{a,t}|$ as varifolds whenever $t_n \rightarrow t$.
By \eqref{eq:interp-v13-boundary-formula},
\begin{equation}\label{eq:interp-v13-varifold-split}
 \begin{aligned}
 \mathbf M (\partial E^{a,t})&=I_1(t)+I_2(t)+I_3(t)+I_4(t),\\
 I_1(t)&:=\mathcal H_g^2(\partial^*E_1\cap R_{a,t}^{(1)}),\qquad
 I_2(t):=\mathcal H_g^2(\partial^*E_0\cap R_{a,t}^{(0)}),\\
 I_3(t)&:=\mathcal H_g^2(\partial^*R_{a,t}\cap S\cap G^{(1)}),\qquad
 I_4(t):=\mathcal H_g^2(T_{a,t}\cap G^{(1)}).
 \end{aligned}
\end{equation}
For $t_n\to t$, define the compact set
$K_n:=\overline{Q_a}\cap\{|f-t|\le|t_n-t|\}$ and the  measure
$\mu_{\mathrm{fix}}:=\mathcal H_g^2\llcorner S
 +\mathcal H_g^2\llcorner\partial^*E_0
 +\mathcal H_g^2\llcorner\partial^*E_1$.
Equation \eqref{eq:interp-v13-generic-direction} gives
$\mu_{\mathrm{fix}}(\overline{Q_a}\cap\{f=t\})=0$, hence
$\mu_{\mathrm{fix}}(K_n)\to0$.
Moreover, $R_{a,t_n}=R_{a,t}$ locally
outside $K_n$. Their density-zero and density-one sets, as well
as their reduced boundaries, thus agree outside $K_n$. Consequently,
\begin{equation}\label{eq:interp-v13-fixed-continuity}
 |I_j(t_n)-I_j(t)|\le\mu_{\mathrm{fix}}(K_n)
 \longrightarrow0\qquad(j=1,2,3).
\end{equation}

To treat $I_4$, put
$D_{a,t}:=\{y\in e^\perp:y+te\in\widehat Q_a\}$ and
$\gamma_t(y):=\psi(y+te)$ for $y\in D_{a,t}$.
Let $J_{\psi,t}(y):=J_2(D\psi_{y+te}|_{e^\perp})$
be the two-dimensional Jacobian of $\gamma_t$ 
At a point $z\notin\partial^e\widehat E_0\cup\partial^e\widehat E_1$,
 we have
\[
 \left|\langle\one_{\widehat G}\rangle_{r,z}
 -|\one_{\widehat E_1^{(1)}}(z)-\one_{\widehat E_0^{(1)}}(z)|\right|
 \le\sum_{j=0}^1\langle|\one_{\widehat E_j}-\one_{\widehat E_j^{(1)}}(z)|\rangle_{r,z}
 \xrightarrow[r\downarrow0]{}0.
\]
Thus $\one_{\widehat G^{(1)}}=|\one_{\widehat E_1^{(1)}}-\one_{\widehat E_0^{(1)}}|$
outside $\partial^e\widehat E_0\cup\partial^e\widehat E_1$. By \eqref{eq:interp-v13-no-atomic-slices} and the fact $\psi$
 preserves density-zero and density-one points, 
\[
 |w_t(y)|=\one_{D_{a,t}}(y)
 \one_{G^{(1)}}(\psi(y+te))
 \quad\mathcal H^2\text{-a.e. }y\in e^\perp,
 \qquad\text{for every }t.
\]
The area formula for $\gamma_t$ now gives
\begin{equation}\label{eq:interp-v13-moving-varifold}
 \begin{aligned}
 I_4(t)
 &=\int_{D_{a,t}}\one_{G^{(1)}}(\psi(y+te))
     J_{\psi,t}(y)\,\dd\mathcal H^2(y)\\
 &=\int_{e^\perp}|w_t(y)|J_{\psi,t}(y)\,\dd\mathcal H^2(y).
 \end{aligned}
\end{equation}
For the second integral, the integrand is zero outside $D_{a,t}$.
Choose $\zeta\in C_c^\infty(U)$ with $\zeta=1$ near
$\overline{\widehat Q_a}$, and set
$\widetilde J_t(y):=\zeta(y+te)J_{\psi,t}(y)$ when $y+te\in U$,
and $\widetilde J_t(y):=0$ otherwise. Then
$I_4(t)=\int_{e^\perp}|w_t|\widetilde J_t\,\dd\mathcal H^2$;
$\|\widetilde J_{t_n}-\widetilde J_t\|_\infty\to0$ and
$\sup_n\|\widetilde J_{t_n}\|_\infty<\infty$. Hence by \eqref{eq:I4 convergence} we deduce
\[
 \begin{aligned}
 |I_4(t_n)-I_4(t)|
 &\le\|\widetilde J_{t_n}\|_\infty
       \|w_{t_n}-w_t\|_{L^1(e^\perp)}\\
 &\quad+\|\widetilde J_{t_n}-\widetilde J_t\|_\infty
       \|w_t\|_{L^1(e^\perp)}\longrightarrow0.
 \end{aligned}
\]
By \eqref{eq:interp-v13-varifold-split} and
\eqref{eq:interp-v13-fixed-continuity}, we obtain
$\mathbf M(\partial E^{a,t_n})\to
\mathbf M(\partial E^{a,t})$ whenever $t_n\to t$.
\cite[p.~63]{Pit81} then yields
$|\partial E^{a,t_n}|\rightharpoonup
|\partial E^{a,t}|$ as varifolds.

\smallskip\noindent
\textbf{Step 5. Perimeter and $\Aph$ estimates
with uniform mass-ratio control.}
Concatenating the paths $t\mapsto E^{a,t}$ for
$a=1,\ldots,N$ and reparametrizing, we obtain
an $\mathbf F$-continuous path
$[0,1]\ni s\mapsto E_s\in\mathcal C(M)$ with $E_{s=0}=E_0$ and $E_{s=1}=E_1$.
By 
\eqref{eq:interp-intermediate-energy} and
\eqref{eq:interp-v13-symmetric-difference},
\begin{equation}\label{eq:interp-v13-global-energy}
 \begin{gathered}
 \sup_s\Fphi(E_s)
 \le\max\{\Fphi(E_0),\Fphi(E_1)\}+C\delta^{2/3},\\
 \sup_s\Vol(E_s\triangle E_j)\le\delta\quad(j=0,1),\\
 \left|\int_{E_s}h\,\dd V_g-\int_{E_j}h\,\dd V_g\right|
 \le H\delta.
 \end{gathered}
\end{equation}
Choose $j_*\in\{0,1\}$ with
$\Fphi(E_{j_*})=\max_j\Fphi(E_j)$. Then
\begin{equation}\label{eq:interp-v13-apmc-energy}
 \begin{aligned}
 \Aph(E_s)
 &\le\Fphi(E_{j_*})+C\delta^{2/3}
         -\int_{E_{j_*}}h\,\dd V_g+H\delta\\
 &\le\max_{j=0,1}\Aph(E_j)+C\delta^{2/3}+H\delta.
 \end{aligned}
\end{equation}

For $p\in M$ and $0<r<r_0$,by \eqref{eq:interp-v13-boundary-formula},
\begin{align}
 \Fphi(E_s;B_r(p))
 &\le\sum_{j=0}^1\Fphi(E_j;B_r(p))
 +\lambda\mathcal H_g^2(S\cap G^{(1)}\cap B_r(p))\notag\\
 &\quad+\lambda\mathcal H_g^2(T_{a,t}\cap B_r(p)).
 \label{eq:interp-local-decomposition}
\end{align}
For $0<r\le\rho$, use
\eqref{eq:interp-interface-size} and
\eqref{eq:interp-moving-face-area}:
\begin{equation}\label{eq:interp-v13-small-radii}
 \mathcal H_g^2(S\cap G^{(1)}\cap B_r(p))
 +\mathcal H_g^2(T_{a,t}\cap B_r(p))\le Cr^2.
\end{equation}
For $\rho<r<r_0$, use the total areas bound of $S\cap G^{(1)}$ and $T_{a,t}$
in \eqref{eq:interp-interface-size} and
\eqref{eq:interp-moving-face-area}:
\begin{equation}\label{eq:interp-v13-large-radii}
 \begin{aligned}
 &\mathcal H_g^2(S\cap G^{(1)}\cap B_r(p))
  +\mathcal H_g^2(T_{a,t}\cap B_r(p))\\
 &\qquad\le C\delta/\rho+C\rho^2
  \le C\rho^2\le Cr^2.
 \end{aligned}
\end{equation}
Combining these estimates with \eqref{eq:interp-hyp},
we obtain
\begin{equation}\label{eq:interp-v13-mass-ratio}
 \sup_{s\in[0,1]}\sup_{p\in M}\sup_{0<r<r_0}
 \frac{\Fphi(E_s;B_r(p))}{r^2}
 \le 2C_0+C=:C_I.
\end{equation}

Take $\omega(\delta):=C\delta^{2/3}+\delta$.
Equations \eqref{eq:interp-v13-global-energy},
\eqref{eq:interp-v13-apmc-energy}, and
\eqref{eq:interp-v13-mass-ratio} prove
\eqref{eq:interp-energy}--\eqref{eq:interp-prescribed-energy}.
\end{proof}

\begin{proposition}
\label{prop:joint-approximation}
Suppose that $\Phi$ satisfies
\eqref{eq:elliptic-class} and
$h\in C^\infty(M)$ satisfies
$\|h\|_{C^0(M)}\le H$.
If there exists a min--max sequence
$\{\Omega_i\}\subset\Pi(M)$ such that
$\sup_{i,t}\operatorname{MR}_{\Phi,r_0}
(\Omega_i(t))\le C_0$,
then there exists an $\mathbf F$-continuous
min--max sequence
$\{\Omega_i^*\}\subset\Pi(M)$ such that
$\sup_{i,t}\operatorname{MR}_{\Phi,r_0}
(\Omega_i^*(t))\le C_1$,
where $C_1$ depends only on
$(M,g,\lambda,C_0,r_0,H)$.
\end{proposition}

\begin{proof}
Choose $\delta_i\downarrow0$ and finite partitions
$0=t_{i,0}<\cdots<t_{i,N_i}=1$ such that
$\Vol(\Omega_i(t_{i,j})\triangle
\Omega_i(t_{i,j+1}))<\delta_i$.
Applying Lemma~\ref{lem:localized-interpolation}
successively to each pair of consecutive slices
$\Omega_i(t_{i,j})$ and $\Omega_i(t_{i,j+1})$
yields the proposition.
\end{proof}

\subsection{Deformation process}

For a $h$-APMC boundary $\Sigma_*=\partial E_*$ 
that is 2-unstable in an $\varepsilon$-neighborhood,
 let $c_0$, $F_v$, and $m(E')$ be the
corresponding notation associated with $\Sigma_*=\partial E_*$
as in Definition~\ref{def:apmc-k-unstable}.
For $E'\in B^{\bfF}_{2\varepsilon}(E_*)$ let
$\varphi_{E'}(u,s)$ be the flow on $B^2$ defined by
\begin{equation}\label{eq:parameter-negative-flow}
 \frac{\dd u}{\dd s}
 =-(1-|u|^2)\left.\nabla_v[\Aph(F_v(E'))]\right|_{v=u},
 \qquad \varphi_{E'}(u,0)=u.
\end{equation}
It depends continuously on $E'$, and
\begin{equation}\label{eq:parameter-energy-decrease}
 \frac{\dd}{\dd s}\Aph\bigl(F_{\varphi_{E'}(u,s)}(E')\bigr)
 =-(1-|\varphi_{E'}(u,s)|^2)
 \left|\left.\nabla_v[\Aph(F_v(E'))]
 \right|_{v=\varphi_{E'}(u,s)}\right|^2\le0.
\end{equation}

The following lemma can be proved by the same argument as
in \cite[Lemma~3.3 and Appendix~C]{Zho20}
(see also \cite[Lemma~4.5]{MN16}).
\begin{lemma}
\label{lem:apmc-parameter-escape}
For every $0<\delta<1/4$ there is $T<\infty$, depending on
$\delta,\varepsilon,E_*,\{F_v\},c_0$, such that
\begin{equation}\label{eq:uniform-escape}
 |u-m(E')|\ge\delta
 \quad\Longrightarrow\quad
 \Aph\bigl(F_{\varphi_{E'}(u,T)}(E')\bigr)
 <\Aph(E')-c_0/10
\end{equation}
for all $u\in B^2$ and $E'\in B^{\bfF}_{2\varepsilon}(E_*)$.
\end{lemma}

For $\mathscr U,\mathscr V\subset\Cacc$, write
$\bfF(\mathscr U,\mathscr V):=
\inf\{\bfF(E,G):E\in\mathscr U,\ G\in\mathscr V\}$.
Suppose that $\int_M h\,\dd V_g\geq 0$.
Let $\{\Omega_i\}_{i=1}^{\infty}$ be a
$\mathbf F$-continuous min-max sequence
with
$\lim_{i\to\infty}\max_{t\in[0,1]}
\Aph(\Omega_i(t))=\mathbf W_{\Phi,h}$.
Fix $\sigma>0$ with
$2\sigma<\mathbf W_{\Phi,h}$
and put
\begin{equation}\label{eq:deformation-high-set}
 X_{i,\sigma}:=
 \{t\in[0,1]:\Aph(\Omega_i(t))
 \ge \mathbf W_{\Phi,h}-\sigma\}.
\end{equation}
For all sufficiently large $i$, these sets
do not contain the endpoints of $[0,1]$.

\begin{proposition}
\label{prop:high-index-avoidance}
Suppose that $\Phi$ satisfies
\eqref{eq:elliptic-class},let $\{\Omega_i\}\subset\Pi(M)$ be $\bfF$-continuous min-max sequence and satisfy
$\sup_{i,t}\operatorname{MR}_{\Phi,r_0}(\Omega_i(t))\le C_0$.
Assume that:
\begin{enumerate}[label=\textup{(\alph*)}]
 \item $\Sigma_*=\partial E_*\in\mathcal P^{\Phi,h}$ is
 $2$-unstable;
 \item $K\subset\Cacc$ satisfies
 \begin{equation}\label{eq:deformation-protected-hypothesis}
 \bfF(E_*,K)>0,\qquad
 \bfF(\Omega_i(X_{i,\sigma}),K)>0\quad(i\ge i_0);
 \end{equation}
 \item $\Aph(E_*)=\mathbf W_{\Phi,h}$.
\end{enumerate}
Then, for every sufficiently small $\zeta>0$, there are
$\eta_*>0$, $j_0\in\mathbb N$, and a $\bfF$-continuous min-max sequence $\{\widetilde\Omega_i\}$
 such that:
\begin{enumerate}[label=\textup{(\roman*)}]

 \item for every $i\ge j_0$,
 \begin{equation}\label{eq:deform-protected-conclusion}
 \bfF\bigl(\widetilde\Omega_i(X_{i,\sigma}),
 K\cup B^{\bfF}_{\eta_*}(E_*)\bigr)>0,
 \qquad
 \inf_{t\in[0,1]}\bfF(\widetilde\Omega_i(t),E_*)\ge2\eta_*;
 \end{equation}
 \item with $r_1=r_0/(1+C\zeta)$ and
 $C_1=(1+C\zeta)^3C_0$,
 \begin{equation}\label{eq:deform-MR-conclusion}
 \sup_{i,t}\operatorname{MR}_{\Phi,r_1}
       (\widetilde\Omega_i(t))\le C_1.
 \end{equation}
\end{enumerate}
Here $C$ depends only on $(M,g,\lambda)$.

\end{proposition}

\begin{proof}
We adapt the proof strategies of
\cite[Theorem~3.4]{Zho20} and
\cite[Theorem~5.1]{MN16},
with additional control of the mass ratio.

By (a),$\Sigma_*=\partial E_*$ is $2$-unstable in some $\epsilon_0$ neighborhood,let $F_v$ be the
corresponding family of diffeomorphisms associated with $\Sigma_*=\partial E_*$as in Definition~\ref{def:apmc-k-unstable}.
For $s\in(0,1)$, set $G_v:=F_{sv}$.
Then $G_0=\operatorname{Id}$,
$G_{-v}=G_v^{-1}$, and
\[
D_v^2[\Aph(G_v(E'))]
=s^2\left.
D_w^2[\Aph(F_w(E'))]\right|_{w=sv}.
\]

\noindent Choose $s>0$ sufficiently small such that
\begin{equation}\label{eq:small-unstable-isotopies}
\begin{gathered}
\sup_{v\in B^2}
\bigl(\|G_v-\operatorname{Id}\|_{C^1}
+\|G_v^{-1}-\operatorname{Id}\|_{C^1}\bigr)
<\zeta,\\
\sup_{v\in B^2}
\bfF(G_v(E_*),E_*)<\bfF(E_*,K)/8
\quad\text{if }K\ne\varnothing.
\end{gathered}
\end{equation}
Fix such an $s$,
there exist $c_0\in(0,1)$ and
$\varepsilon>0$ such that
\eqref{eq:weak-unstable-concavity}
holds for $G_v$ on
$B^{\bfF}_{2\varepsilon}(E_*)$.
If $K\ne\varnothing$, put
$d_*:=\bfF(E_*,K)>0$.
By decreasing $\varepsilon$ further,
we may also require
\begin{equation}\label{eq:deformation-local-protection}
\begin{gathered}
B^{\bfF}_{2\varepsilon}(E_*)
\subset\{E':\Aph(E')>L-\sigma\},\qquad
2\varepsilon<
\min\{\bfF(E_*,\varnothing),\bfF(E_*,M)\},\\
\inf_{\substack{v\in B^2\\
E'\in B^{\bfF}_{2\varepsilon}(E_*)}}
\bfF(G_v(E'),K)>d_*/2
\quad\text{if }K\ne\varnothing.
\end{gathered}
\end{equation}

For each $i$ choose a finite partition
$0=t_{i,0}<\cdots<t_{i,N_i}=1$, with closed intervals
$I_{i,j}=[t_{i,j},t_{i,j+1}]$, such that
\begin{equation}\label{eq:deformation-fineness}
 \sup_{s,t\in I_{i,j}}\bfF(\Omega_i(s),\Omega_i(t))<\varepsilon/8
\end{equation}
Let $U_i$ be the union of the intervals $I_{i,j}$ for which
$\max_{t\in I_{i,j}}\bfF(\Omega_i(t),E_*)<2\varepsilon$.
Then $U_i\subset X_{i,\sigma}\subset(0,1)$, and
\begin{equation}\label{eq:cutoff-region}
 t\notin U_i\quad\Longrightarrow\quad
 \bfF(\Omega_i(t),E_*)\ge2\varepsilon-\delta_i
 >7\varepsilon/4.
\end{equation}
The same lower bound holds at boundary points of $U_i$ that
meet an interval not included in $U_i$.

Let $m(E')$ denotes the unique maximizer
of $v\mapsto\Aph(G_v(E'))$ on $B^2$,
and $\varphi_{E'}$ denotes the corresponding
parameter flow.
If $U_i \neq \varnothing$,let $m_i(t):=m(\Omega_i(t))$ on $U_i$,
this map is continuous. Choose $r_i\downarrow0$,
and a piecewise affine map $p_i:U_i\to\mathbb R^2$ with
$\|p_i-m_i\|_{C^0}<r_i/4$.
The image of $p_i$ is a finite union of line segments. Thus we
may choose $b_i\in B^2_{r_i/4}(0)\setminus p_i(U_i)$ and set
$u_i(t):=m_i(t)-p_i(t)+b_i$. Then
\begin{equation}\label{eq:avoid-moving-max}
 \sup_{U_i}|u_i|<r_i/2,\qquad
 \eta_i:=\min_{t\in U_i}|u_i(t)-m_i(t)|
       =\operatorname{dist}(b_i,p_i(U_i))>0.
\end{equation}

Choose a smooth cutoff function $\chi:[0,\infty)\to[0,1]$ equal to $1$
on $[0,3\varepsilon/2]$ and equal to $0$ on
$[7\varepsilon/4,\infty)$. On $U_i$ define
$H_i(t):=\chi(\bfF(\Omega_i(t),E_*))u_i(t)$ and extend $H_i$
by zero.
Let $T_i$ be supplied by
Lemma~\ref{lem:apmc-parameter-escape}
applied to the family $\{G_v\}$,
with $\varepsilon$ and $c_0$ fixed in Step~1
and $\delta=\min\{\eta_i/2,1/8\}$
, and put
\begin{equation}\label{eq:final-deform-parameter}
 D_i(t)=
 \begin{cases}
 \varphi_{\Omega_i(t)}\bigl(H_i(t),
       \chi(\bfF(\Omega_i(t),E_*))T_i\bigr),&t\in U_i,\\
 0,&t\notin U_i.
 \end{cases}
\end{equation}
 If $U_i=\varnothing$, put $D_i=0$.Set
$\widetilde\Omega_i(t):=G_{D_i(t)}(\Omega_i(t))$,then $\widetilde\Omega_i(t)$ is a $\bfF$-continuous sweepout.

By \eqref{eq:parameter-energy-decrease},
$\Aph(\widetilde\Omega_i(t))
\le\Aph(G_{H_i(t)}(\Omega_i(t)))$,combining with the fact
$\sup_t|H_i(t)|\le r_i$,we have
\begin{equation}\label{eq:initial-small-energy-error}
 \sup_t\left|\Aph(G_{H_i(t)}(\Omega_i(t)))
                    -\Aph(\Omega_i(t))\right|
 \longrightarrow0,
\end{equation}
Hence $\limsup_i\max_t\Aph(\widetilde\Omega_i(t))\le \mathbf W_{\Phi,h}$
and $\{\widetilde\Omega_i\}$ is a $\bfF$-continuous min-max sequence.

We use the observation in \cite[Lemma~3.2]{Zho20} and
\cite[Lemma~4.4]{MN16}: there is $\eta>0$ such that
\begin{equation}\label{eq:separation-observation}
 \begin{gathered}
 \bfF(E',E_*)\ge\varepsilon,\qquad
 \Aph(G_v(E'))\le\Aph(E')+\eta \qquad \text{for some $v\in B^2$}\\
 \Longrightarrow\quad \bfF(G_v(E'),E_*)\ge2\eta.
 \end{gathered}
\end{equation}
otherwise we can choose $v_j\to v \in B^2$ and $E'_j$ with
$\bfF(E'_j,E_*)\ge\varepsilon$,
$\Aph(G_{v_j}(E'_j))\le\Aph(E'_j)+j^{-1}$, and
$G_{v_j}(E'_j)\to E_*$ in $\bfF$-topology.
Since $G_{-v_j}=G_{v_j}^{-1}$,
$E'_j\to G_{-v}(E_*)$ in $\bfF$-topology,we have
$\Aph(E_*)\le\Aph(G_{-v}(E_*))$.
However, since $v=0$ is the unique maximizer of
$\Aph(G_v(E_*))$, we must have $v=0$,
which is a contradiction.

We now show that $\widetilde\Omega_i(t)$ stays
uniformly away from $E_*$ for all $t\in[0,1]$
for all sufficiently large $i$.
There are three cases:

\begin{enumerate}[label=\textup{(\alph*)}]
 \item If $t\notin U_i$, then
 $\widetilde\Omega_i(t)=\Omega_i(t)$ and their distance to
 $E_*$ is at least $7\varepsilon/4$.
 \item If $t\in U_i$ and $\bfF(\Omega_i(t),E_*)\ge\varepsilon$,
 then \eqref{eq:initial-small-energy-error} and
 \eqref{eq:separation-observation} give
 $\bfF(\widetilde\Omega_i(t),E_*)\ge2\eta$ for large $i$.
 \item If $\bfF(\Omega_i(t),E_*)<\varepsilon$, then $\chi(t)=1$.
 Equations~\eqref{eq:avoid-moving-max} and
 \eqref{eq:uniform-escape} give
 \[
 \Aph(\widetilde\Omega_i(t))
 <\Aph(\Omega_i(t))-c_0/10\le \mathbf W_{\Phi,h}-c_0/20
 \]
 for large $i$.By the $\bfF$-Continuity of $\Aph$ and the fact $\Aph(E_*)=W_{\Phi,h}$,there exists
 $\gamma>0$ such that
 $\bfF(\widetilde\Omega_i(t),E_*)\ge\gamma$.
\end{enumerate}
Choose $\eta_*>0$ with
$2\eta_*<\min\{7\varepsilon/4,2\eta,\gamma\}$,then we have $\bfF(\widetilde\Omega_i(t),E_*)\ge2\eta_*$.

For $K\ne\varnothing$, assumption~(b), the fact that the
sequence is unchanged outside $U_i$, and
\eqref{eq:deformation-local-protection} give
\begin{equation}\label{eq:deformation-preserves-K}
 \bfF(\widetilde\Omega_i(X_{i,\sigma}),K)
 \ge\min\{\bfF(\Omega_i(X_{i,\sigma}),K),d_*/2\}>0.
\end{equation}
hence we have proved (i).We next establish (ii),
for a diffeomorphism $F$, set
\[
 K_\Phi(F):=\sup_{(x,T)\in G_2(M)}
 \frac{\Phi(F(x),dF_xT)J_2(dF_x|_T)}{\Phi(x,T)},
 \qquad b:=\operatorname{Lip}(F^{-1}).
\]
Since $F^{-1}(B_r(p))\subset B_{br}(F^{-1}(p))$, the area
formula gives
\begin{align}
 \Fphi(F(E);B_r(p))
 &=\int_{G_2(F^{-1}(B_r(p)))}
   \Phi(F(x),dF_xT)J_2(dF_x|_T)\,
   \dd|\partial E|(x,T)\notag\\
 &\le K_\Phi(F)\Fphi(E;B_{br}(F^{-1}(p)))
 \le K_\Phi(F)b^2 C_0r^2\quad(0<r<r_0/b).
 \label{eq:diffeo-MR}
\end{align} 
By \eqref{eq:small-unstable-isotopies},
there exists a constant $C=C(M,g,\lambda)>0$
such that
$K_\Phi(G_v)\le 1+C\zeta$ and
$\operatorname{Lip}(G_v^{-1})\le 1+C\zeta$
uniformly for $v\in B^2$.
Combining these estimates with
\eqref{eq:diffeo-MR}, we obtain (ii).

\end{proof}

\begin{remark}
\label{rem:all interval}
If the second condition in assumption~(b) of the
above proposition holds with $[0,1]$ in place of
$X_{i,\sigma}$, then the first conclusion in
part~(i) also holds with $[0,1]$ in place of
$X_{i,\sigma}$.

\end{remark}

\subsection{The index bound for APMC surface}

Let $\mathcal S_0:=\{h\in C^\infty(M):h\text{ is Morse and }0
\text{ is a regular value of }h\}$. For fixed $h\in\mathcal S_0$,
let $\EE^\infty$ be the space of smooth even elliptic integrands and let $\mathscr R_h\subset\EE^\infty$ be the elliptic integrands such that $h$ is  $\Phi$-good and  every smooth closed almost-embedded $h$-APMC
boundary $\Sigma=\partial\Omega$ with respect to $\Phi$ is embedded and
$\operatorname{null}_{\Phi,h}(\Sigma)=0.$By
Theorem~\ref{thm:appH-fixed-h-good-pairs} we have $\mathscr R_h$ is a residual set of $\EE^\infty$.

\begin{theorem}
\label{thm:generic-APMC-index}
Fix $h\in\mathcal S_0$ with $\int_M h\,\dd V_g\geq 0$
and $\Phi\in\mathscr R_h$.
Let $\{\Omega_i\}\subset\Pi(M)$ be a $\bfF$-continuous min--max sequence with one common
mass-ratio bound, i.e., there exist $C_0>0$ and $r_0>0$ such that
\[
\sup_{i\in\mathbb N}\sup_{t\in[0,1]}
\operatorname{MR}_{\Phi,r_0}(\Omega_i(t))
\le C_0
\]
Then there is $E\in\Cacc$ such that:
\begin{enumerate}[label=\textup{(\roman*)}]
 \item $\Sigma:=\partial E$ is nonempty, smooth, closed,
 embedded, and $H_\Phi[\Sigma,\nu_E]=h|_\Sigma$;
 \item $\Aph(E)=\Wph$ and
 $\operatorname{index}_{\Phi,h}(\Sigma)\le1$;
 \item $(E,|\Sigma|)$ is a critical pair of $\{\Omega_i\}$;
 in particular $\operatorname{MR}_{\Phi,r_0}(|\Sigma|)\le C_0$.
\end{enumerate}
\end{theorem}

\begin{proof}
We adapt the proof strategies of
\cite[Theorem~3.4]{Zho20} and
\cite[Theorem~5.1]{MN16},
with additional control of the mass ratio.
Write $\mathscr C_0$ for the critical pairs of the given
sequence.
On the space $\Cacc\times\mathcal V_2(M)$, define
\[
\bfF^*((E,V),(G,W))
:=\Vol(E\triangle G)+\bfF_V(V,W).
\]
We identify each Caccioppoli set $E$ with the pair
$(E,|\partial E|)$ when using $\bfF^*$.
In particular, $\bfF^*(E,G)=\bfF(E,G)$
for $E,G\in\Cacc$.
Fix $C_*:=8C_0$, $r_*:=\frac{r_0}{2}$, and
$D:=\Wph+1+\|h\|_{C^0}\Vol(M)$.
Define
\[
 \mathscr W:=\{E\in\Cacc:
 \partial E\in\mathcal P^{\Phi,h},\
 \Aph(E)=\Wph,\ \Fphi(E)\le D,\
 \operatorname{MR}_{\Phi,r_*}(E)\le C_*\}.
\]

For every integer $I\ge0$, define
$\mathscr W^I:=\{E\in\mathscr W:
\operatorname{index}_{\Phi,h}(\partial E)\le I\}$.
By the fact that $\Phi\in\mathscr R_h$ and
part~(ii) of
Theorem~\ref{thm:finite-index-compactness},
the set $\mathscr W^I$ is finite.
Consequently, $\mathscr W$ and its subset
$\mathscr W_2:=\{E\in\mathscr W:
\operatorname{index}_{\Phi,h}(\partial E)\ge2\}$
are at most countable.

Choose $\zeta_\ell>0$ so small that
$\prod_{\ell=1}^\infty(1+C\zeta_\ell)\le2$,
where $C$ denotes the constant in
Proposition~\ref{prop:high-index-avoidance}.
It is enough to show that, for every $r>0$,
there is $E\in\mathscr W$ with
\begin{equation}\label{eq:generic-near-critical-goal}
 \operatorname{index}_{\Phi,h}(\partial E)\le1,
 \qquad \bfF^*(E,\mathscr C_0)<r.
\end{equation}

Fix $r>0$ and put
$\mathscr W(r):=\{E\in\mathscr W:
\bfF^*(E,\mathscr C_0)\ge r\}$.
As in \cite[Lemma~3.7]{Zho20}, there exist
$\varepsilon_0'>0$ and $i_0$ such that
\begin{equation}\label{eq:generic-initial-separation}
 \bfF^*(\Omega_i([0,1]),\mathscr W(r))
 >2\varepsilon_0'
 \quad(i\ge i_0).
\end{equation}
Otherwise choose $i_j\to\infty$,
$t_j\in[0,1]$, and $E_j\in\mathscr W(r)$ with
$\bfF^*(\Omega_{i_j}(t_j),E_j)\to0$
and
$\Aph(\Omega_{i_j}(t_j))\to\Wph$.
Hence, after passing to a subsequence,
$(\Omega_{i_j}(t_j),
|\partial\Omega_{i_j}(t_j)|)$
converges in $\bfF^*$ to an element of
$\mathscr C_0$, contradicting the
definition of $\mathscr W(r)$.

If $\mathscr W(r)\ne\varnothing$, choose
$0<\varepsilon_0<\varepsilon_0'$ avoiding
the countable set
$\{\bfF(E,\mathscr W(r)):E\in\mathscr W_2\}$
and set
\begin{equation}\label{eq:generic-protected-start}
 K_0:=\{G\in\Cacc:
 \bfF(G,\mathscr W(r))\le\varepsilon_0\}.
\end{equation}
Then
$\bfF(\Omega_i([0,1]),K_0)>0$
for $i\ge i_0$ by \eqref{eq:generic-initial-separation}and
$\mathscr W_2\cap\partial K_0=\varnothing$.
If $\mathscr W(r)=\varnothing$,
set $K_0=\varnothing$.

List
$\mathscr W_2\setminus K_0=\{E_1,E_2,\ldots\}$, and let
$\Omega_i^{(0)}(t):=\Omega_i(t)$.
We construct sequences
$\{\Omega_i^{(\ell)}(t)\}$ and sets $K_\ell\subset\Cacc$ with $K_\ell\subset K_{\ell+1}$ and satisfy
the following properties:
\begin{enumerate}[label=\textup{(\roman*)}]
 \item $\{\Omega_i^{(\ell)}\}$ is a
 $\bfF$-continuous min--max sequence
  and satisfies $\operatorname{MR}_{\Phi,r_\ell}(\Omega_i^{(\ell)}(t))
 \le C_0\prod_{k=1}^{\ell}(1+C\zeta_k)^3$,where 
 $r_\ell=r_0\prod_{k=1}^\ell(1+C\zeta_k)^{-1}$;
 \item $\bfF(\Omega_i^{(\ell)}([0,1]),K_\ell)>0$
 for all sufficiently large $i$;
 \item $E_1,\ldots,E_\ell\in\operatorname{int}K_\ell$;
 \item $K_\ell=(\bigcup_{q=1}^{\ell} B^{\bfF}_{\beta_q}(E_q))\bigcup K_0$ 
for some $\beta_q>0$, and
 no element of $\mathscr W_2$ satisfies
 $\bfF(E,E_q)=\beta_q$ for any $q$.
\end{enumerate}
Suppose step $\ell-1$ is complete.
If $E_\ell\in K_{\ell-1}$,
then (iv) and the choice of $K_0$
imply
$E_\ell\in\operatorname{int}K_{\ell-1}$,set $\{\Omega_i^{(\ell)}\}=\{\Omega_i^{(\ell-1)}\}$ and $K_{\ell}=K_{\ell -1}$.
Otherwise $\bfF(E_\ell,K_{\ell-1})>0$, apply
Proposition~\ref{prop:high-index-avoidance} and Remark~\ref{rem:all interval}
to $\{\Omega_i^{(\ell-1)}\}$
with $E_*=E_\ell$,
$K=K_{\ell-1}$, and
$\zeta=\zeta_\ell$,we obtain a $\bfF$-continuous min-max sequence $\{\Omega_i^{(\ell)}\}$ such that
for some $\eta_\ell>0$,
\[
 \bfF\bigl(\Omega_i^{(\ell)}([0,1]),
 K_{\ell-1}\cup
 B^{\bfF}_{\eta_\ell}(E_\ell)\bigr)>0
 \quad\text{for all sufficiently large }i.
\]
Choose $0<\beta_\ell<\eta_\ell$ with
$\beta_\ell\notin
\{\bfF(E,E_\ell):E\in\mathscr W_2\}$
and set
$K_\ell:=K_{\ell-1}\cup
B^{\bfF}_{\beta_\ell}(E_\ell)$.

Now choose
$i(\ell)\uparrow\infty$ so that
\[
 \max_t\Aph(\Omega_{i(\ell)}^{(\ell)}(t))
 \le \Wph+\ell^{-1},
 \qquad
 \bfF(\Omega_{i(\ell)}^{(\ell)}
 ([0,1]),K_\ell)>0,
\]
and put
$\widehat\Omega_\ell
:=\Omega_{i(\ell)}^{(\ell)}$.Then we have:
\begin{enumerate}[label=\textup{(\roman*)}]
 \item $\{\widehat\Omega_\ell\ \}$
 is a $\bfF$-continuous min-max sequence;
 \item
 $\sup_{\ell,t}
 \operatorname{MR}_{\Phi,r_*}
 (\widehat\Omega_\ell(t))\le C_*$;
 \item No sequence of  pairs
 $(\widehat\Omega_{\ell_j}(t_j),
 |\partial\widehat\Omega_{\ell_j}(t_j)|)$,
 with $\ell_j\to\infty$, converges in
 $\bfF^*$ to any
 $E\in\mathscr W_2\cup\mathscr W(r)$.
\end{enumerate}

Theorem~\ref{thm:apmc-minmax}
applied to $\{\widehat\Omega_\ell\}$
provides a critical pair
$(E,|\partial E|)$ for $\{\widehat\Omega_\ell\}$ with $E\in\mathscr W$.
By (iii),
$E\notin\mathscr W_2\cup\mathscr W(r)$,which proves
\eqref{eq:generic-near-critical-goal}.
\end{proof}

We now extend the generic index bound to arbitrary
elliptic integrands.

\begin{theorem}
\label{thm:APMC-index}
Let $(M^3,g)$ be a closed Riemannian manifold, let $\Phi$ be a elliptic integrand satisfying \eqref{eq:elliptic-class},
and let $h\in C^\infty(M)$ be $\Phi$-good with
$\int_M h\,\dd V_g\geq 0$ and $\|h\|_{C^0(M)}\le\Lambda$
for some $\Lambda>0$.
Then there are $E\in\Cacc$ and a nonzero smooth closed
almost-embedded $h$-APMC boundary $\Sigma=\partial E$ with $H_\Phi[\Sigma,\nu_E]=h|_\Sigma$, where $\nu_E$ is the outer unit normal of $E$ understood sheet by sheet as in Section~\ref{subsec:anisotropic-pmc}, and with
\begin{equation}\label{eq:index-upper}
 \Aph(E)=\Wph,\qquad
 \operatorname{index}_{\Phi,h}(\Sigma)\le1.
\end{equation}
Moreover, for some $C(M,g,\lambda,\Lambda)$,
\[
\operatorname{MR}_{\Phi,\operatorname{inj}(M)/3}(E)\le C.
\]
\end{theorem}

\begin{proof}
Since $h$ is $\Phi$-good, it belongs to $\mathcal S_0$.
By Theorem~\ref{thm:appH-fixed-h-good-pairs},we can choose
$ \Phi_j\in\mathscr R_h$,such that
$ \Phi_j\longrightarrow\Phi\quad\text{in }C^\infty(UM).$
And thus we have  $\mathbf W_{\Phi_j,h}\to\Wph$.

For each $j$, Theorem~\ref{thm:MR-ONVP} and
Proposition~\ref{prop:joint-approximation}
yield an $\mathbf F$-continuous min--max sequence
$\{\Omega_i^{(j)}\}$ for $(\Phi_j,h)$
such that
$\sup_{j,i,t}
\operatorname{MR}_{\Phi_j,\operatorname{inj}(M)/3}
(\Omega_i^{(j)}(t))
\le C$,
where $C=C(M,g,\lambda,\Lambda)>0$.
Applying Theorem~\ref{thm:generic-APMC-index}
to these sequences, we obtain smooth, closed,
embedded $h$-APMC boundaries
$\Sigma_j=\partial E_j$ satisfying

\begin{equation}\label{eq:generic-approx-solutions}
\mathcal A_{\Phi_j,h}(E_j)=\mathbf W_{\Phi_j,h},
\quad
\operatorname{index}_{\Phi_j,h}(\Sigma_j)\le1,
\quad
\operatorname{MR}_{\Phi_j,\operatorname{inj}(M)/3}(E_j)\le C.
\end{equation}

Applying Theorem~\ref{thm:varying_integrands_compactness}
to the sequence $\{E_j\}$, we may pass to a subsequence,
without relabeling, such that $E_j\to E$ as currents and
$|\Sigma_j|\rightharpoonup|\Sigma|$ as varifolds.
 where
$\Sigma=\partial E$ is a smooth closed almost-embedded
$h$-APMC boundary and
\[
 \mathcal A_{\Phi,h}(E)=\Wph,
 \quad
 \operatorname{index}_{\Phi,h}(\Sigma)\le1,
 \quad
 \operatorname{MR}_{\Phi,\operatorname{inj}(M)/3}(E)\le C
\]

\end{proof}

We are now ready to prove Theorem~\ref{thm:main-arbitrary}.

\begin{proof}[Proof of Theorem~\ref{thm:main-arbitrary}]
Fix a $\Phi$-good function $h$ with $\int_M h\,\dd V_g\geq 0$
(replacing $h$ by $-h$ if necessary) and
choose a sequence $a_j>0$ with $a_j\to0$
, let $h_j:=a_jh$.
By Theorem~\ref{thm:APMC-index},
for each $j$ there exist $E_j\in\Cacc$
and a nonzero smooth closed almost-embedded
$h_j$-APMC boundary $\Sigma_j=\partial E_j$
such that
$\mathcal A_{\Phi,h_j}(E_j)=\mathbf W_{\Phi,h_j}$,
and $\operatorname{index}_{\Phi,h_j}(\Sigma_j)\le1$.
Moreover,
$\operatorname{MR}_{\Phi,\operatorname{inj}(M)/3}
(\Sigma_j)\le C$,
where $C=C(M,g,\lambda)$
for all sufficiently large $j$.

Applying part~(iii) of
Theorem~\ref{thm:finite-index-compactness}
to the sequence $\{E_j\}$, we may pass to a subsequence,
without relabeling, such that
$|\Sigma_j|\rightharpoonup V$ as varifolds,
where $\Sigma:=\operatorname{spt}\|V\|$
is a smooth, closed, embedded $\Phi$-minimal surface,
possibly with integer multiplicity.
Moreover, $\operatorname{index}_{\Phi}(\Sigma)\le1$
and $\Fphi(V)=\Wphi>0$.

\end{proof}

\section{Multiplicity-one convergence for anisotropic min--max surfaces}
\label{sec:multiplicity}

In this section, we establish multiplicity-one convergence
for anisotropic minimal surfaces, following the approach
developed by Zhou \cite{Zho20} in the isotropic setting.

Throughout this section, $M^3$ is a closed Riemannian manifold, and $\Phi$
satisfies \eqref{eq:elliptic-class}. We set $r_*:=\operatorname{inj}(M)/3$ and
$\eps_j:=2^{-j}$. For a one-sided embedded surface $S$,
$\pi:\widetilde S\to S$ denotes its orientation double cover,
$\tau$ its deck map, and $J_\Phi^{\widetilde S}$ the scalar operator
with respect to the tautological unit normal. Since $\Phi$ is even,
$J_\Phi^{\widetilde S}$ commutes with $\tau$.

\begin{definition}[Strongly bumpy integrands]
\label{def:strong-bumpy}
An elliptic integrand $\Phi\in\EE^\infty$ is called
\emph{strongly bumpy} if the following hold:
\begin{enumerate}[label=\textup{(\roman*)}]
\item every smooth closed simple $\Phi$-minimal immersion
has zero Jacobi nullity;
\item if $S\subset M$ is a smooth closed embedded one-sided
$\Phi$-minimal surface, then
\[
\ker J_\Phi^{\widetilde S}=\{0\}.
\]
\end{enumerate}
\end{definition}

\noindent We denote the strong bumpy metric by $\mathscr B_*$,by Remark~\ref{thm:strong-bumpy}, $\mathscr B_*$ is residual in $\EE^\infty$.

\vspace{5pt}
For $L,C_0>0$ and $I\in\mathbb N$, write
\begin{equation}
\begin{split}
\mathscr K_\Phi(L,I,C_0):=\{S\subset M:\;&S\text{ is connected,
 smooth, closed, embedded, and }\Phi\text{-minimal},\\
&\Fphi(|S|)\le L,\quad \operatorname{ind}_\Phi(S)\le I,\\
&\operatorname{MR}_{\Phi,r_*}(|S|)\le C_0\}.
\end{split}
\label{eq:mo-candidates}
\end{equation}

\begin{lemma}[Choice of one prescription]
\label{lem:mo-forcing}
Let $\Phi\in\mathscr B_*$ and fix $L,C_0>0$ and $I\in\mathbb N$.
Then there exists a nonempty $C^\infty$-open set
$\mathscr U_{\Phi,L,I,C_0}\subset C^\infty(M)$
such that, for every $h\in\mathscr U_{\Phi,L,I,C_0}$,
,
\begin{equation}
\int_Mh\,\dd V_g>0,
\qquad h|_S\not\equiv0
\quad(S\in\mathscr K_\Phi(L,I,C_0)),
\label{eq:mo-h-positive}
\end{equation}
and the unique solution of
\begin{equation}
\begin{cases}
J_\Phi^S z_S=2h|_S,&S\text{ two-sided},\\
J_\Phi^{\widetilde S}z_S=2h|_S\circ\pi,
\quad z_S\circ\tau=z_S,&S\text{ one-sided},
\end{cases}
\label{eq:mo-forced-equation}
\end{equation}
changes sign on $S$ or $\widetilde S$, respectively.

\end{lemma}

\begin{proof}

By Theorem~\ref{thm:minimal-index-compactness} and the strongly bumpy property we have $\mathscr K_\Phi(L,I,C_0)$ is finite.

Write $\mathscr K_\Phi(L,I,C_0)=\{S_1,\ldots,S_N\}$
and choose mutually disjoint open sets
$U_i^+,U_i^-\Subset S_i$ with
$U_i^\pm\cap S_a=\varnothing$ for $a\ne i$.
Choose smooth functions $f_i^+,f_i^-$ supported
in these sets with $f_i^+\ge0$, $f_i^-\le0$,
$f_i^+\not\equiv0$, and $f_i^-\not\equiv0$.
Set $f_i=f_i^++f_i^-$.

\vspace{5pt}
If $S_i$ is one-sided, let
$\pi_i:\widetilde S_i\to S_i$ be its orientation
double cover, with deck transformation $\tau_i$,
and define
$\widetilde f_i=f_i\circ\pi_i$.
Then $\widetilde f_i\circ\tau_i=\widetilde f_i$,
and $J_\Phi^{\widetilde S_i}\widetilde f_i$
is also $\tau_i$-invariant.
Hence we can choose a smooth function
$h_i$ on $S_i$ satisfying
\[
h_i\circ\pi_i
=\tfrac12 J_\Phi^{\widetilde S_i}
\widetilde f_i.
\]
If $S_i$ is two-sided, set
$h_i=\tfrac12 J_\Phi^{S_i}f_i$.
In either case, $h_i$ is supported in
$U_i^+\cup U_i^-$.

\vspace{5pt}
Extend each $h_i$ to a smooth function
$\widehat h_i$ on $M$, supported in mutually
disjoint neighborhoods of their supports
and vanishing on $S_a$ for $a\ne i$.
Set $h_0=\sum_{i=1}^N\widehat h_i$,
we can
add, if necessary, a nonnegative smooth function
supported in $M\setminus\bigcup_iS_i$
so that $\int_Mh_0\,\dd V_g>0$.

\vspace{5pt}
By Proposition~\ref{thm:strong-bumpy},
$J_\Phi^{S_i}$ is invertible if $S_i$ is
two-sided, while $J_\Phi^{\widetilde S_i}$
restricted to $\tau_i$-invariant functions
is invertible if $S_i$ is one-sided.
Since $h_0|_{S_i}=h_i$, the unique solution
of \eqref{eq:mo-forced-equation} for $h_0$
is $f_i$ on $S_i$ if $S_i$ is two-sided,
and $\widetilde f_i$ on $\widetilde S_i$
if $S_i$ is one-sided.
By standard elliptic  theory, these solutions
depend continuously on $h_0$ from
$C^{0,\alpha}(M)$ to $C^{2,\alpha}(S_i)$
in the two-sided case, and to
$C^{2,\alpha}(\widetilde S_i)$ in the
one-sided case.
Since $f_i$ is positive and negative at
suitable points of $S_i$ when $S_i$ is two-sided, and
$\widetilde f_i=f_i\circ\pi_i$ has the same
property on $\widetilde S_i$ when $S_i$ is one-sided, these sign
conditions, together with
$\int_M h_0\,\dd V_g>0$, persist in a
$C^\infty$-open neighborhood $\mathscr U$
of $h_0$.

\end{proof}

\begin{theorem}[Multiplicity-one convergence and first width]
\label{thm:multiplicity-one}
There is a residual set $\mathscr G_{\rm mo}\subset\EE^\infty$
such that every $\Phi\in\mathscr G_{\rm mo}$ satisfying
\eqref{eq:elliptic-class} has a smooth closed embedded two-sided
$\Phi$-minimal boundary $\Gamma=\partial E$ with
\begin{equation}
\Fphi(|\Gamma|)=\Wphi>0,
\qquad \operatorname{ind}_\Phi(\Gamma)\le1,
\qquad
\operatorname{MR}_{\Phi,r_*}(|\Gamma|)
\le C(M,g,\lambda),
\quad r_*=\frac{\operatorname{inj}(M)}3.
\label{eq:mo-width-result}
\end{equation}
Moreover, there is a min--max sequence for $\Wphi$ with
$(E,|\Gamma|)$ as a critical pair in the sense of
Definition~\ref{def:minmax-families}.
Here $C(M,g,\lambda)$ depends only on $(M,g)$ and the constant
$\lambda$ in \eqref{eq:elliptic-class}, and can be chosen as in
Theorem~\ref{thm:APMC-index} with $\Lambda=1$.

\end{theorem}

\begin{proof}
Fix a countable
$C^\infty$-dense set $\mathscr D\subset\mathcal S_0$ and a sequence $\eps_j>0$ with $\eps_j\downarrow0$.
Set
\begin{equation}
\mathscr G_{\rm mo}:=\mathscr B_*
\cap\bigcap_{h\in\mathscr D}\ \bigcap_{j=1}^{\infty}
\mathscr R_{\eps_jh}.
\label{eq:mo-residual-set}
\end{equation}
Since $\eps_jh\in\mathcal S_0$ for every
$h\in\mathscr D$ and $j\ge1$,
Theorem~\ref{thm:appH-fixed-h-good-pairs}
shows that $\mathscr G_{\rm mo}$ is a residual subset of $\EE^\infty$.In particular, for $\Phi\in\mathscr G_{\rm mo}$
and $h\in\mathscr D$, we have $\eps_jh$ is $\Phi$-good and every smooth closed
almost-embedded $(\Phi,\eps_jh)$-APMC boundary
is embedded and nondegenerate.

Set $r_*:=\operatorname{inj}(M)/3$. Choose $C=C(M,g,\lambda)$
as in the proof of Theorem~\ref{thm:APMC-index}, so that the
min--max sequences given by Theorem~\ref{thm:MR-ONVP} and
Proposition~\ref{prop:joint-approximation} for prescriptions with
$C^0$ norm at most $1$ have mass-ratio bound $C$ below scale $r_*$.
By Lemma~\ref{lem:mo-forcing} with $(L,I,C_0)=(\Wphi,1,C)$,
there is a nonempty $C^\infty$-open set
$\mathscr U_{\Phi,\Wphi,1,C}$. Since $\mathscr D$ is dense,
choose $h\in\mathscr U_{\Phi,\Wphi,1,C}\cap\mathscr D$.

For all sufficiently large $j$, $\|\eps_jh\|_{C^0(M)}\le1$.
By Theorem~\ref{thm:MR-ONVP} and Proposition~\ref{prop:joint-approximation},
there is a $\bfF$-continuous min--max sequence
$\{\Omega_i^{(j)}\}_{i\in\mathbb N}$ for $\mathbf W_{\Phi,\eps_jh}$
with mass-ratio bound $C$ below scale $r_*$.
Since $\Phi\in\mathscr R_{\eps_jh}$, Theorem~\ref{thm:generic-APMC-index}
gives a critical pair $(E_j,|\Sigma_j|)$ of this sequence, where
$\Sigma_j=\partial E_j$ is a nonempty smooth closed embedded
$\eps_jh$-APMC boundary with
\begin{equation}\label{eq:mo-index-upper}
 \mathcal{A}_{\Phi,\eps_jh}(E_j)=\mathbf W_{\Phi,\eps_jh},\qquad
 \operatorname{index}_{\Phi,\eps_jh}(\Sigma_j)\le1,\qquad
 \operatorname{MR}_{\Phi,r_*}(E_j)\le C.
\end{equation}
Choose $i(j)$ and $t_j\in[0,1]$ such that, writing
$\Omega_j:=\Omega_{i(j)}^{(j)}$,
\begin{equation}
\bfF(\Omega_j(t_j),E_j)<j^{-1},\qquad
\sup_t\mathcal A_{\Phi,\eps_jh}(\Omega_j(t))
\le\mathbf W_{\Phi,\eps_jh}+j^{-1}.
\label{eq:mo-diagonal-sweepout}
\end{equation}
Since
$|\mathbf W_{\Phi,\eps_jh}-\Wphi|\le\eps_j\|h\|_{C^0(M)}\Vol(M)$,
we have
\[
\Wphi\le\sup_t\Fphi(\Omega_j(t))
\le\Wphi+2\eps_j\|h\|_{C^0(M)}\Vol(M)+j^{-1}.
\]
Thus $\{\Omega_j\}$ is a min--max sequence for $\Wphi$.

By Theorem~\ref{thm:finite-index-compactness}\textup{(iii)},
after a subsequence,
\begin{equation}
\begin{gathered}
|\Sigma_j|\rightharpoonup V=\sum_{a=1}^Nm_a|S_a|,
\quad m_a\in\mathbb N,
\quad\mathcal Y\subset M,\quad\#\mathcal Y\le1,\\
\Sigma_\infty:=\operatorname{spt}\|V\|
=\bigsqcup_{a=1}^NS_a,
\qquad
\Sigma_j\to\Sigma_\infty\text{ smoothly and graphically on }
\Sigma_\infty\setminus\mathcal Y.
\end{gathered}
\label{eq:mo-compactness}
\end{equation}
Here each $S_a$ is smooth, connected, closed, embedded, and
$\Phi$-minimal.Moreover,
\begin{equation}
\sum_am_a\Fphi(|S_a|)=\Wphi,
\quad \sum_a\operatorname{ind}_\Phi(S_a)\le1,
\quad\operatorname{MR}_{\Phi,r_*}(|S_a|)\le C.
\label{eq:mo-limit-bounds}
\end{equation}
Thus every $S_a\in\mathscr K_\Phi(\Wphi,1,C)$.
It is enough to exclude $m_a\ge2$ and one-sided $S_a$.
Fix one component and write $S=S_a$, $m=m_a$, and
$Y=\mathcal Y\cap S$.

\smallskip\noindent\textbf{Case 1.}
Assume first that $S$ is two-sided and $m\ge2$, choose the  unit normal $\nu$  on $S$.Using the the exponential normal coordinates $(x,t)\in S\times(-\delta,\delta)$,
where $(x,t)$ represents $\exp_x(t\nu(x))$, and put $h(x,t):=h(\exp_x(t\nu(x)))$.
On every $K\Subset S\setminus Y$,for all sufficiently large $j$, since
$\Phi\in\mathscr R_{\varepsilon_j h}$,
the surfaces $\Sigma_j$ can be represented
by strictly ordered normal graphs in exponential normal coordinates of $S$:
\begin{equation}
u_j^1<\cdots<u_j^m,
\qquad
\|u_j^\ell\|_{C^k(K)}\longrightarrow0
\quad(k\ge0).
\label{eq:mo-sheets}
\end{equation}
Write $u_j^-:=u_j^1$, $u_j^+:=u_j^m$ and
$w_j:=u_j^+-u_j^->0$ .
Let $\sigma_-,\sigma_+
\in\{-1,1\}$ denote the signs of the outer unit
normals of $E_j$ on the graph of $u_j^-$ and the graph of $u_j^+$,
respectively, where $\sigma=1$ means that
the outer unit normal points upward , and $\sigma=-1$ means
that it points downward.
Then $\sigma_+=\sigma_-$ if $m$ is odd,
and $\sigma_+=-\sigma_-$ if $m$ is even.

\vspace{5pt}
Let $\mathcal H_\Phi(u)$ denote the anisotropic mean curvature of
 graph of $u$ with respect to the upward pointing unit normal.
Since $\Phi$ is even,
\begin{equation}
\mathcal H_\Phi(u_j^\pm)
=\sigma_\pm\eps_jh(x,u_j^\pm).
\label{eq:mo-oriented-graph}
\end{equation}
Define the linear second-order elliptic operator
\[
L_jv:=\int_0^1D\mathcal H_\Phi
 (u_j^-+t(u_j^+-u_j^-))[v] \,\dd t.
\]
By \eqref{eq:mo-sheets}, $u_j^-+tw_j\to0$ smoothly on
compact subsets of $S\setminus Y$, uniformly for $t\in[0,1]$.
Since the coefficients of $D\mathcal H_\Phi(u)$ depend smoothly
on the two-jet of $u$, the fundamental theorem of calculus gives
\begin{equation}
L_jw_j=\eps_j\bigl(
\sigma_+h(x,u_j^+)-\sigma_-h(x,u_j^-)\bigr),
\qquad L_j\longrightarrow J_\Phi^S,
\label{eq:mo-height-equation}
\end{equation}
where the operator convergence is understood in the sense of
$C^\infty_{\mathrm{loc}}$ convergence of the coefficients on
$S\setminus Y$. 

\smallskip\noindent\textbf{\textbullet}\quad
If $m\ge3$ is odd, then
$\sigma_+=\sigma_-=:\sigma$ and
\begin{equation}
(L_j-\sigma\eps_j c_j)w_j=0,
\quad
c_j(x):=\int_0^1\partial_zh(x,u_j^-+tw_j)\,\dd t.
\label{eq:mo-odd-equation}
\end{equation}
Fix $q_0\in S\setminus Y$ and put $a_j:=w_j(q_0)>0$.
Harnack and elliptic estimates give, after a subsequence,
$w_j/a_j\to z$ smoothly on compact subsets of $S\setminus Y$,
with $z\ge0$, $z(q_0)=1$, and
\begin{equation}
J_\Phi^Sz=0\qquad\text{on }S\setminus Y.
\label{eq:mo-odd-kernel}
\end{equation}

Fix $y\in Y$ and $0<\alpha<1$. In the exponential normal
coordinates fixed above, let $\varepsilon>0$ be given by
Proposition~\ref{prop:local-apmc-foliations} with reference
prescription $f=0$. Choose
$0<\rho<\min\{\varepsilon,\delta/4\}$ such that the closed
coordinate disk $\overline{D_{2\rho}(y)}\subset S$ lies in the
coordinate neighborhood and
$\overline{D_{2\rho}(y)}\cap Y=\{y\}$. Setting
$C_\rho(y)=D_\rho(y)\times(-\delta,\delta)$, we also require
$\overline{C_\rho(y)}\cap\mathcal Y=\{y\}$.
By the smooth graphical convergence near $\partial D_\rho(y)$,
we extend the boundary values of $u_j^\pm$ to functions
$b_j^\pm\in C^{2,\alpha}(\overline{D_\rho(y)})$ with
\[
\|b_j^\pm\|_{C^{2,\alpha}(\overline{D_\rho(y)})}\longrightarrow0,
\qquad
\|b_j^\pm\|_{C^{2,\alpha}(\overline{D_\rho(y)})}<\varepsilon\rho
\]
for all sufficiently large $j$. Since $\sigma\eps_j h\to0$
in $C^{4,\alpha}$ on the fixed coordinate neighborhood,
Proposition~\ref{prop:local-apmc-foliations} applies to the
prescription $\sigma\eps_j h$ for all sufficiently large $j$.
It gives two foliations
$\{\operatorname{Graph}(v_{j,t}^\pm)\}_{t\in[-\rho,\rho]}$
satisfying
\begin{equation}
\mathcal H_\Phi(v_{j,t}^\pm)
=\sigma\eps_jh(x,v_{j,t}^\pm),
\qquad v_{j,t}^\pm=b_j^\pm+t=u_j^\pm+t\text{ on }\partial D_\rho(y).
\label{eq:mo-foliation}
\end{equation}
By the Hausdorff convergence established in
Theorem~\ref{thm:finite-index-compactness}
and the same argument used in the two-sided
case with multiplicity $m\ge2$ in the proof of
Theorem~\ref{thm:minimal-index-compactness},
we obtain
\begin{equation}
0\le w_j\le v_{j,0}^+-v_{j,0}^-
\quad\text{on }D_\rho(y)\setminus\{y\}.
\label{eq:mo-foliation-order}
\end{equation}

But the difference $v_{j,0}^+-v_{j,0}^-$ satisfies a uniformly
elliptic linear equation with zero-order coefficients uniformly
bounded:
\[
(\widehat L_j-\sigma_+\eps_j\widehat c_j)
(v_{j,0}^+-v_{j,0}^-)
=0
\quad\text{in }D_\rho(y),
\]
where
\[
\widehat L_j\varphi
:=\int_0^1D\mathcal H_\Phi
\bigl(v_{j,0}^-+t(v_{j,0}^+-v_{j,0}^-)\bigr)
[\varphi]\,\dd t,
\]
and
\[
\widehat c_j(x)
:=\int_0^1\partial_z h
\bigl(x,v_{j,0}^-+t(v_{j,0}^+-v_{j,0}^-)\bigr)
\,\dd t.
\]
the maximum principle
and Harnack's inequality on $S\setminus Y$ give
\begin{equation}\label{eq:mult 1 height-bound}
\begin{split}
\sup_{D_\rho}w_j
&\le C\sup_{\partial D_\rho}(v_{j,0}^+-v_{j,0}^-)\\
&=C\sup_{\partial D_\rho}w_j
\le C w_j(q_0).
\end{split}
\end{equation}
Passing to the limit  gives
$\sup_{D_\rho\setminus\{p\}}z\le C$.
So $z$ is uniform bounded and hence extends smoothly across $y$.
Thus, we obtain
a nonzero smooth Jacobi field on $S$,
contradicting the strong bumpiness of $\Phi$.

\begin{equation}
\sup_{D_{\rho/2}(y)\setminus\{y\}}w_j
\le C\left(
\sup_{\partial D_\rho(y)}w_j
+\eps_j\mathbf1_{\{\sigma_+\ne\sigma_-\}}
\right).
\label{eq:mo-foliation-bound}
\end{equation}

\smallskip\noindent\textbf{\textbullet}\quad
Suppose $m$ is even. Replacing $\nu$ by $-\nu$ if needed,
we have $\sigma_+=1$ and $\sigma_-=-1$
Equation~\eqref{eq:mo-height-equation} becomes
\begin{equation}
L_jw_j=\eps_j\bigl(h(x,u_j^+)+h(x,u_j^-)\bigr).
\label{eq:mo-even-equation}
\end{equation}
Fix $q\in S\setminus Y$ and set $a_j=w_j(q)>0$.
After a subsequence, either $a_j/\eps_j\to\infty$ or
$\sup_j(a_j/\eps_j)<\infty$.

If $a_j/\eps_j\to\infty$, the same argument as in the odd multiplicity  case gives
$w_j/a_j\to z$ locally smoothly on $S\setminus Y$,where $z$ is smooth and satisfy
\begin{equation}
J_\Phi^Sz=0,\qquad z\ge0,\qquad z(q)=1.
\label{eq:mo-even-homogeneous}
\end{equation}
contradicting the strong bumpiness of $\Phi$.

If $a_j/\eps_j$ is bounded, the same estimates give, after
passing to a subsequence,
$w_j/\eps_j\to z\ge0$ locally smoothly on $S\setminus Y$. By \eqref{eq:mo-even-equation},
\begin{equation}
J_\Phi^Sz=2h|_S\quad\text{on }S\setminus Y.
\label{eq:mo-even-forced}
\end{equation}

To prove that $z$ can extend smoothly across $Y$, fix $y\in Y$
and $0<\alpha<1$. Let $\varepsilon>0$ be given by
Proposition~\ref{prop:local-apmc-foliations} for $f=0$, and
choose $0<\rho<\min\{\varepsilon,\delta/4\}$ as in the
odd multiplicity case.
In particular, $\overline{D_{2\rho}(y)}\cap Y=\{y\}$,
and the corresponding closed cylinder meets $\mathcal Y$
only at $y$. Extend the boundary values of $u_j^\pm$
to functions on $\overline{D_\rho(y)}$ with $C^{2,\alpha}$
norms less than $\varepsilon\rho$ for sufficiently large $j$,
as above. Since $\pm\eps_j h\to0$ in $C^{4,\alpha}$ on the
fixed coordinate neighborhood,
Proposition~\ref{prop:local-apmc-foliations} gives two foliations
$\{\operatorname{Graph}(v_{j,t}^{\pm})\}_{t\in[-\rho,\rho]}$
satisfying
\[
\mathcal H_\Phi(v_{j,t}^{+})
=\eps_j h(x,v_{j,t}^{+}),\qquad
\mathcal H_\Phi(v_{j,t}^{-})
=-\eps_j h(x,v_{j,t}^{-}),
\]
with boundary values
\[
v_{j,t}^{\pm}=u_j^\pm+t
\quad\text{on }\partial D_\rho(y).
\]

\noindent By the same comparison argument as in \eqref{eq:mo-foliation-order},
\[
0\le w_j\le v_{j,0}^{+}-v_{j,0}^{-}
\quad\text{on }D_\rho(y)\setminus\{y\}.
\]

The difference $v_{j,0}^{+}-v_{j,0}^{-}$
satisfies the uniformly elliptic linear equation
\[
\widehat L_j(v_{j,0}^{+}-v_{j,0}^{-})
=\eps_j\bigl(
h(x,v_{j,0}^{+})+h(x,v_{j,0}^{-})
\bigr)
\quad\text{in }D_\rho(y),
\]
where
\[
\widehat L_j\varphi
:=
\int_0^1
D\mathcal H_\Phi
\bigl(
v_{j,0}^{-}
+t(v_{j,0}^{+}-v_{j,0}^{-})
\bigr)[\varphi]
\,\mathrm dt.
\]

\noindent the maximum principle
and Harnack's inequality then gives
\[
\begin{aligned}
\sup_{D_{\rho}(y)\setminus\{y\}}w_j
&\le
\|v_{j,0}^{+}-v_{j,0}^{-}\|_{L^\infty(D_\rho(y))}\\
&\le C\left(
\sup_{\partial D_\rho(y)}w_j+2\eps_j \|h\|_{C^0(M)}
\right)\\
&\le C(a_j+\eps_j).
\end{aligned}
\]

Since $\sup_j(a_j/\eps_j)<\infty$, we obtain
 $z$ is uniformly bounded near $y$ and hence $z$ extends smoothly across $y$.Thus we obtain a smooth function $z\ge0$ with $J_\Phi^Sz=2h$ on $S$,but by the fact $h\in\mathscr U_{\Phi,\Wphi,1,C}$
,we have $z$ must change sign,which is a contradiction.
Thus every two-sided component has $m=1$.

\smallskip\noindent\textbf{Case 2.}
Suppose $S$ is one-sided.We claim that $m\ge2$,otherwise the 
foliation argument in Part~2 of the proof of
Theorem~\ref{thm:finite-index-compactness}, using
Proposition~\ref{prop:local-apmc-foliations} with
$\eps_jh\to0$, makes the convergence smooth at every point
of $Y$ and hence $S$ will be two-sided.Let
$\pi:\widetilde S\to S$ be its orientation
double cover, $\tau$ its deck transformation.

By the same argument for the two-sided case applied to $\widetilde S$,we can construct  either a nonzero $\tau$-invariant solution of
$J_\Phi^{\widetilde S}z=0$, or a $\tau$-invariant smooth solution
without change sign of
\begin{equation}
J_\Phi^{\widetilde S}z=2h|_S\circ\pi.
\label{eq:mo-one-sided-forced}
\end{equation}
Contradict to the strong bumpiness of $\Phi$ and the fact $h\in\mathscr U_{\Phi,\Wphi,1,C}$,
thus the one-sided case is excluded.

Since each $m_\alpha=1$,by part~(iii) of
Theorem~\ref{thm:finite-index-compactness} we have the convergence to
$|\Sigma_j|\to |\Sigma_\infty|$ is smooth everywhere.
In particular,  $\Sigma_j$ converge to $S_\Gamma$ as  mod-$2$ cycles of in  flat
topology. By compactness for Caccioppoli sets, after
passing to a subsequence, $E_j\to E$ in $L^1(M)$, and
$\partial E=\Sigma_\infty$ as mod-$2$ cycles.
By \eqref{eq:mo-diagonal-sweepout} and the convergence of the
surfaces, we have
\[
\Omega_j(t_j)\to E\text{ in }L^1(M),\qquad
|\partial\Omega_j(t_j)|\rightharpoonup|\Gamma|.
\]
Since $\Fphi(|\Gamma|)=\Wphi$, the pair $(E,|\Gamma|)$ is a critical
pair of $\{\Omega_j\}$. This completes the proof.

\end{proof}

\section{The exact Morse index of the first width}
\label{subsec:exact-index}

We first prove the index-zero case of \cite[Proposition~6.2]{MN21}
for the anisotropic energy. For an integral mod-$2$ cycle $T$,
$|T|$ denotes the associated varifold. We write $S_\Sigma$ for the
mod-$2$ cycle associated with a smooth closed embedded surface $\Sigma$.

\begin{proposition}[Strict local minimality in the flat topology]
\label{prop:flat-strict-minimality}
Let $\Sigma\subset M$ be a smooth closed embedded two-sided strictly
$\Phi$-stable surface.
Then there exists $\eps>0$ such that for every
$T\in\mathcal Z_2(M;\mathbb Z_2)$ with
$0<\calF(T-S_\Sigma)<\eps$, we have
\begin{equation}
\Fphi(|T|)>\Fphi(|\Sigma|).
\label{eq:flat-strict-minimality}
\end{equation}
\end{proposition}

\begin{proof}

Suppose that there exist $S_j\in\mathcal Z_2(M;\mathbb Z_2)$,
$S_j\ne S_\Sigma$, such that $\calF(S_j-S_\Sigma)\to0$ and
$\Fphi(S_j)\le\Fphi(S_\Sigma)$. By the lower semicontinuity of
$\Fphi$ under flat convergence of mod-$2$ cycles,
$\Fphi(S_j)\to\Fphi(S_\Sigma)$.

Since $\Sigma$ is strictly stable, by
\cite[Theorem~2]{Whi94}, there is a tubular neighborhood
$U$ of $\Sigma$ such that $S_\Sigma$ is the unique minimizer of
$\Fphi$ among mod-$2$ cycles supported in $U$ and homologous to
$S_\Sigma$ in $U$. Choose tubular neighborhoods $V$ and $U_0$ with
$\Sigma\subset V\Subset U_0\Subset U$. Set
\[
m_j:=\inf\{\Fphi(T):T\in\mathcal Z_2(M;\mathbb Z_2),
\spt(T-S_j)\subset M\setminus V\}.
\]
By \eqref{eq:elliptic-class} and the Federer--Fleming compactness
theorem, there exists $T_j\in\mathcal Z_2(M;\mathbb Z_2)$ such that
$\Fphi(T_j)=m_j$ and
$\spt(T_j-S_j)\subset M\setminus V$.

\smallskip\noindent\textbf{Claim 1.} $\calF(T_j-S_\Sigma)\to0$ and
$\|T_j\|(M\setminus V)\to0$.

By the lower semicontinuity of
$\Fphi$ under flat convergence of mod-$2$ cycles,
\[
\Fphi(S_\Sigma)\le\liminf_{j\to\infty}\Fphi(S_j;V)
\le\limsup_{j\to\infty}\Fphi(S_j)\le\Fphi(S_\Sigma).
\]
Thus we have $\Fphi(S_j;M\setminus V)\to0$.
Since $\Fphi(T_j)\le\Fphi(S_j)$ and $T_j=S_j$ in $V$, we have
\[
\Fphi(T_j;M\setminus V)
\le\Fphi(S_j;M\setminus V)\longrightarrow0.
\]
By \eqref{eq:elliptic-class},
we have $\|T_j\|(M\setminus V)+\|S_j\|(M\setminus V)\to0$.
Thus $\mathbf M(T_j-S_j)\to0$, and Claim~1 follows.

\smallskip\noindent\textbf{Claim 2.} $\spt T_j\subset U_0$ for all
sufficiently large $j$.

By the definition of $T_j$, it locally minimizes $\Fphi$ in
$M\setminus\overline V$: if $R\in\mathcal Z_2(M;\mathbb Z_2)$  with
$\spt R\Subset M\setminus\overline V$, then
$\Fphi(T_j)\le\Fphi(T_j+R)$.
By the interior regularity result \cite{Bom82,DM15}
in dimension three , $T_j$ is represented by a
smooth embedded $\Phi$-stable surface in $M\setminus\overline V$.

If Claim~2 fails, up to a subsequence we can choose
$q_j\in\spt T_j\setminus U_0$. Fix $r>0$ small enough that
$2r<\dist_g(\overline V,M\setminus U_0)$,
$2r<\operatorname{inj}(M)$, and the small-scale condition
in \cite[p.~305, (8)]{All83} holds uniformly in normal
coordinates.
Since $T_j$ is represented by a smooth stable $\Phi$-minimal
surface in $B_{2r}(q_j)$, by the lower area estimate
\cite[p.~305, Theorem, (9)]{All83}, there exists $a_0>0$,
depending only on $(M,g)$ and $\Phi$, such that
\[
\|T_j\|(M\setminus V)
\ge\|T_j\|(B_r(q_j))
\ge a_0r^2.
\]
This contradicts Claim~1 and proves Claim~2.

Let $\pi:U\to\Sigma$ be the tubular projection. By Claim~1,
$\pi_\#T_j\to S_\Sigma$ in the flat topology of $M$. Let $\Sigma_1,\ldots,\Sigma_N$ be the connected components of
$\Sigma$. By  constancy theorem
(cf.~\cite[Theorem~26.27]{Sim83}), we have
\[
\pi_\#T_j=\sum_{\ell=1}^N a_{j,\ell}S_{\Sigma_\ell},
\qquad a_{j,\ell}\in\{0,1\}.
\] 
Since $\calF(\pi_\#T_j-S_\Sigma)\to0$, we have
$\pi_\#T_j=S_\Sigma$ for all sufficiently large $j$.

Let $H:[0,1]\times U\to U$ be the tubular deformation
retraction from $\operatorname{id}_U$ to $\pi$.
Since $\partial T_j=0$, by the homotopy formula
(cf.~\cite[(26.22)]{Sim83}), we have
\[
\partial H_\#([0,1]\times T_j)
=\pi_\#T_j-T_j=S_\Sigma-T_j.
\]
\[
\partial H_\#([0,1]\times T_j)
=\pi_\#T_j-T_j=S_\Sigma-T_j.
\]
Since $H_\#([0,1]\times T_j)$ is supported in $U$,we have
$T_j$ and $S_\Sigma$ are homologous in $U$.
Since $\Fphi(T_j)\le\Fphi(S_\Sigma)$, by the fact $S_\Sigma$ is the unique minimizer of
$\Fphi$ among mod-$2$ cycles supported in $U$ and homologous to
$S_\Sigma$ in $U$,we have  $T_j=S_\Sigma$.

But $T_j=S_j$ in $V$ and $\Sigma\subset V$, we then obtain
\[
\Fphi(S_j)=\Fphi(S_\Sigma)+\Fphi(S_j;M\setminus V)
\le\Fphi(S_\Sigma).
\]
Thus we have $S_j=S_\Sigma$ ,which is  a contradiction.
\end{proof}

\begin{corollary}
\label{cor:flat-energy-gap}
Let $\Sigma$ be as in Proposition~\ref{prop:flat-strict-minimality}
and let $\eps$ be given by that proposition. For every $0<a<b<\eps$,
there exists $\delta>0$ such that
\begin{equation}
 a\le\calF(T-S_\Sigma)\le b
 \quad\Longrightarrow\quad
 \Fphi(|T|)\ge\Fphi(|\Sigma|)+2\delta
\label{eq:flat-energy-gap}
\end{equation}
for all $T\in\mathcal Z_2(M;\mathbb Z_2)$.
\end{corollary}

\begin{proof}
Otherwise there exist $T_j\in\mathcal Z_2(M;\mathbb Z_2)$ with $a\le\calF(T_j-S_\Sigma)\le b$ such that $T_j\to T$ in flat topology and 
 $\Fphi(|T_j|)\to\Fphi(|\Sigma|)$.
Then $a\le\calF(T-S_\Sigma)\le b$ ,and by the lower semicontinuity of
$\Fphi$ under flat convergence of mod-$2$ cycles we have
$\Fphi(|T|)\le\Fphi(|\Sigma|)$, contrary to
Proposition~\ref{prop:flat-strict-minimality}.
\end{proof}

We now prove Theorem~\ref{thm:main-generic} using the multiplicity-one
result proved in Section~\ref{sec:multiplicity}.

\begin{proof}[Proof of Theorem~\ref{thm:main-generic}]
Let $\mathscr G_{\rm mo}$ be the residual set in
Theorem~\ref{thm:multiplicity-one}. Fix $\Phi\in\mathscr G_{\rm mo}$,by Theorem~\ref{thm:multiplicity-one}, there is a smooth
closed embedded two-sided $\Phi$-minimal boundary $\Gamma=\partial E$
with multiplicity one, $\Fphi(|\Gamma|)=\Wphi
$ and
$\operatorname{ind}_\Phi(\Gamma)\le1$. Moreover, there is a min--max
sequence $\{\Omega_j\}\subset\Pi(M)$ for $\Wphi$ with
$(E,|\Gamma|)$ as a critical pair. Thus, after passing to a
subsequence, there exist $t_j\in[0,1]$ such that
\begin{equation}
\calF(\partial[\Omega_j(t_j)]-S_\Gamma)\to0,
\qquad
\sup_{t\in[0,1]}\Fphi(\Omega_j(t))\to \Wphi.
\label{eq:exact-index-sweepout}
\end{equation}

Suppose that $\operatorname{ind}_\Phi(\Gamma)=0$. Since
$\mathscr G_{\rm mo}\subset\mathscr B_*$, every component of $\Gamma$ is
nondegenerate. Hence $\Gamma$ is strictly stable. Let $\eps>0$
be given by Proposition~\ref{prop:flat-strict-minimality} and choose
$0<a<b<\min\{\eps,\calF(S_\Gamma)\}$, which is possible since
$\Wphi>0$. Set
\[
\mathcal U=\{T:\calF(T-S_\Gamma)<b\},\qquad
\mathcal U'=\{T:\calF(T-S_\Gamma)<a\}.
\]
By Corollary~\ref{cor:flat-energy-gap}, there is $\delta>0$ such that
$\Fphi(|T|)\ge \Wphi+2\delta$ for every $T\in\mathcal U\setminus\mathcal U'$.
For all sufficiently large $j$, \eqref{eq:exact-index-sweepout} gives
$\partial[\Omega_j(t_j)]\in\mathcal U'.$
By the definition of a sweepout,we have $\partial[\Omega_j(0)]=0\notin\mathcal U$.
Moreover,the map $t\mapsto\partial[\Omega_j(t)]$ is  continuous in flat topology,hence there exists $s_j\in[0,t_j]$ with
$\calF(\partial[\Omega_j(s_j)]-S_\Gamma)=a$. It follows that
$\Fphi(\Omega_j(s_j))\ge \Wphi+2\delta$, contradict with \eqref{eq:exact-index-sweepout}.
Therefore $\operatorname{ind}_\Phi(\Gamma)\ne0$, and the index upper
bound gives $\operatorname{ind}_\Phi(\Gamma)=1$.
\end{proof}

\appendix
\section{Existence of local APMC foliations}
\label{app:local-apmc-foliations}

We recall the local foliation result of White
\cite[Appendix and Remark~2, pp.~253--256]{Whi87a}.
The functional $\mathcal A_{\Phi,h}$ can locally be written as the
integration of an elliptic parametric integrand, so White's argument
applies to the APMC equation. In this appendix, $\gamma$ denotes the
ambient metric and $g$ a fixed smooth reference prescription.

\begin{proposition}[Local APMC foliations]
\label{prop:local-apmc-foliations}
Let $g$ be a smooth Riemannian metric and $\Phi$ a smooth
elliptic integrand in a neighborhood $U$ of $0\in\R^3$. Fix
$f\in C^\infty(U)$ and $0<\alpha<1$. There exists
$\varepsilon=\varepsilon(\gamma,\Phi,g,\alpha)>0$ such that, if
$h\in C^\infty(U)$, $0<r<\varepsilon$, and
$w\in C^{2,\alpha}(\overline{B_r^2})$ satisfy
\[
 \|h-f\|_{C^{4,\alpha}(U)}<\varepsilon,
 \qquad
 \|w\|_{C^{2,\alpha}(\overline{B_r^2})}<\varepsilon r,
\]
then, for each $t\in[-r,r]$, there exists
$v_t\in C^{2,\alpha}(\overline{B_r^2})$ such that, writing
$G_t=\operatorname{Graph}(v_t)$,
\[
 H_\Phi[G_t,\nu_t]=h|_{G_t},
 \qquad
 v_t=w+t\quad\text{on }\partial B_r^2,
\]
where $\nu_t$ is the upward-pointing $g$-unit normal.
Moreover, after identifying the varying domains by dilation,
$v_t$ depends on $r,t,h,w$ in $C^1$, with $h$ endowed with the
$C^{4,\alpha}$ topology and $w,v_t$ with the $C^{2,\alpha}$ topology,
and the graphs $\{G_t:t\in[-r,r]\}$ form a foliation.

In particular, if
\[
 r_j\to r,\qquad t_j\to t,\qquad
 h_j\to h\ \text{in }C^{4,\alpha},\qquad
 w_j\to w\ \text{in }C^{2,\alpha},
\]
then, under the same identifications by dilation,
\[
 v^{\,j}_{t_j}\longrightarrow v_t
 \quad\text{in }C^{2,\alpha}.
\]

\end{proposition}
\section{Generic APMC surfaces for a fixed prescription}
\label{app:fixed-h-genericity}

We prove the anisotropic version of \cite[Lemma~3.5]{Zho20}.
The metric $g$ and the function $h$ are fixed; only $\Phi$ varies.
The terms \emph{$\Phi$-good} and \emph{nondegenerate} are defined in
\cref{sec:good-local} and Definition~\ref{def:nondegeneracy}, respectively.
Let $\EE^\infty$ be the
space of smooth even elliptic integrands.
Set
\[
\mathcal S_0
=\{h\in C^\infty(M): h\text{ is Morse and }0
\text{ is a regular value of }h\}.
\]
Fix $h\in\mathcal S_0$ and write
\[
Z=h^{-1}(0),\qquad
\nu_h=\frac{\nabla^g h}{|\nabla^g h|_g}\quad\text{on }Z.
\]
An immersion $F:S\to M$ is \emph{simple} if every connected
component of $S$ contains $p$ with $F^{-1}(F(p))=\{p\}$.
A two-sided $h$-APMC immersion is equipped with a smooth unit
normal $\nu$ such that $H_\Phi[F,\nu]=h\circ F$.

\medskip\noindent\textbf{Self-transversality.}
Following \cite[Introduction and Definition~16]{Whi21}, a smooth
immersion $F:S\to M$ is \emph{self-transverse} if, whenever
$U,V\subset S$ are disjoint open sets and $F|_U$, $F|_V$ are
embeddings, $F(U)$ and $F(V)$ meet transversely. Equivalently,
\[
F(p)=F(q),\quad p\ne q
\quad\Longrightarrow\quad
dF_p(T_pS)+dF_q(T_qS)=T_{F(p)}M.
\]
For every integer $k\ge2$, set
\[
\begin{aligned}
\Omega_k S&=\{(p_1,\ldots,p_k)\in S^k:p_i\ne p_j
\ \text{if }i\ne j\},\\
\Delta_k M&=\{(x,\ldots,x):x\in M\}\subset M^k,
\end{aligned}
\]
and define $F^{(k)}:\Omega_k S\to M^k$ by
$F^{(k)}(p_1,\ldots,p_k)=(F(p_1),\ldots,F(p_k))$.
The immersion $F$ is \emph{strongly self-transverse} if
$F^{(k)}\pitchfork\Delta_k M$ for every $k\ge2$.

\begin{lemma}[Change of integrand]
\label{lem:appH-conformal-jet}
For $f\in C^\infty(M)$, $f>0$, and every smooth two-sided immersion
$F:S\to M$, one has, at $x=F(p)$,
\begin{equation}
H_{f\Phi}[F,\nu](p)
=f(x)H_\Phi[F,\nu](p)
+g_x\bigl(D_v\widetilde\Phi(x,\nu(p)),\nabla^g f(x)\bigr).
\label{eq:appH-product}
\end{equation}
In particular, for $\Phi_t=e^{t\eta}\Phi$,
\begin{equation}
\begin{aligned}
G_{\Phi,F}(\eta)(p)
&:=\left.\frac{\dd}{\dd t}\right|_{t=0}
 H_{\Phi_t}[F,\nu](p)\\
&=\eta(x)H_\Phi[F,\nu](p)
+g_x\bigl(D_v\widetilde\Phi(x,\nu(p)),\nabla^g\eta(x)\bigr).
\end{aligned}
\label{eq:appH-linear-source}
\end{equation}
If $F:S\to M$ is a closed simple immersion, there is a nonempty
open set $U\subset S$ such that $F|_U$ is an embedding and
\[
F(U)\cap F(S\setminus U)=\varnothing.
\]
For any $\psi\in C_c^\infty(U)$ one can choose
$\eta\in C_c^\infty(M)$ with
\begin{equation}
G_{\Phi,F}(\eta)=\psi\quad\text{on }U,
\qquad
G_{\Phi,F}(\eta)=0\quad\text{on }S\setminus U.
\label{eq:appH-prescribe-source}
\end{equation}
For disconnected $S$, such an open set can be chosen in each
component.
\end{lemma}

\begin{proof}
Using the anisotropic mean curvature formula in \cite[(2.7)]{JZ26} and Euler's identity,
\[
\begin{gathered}
D_v(f\widetilde\Phi)=fD_v\widetilde\Phi,\qquad
D_x(f\widetilde\Phi)=fD_x\widetilde\Phi
+\Phi(x,\nu)\nabla^g f,\\
g_x(D_v\widetilde\Phi(x,\nu),\nu)=\Phi(x,\nu),
\end{gathered}
\]
we obtain
\[
\begin{aligned}
H_{f\Phi}
&=fH_\Phi
+g(D_v\widetilde\Phi,\nabla_F f)
+\Phi\,g(\nabla^g f,\nu)\\
&=fH_\Phi+g(D_v\widetilde\Phi,\nabla^g f).
\end{aligned}
\]
This gives \eqref{eq:appH-product} and
\eqref{eq:appH-linear-source}.

By simplicity, choose $U$ as in the statement.  Take $\delta>0$
so that $(y,s)\mapsto\exp_{F(y)}(s\nu(y))$ gives normal
coordinates for $y$ near $\operatorname{spt}\psi$ and
$|s|<2\delta$, with image disjoint from $F(S\setminus U)$.
Choose $\chi\in C_c^\infty((-2\delta,2\delta))$ with
$0\le\chi\le1$, $\chi(s)=1$ for $|s|\le\delta$, and
$\chi(s)=0$ for $|s|\ge3\delta/2$.  Set
\[
\eta\bigl(\exp_{F(y)}(s\nu(y))\bigr)
=s\chi(s)\frac{\psi(y)}{\Phi(F(y),\nu(y))},
\]
and extend by $0$.  On $F(U)$,
\[
\eta=0,\qquad
\nabla^g\eta=\frac{\psi}{\Phi(F,\nu)}\nu,
\]
so \eqref{eq:appH-linear-source} gives
\eqref{eq:appH-prescribe-source}.  For small $|t|$,
$e^{t\eta}\Phi\in\EE^\infty$.
\end{proof}

\begin{proposition}[Generic $\Phi$-goodness]
\label{prop:appH-good-integrands}
For every fixed $h\in\mathcal S_0$,
\[
\EE_h^{\mathrm{good}}
:=\{\Phi\in\EE^\infty:h\text{ is }\Phi\text{-good}\}
\]
is open and dense in $\EE^\infty$.
\end{proposition}

\begin{proof}
Fix $\Phi_0\in\EE^\infty$ and write
$K_0=H_{\Phi_0}[Z,\nu_h]$.
If $Z=\varnothing$, the claim is immediate.  Otherwise, take
$\eta\in C^\infty(M)$ such that
\[
\eta|_Z=0,\qquad
\nabla^g\eta|_Z
=\frac{\nu_h}{\Phi_0(x,\nu_h)}.
\]
Choose $\delta>0$ so that
$(x,s)\mapsto\exp_x(s\nu_h(x))$ is a tubular coordinate map
on $Z\times(-2\delta,2\delta)$.  Take
$\chi\in C_c^\infty((-2\delta,2\delta))$ with
$0\le\chi\le1$, $\chi(s)=1$ for $|s|\le\delta$, and
$\chi(s)=0$ for $|s|\ge3\delta/2$.  Define
\[
\eta(\exp_x(s\nu_h(x)))
=\frac{s\chi(s)}{\Phi_0(x,\nu_h(x))},
\]
and extend $\eta$ by $0$ outside the tubular neighborhood.
For $\Phi_t=e^{t\eta}\Phi_0$, \eqref{eq:appH-product} gives
\begin{equation}
H_{\Phi_t}[Z,\nu_h]=K_0+t.
\label{eq:appH-shift-zero-curvature}
\end{equation}
Choose arbitrarily small $t$ such that $-t$ is a regular value
of $K_0$ (Sard's theorem).  Then
\[
K_0(x)+t=0\quad\Longrightarrow\quad d(K_0)_x\ne0.
\]
Thus $h$ is $\Phi_t$-good, and $\Phi_t\to\Phi_0$ in $C^\infty$.
Finally,
\[
\Phi\longmapsto H_\Phi[Z,\nu_h]
\]
is continuous into $C^1(Z)$ by \cite[(2.7)]{JZ26}, and having
$0$ as a regular value is open on compact $Z$.  Hence
$\EE_h^{\mathrm{good}}$ is also open.
\end{proof}

\begin{proposition}[APMC moduli space and Fredholm projection]
\label{prop:appH-fixed-h-fredholm}
Fix $h\in\mathcal S_0$, a smooth closed surface $S$, integers
$q>j\ge2$, and $\alpha\in(0,1)$. Let $\EE^q$ be the open set of
positive even elliptic $C^q$ integrands. Define
\[
\begin{aligned}
\mathcal M_{h,S}(q,j,\alpha)
=\{(\Phi,[F,\nu]):\ &\Phi\in\EE^q,\ F:S\to M
\text{ is a simple two-sided }C^{j,\alpha}\text{ immersion},\\
& H_\Phi[F,\nu]=h\circ F\},
\end{aligned}
\]
where $[F,\nu]$ identifies parametrizations related by a
diffeomorphism of $S$ preserving the chosen unit normal. Then
$\mathcal M_{h,S}(q,j,\alpha)$ is a separable $C^{q-j}$ Banach
manifold, and the projection
\[
\begin{aligned}
\Pi_{h,S}:\mathcal M_{h,S}(q,j,\alpha)&\longrightarrow\EE^q,\\
(\Phi,[F,\nu])&\longmapsto\Phi
\end{aligned}
\]
is a $C^{q-j}$ Fredholm map of index zero. Moreover,
\[
\ker D\Pi_{h,S}\big|_{(\Phi,[F,\nu])}
\cong\{u\in C^{j,\alpha}(S):J_{\Phi,h}^{F}u=0\}.
\]
\end{proposition}

\begin{proof}
We apply the proof of \cite[Theorem~2.1]{Whi91b} with the PMC
modification in \cite[Theorem~32]{Whi21}. Here $g$ and $h$ are fixed,
and $\Phi$ replaces White's metric parameter. Only two changes are
needed.

First, the minimal Jacobi operator is replaced by the anisotropic
PMC Jacobi operator $J_{\Phi,h}^F$, which is self-adjoint, elliptic,
and Fredholm of index zero.

Second, \eqref{eq:appH-linear-source} verifies condition (C) in
\cite[proof of Theorem~2.1, p.~178]{Whi91b}. For
$0\ne v\in\ker J_{\Phi,h}^F$, simplicity and unique continuation
give an open set $U\subset S$ such that $F|_U$ is an embedding,
$F(U)\cap F(S\setminus U)=\varnothing$, and $v|_U\not\equiv0$.
Take $0\le\chi\in C_c^\infty(U)$ with
$\int_U\chi v^2\,\dd\mu_{F^*g}>0$ and put $\psi=\chi v$ on $U$,
extended by zero. By Lemma~\ref{lem:appH-conformal-jet} and
\eqref{eq:appH-linear-source}, a local variation $\eta\Phi$
can be chosen so that
\begin{equation}
D_\Phi\bigl(H_\Phi[F,\nu]-h\circ F\bigr)[\eta\Phi]
=\psi\quad\text{on }S.
\label{eq:appH-source-for-white}
\end{equation}
Consequently,
\[
\int_S v\,D_\Phi\bigl(H_\Phi[F,\nu]-h\circ F\bigr)
[\eta\Phi] \,\dd\mu_{F^*g}
=\int_U\chi v^2\,\dd\mu_{F^*g}>0.
\]
For finite-regularity immersions, a smooth approximation of the
local $C^1$ variation preserves this nonzero pairing, which is
White's condition (C).

These two changes allow the proof of \cite[Theorem~2.1]{Whi91b},
as adapted in \cite[Theorem~32]{Whi21}, to apply with $\Phi$ as
the parameter. This completes the proof.
\end{proof}

By Sard--Smale and the smooth-parameter argument of
\cite[Corollary~33 and Theorem~34]{Whi21},
Proposition~\ref{prop:appH-fixed-h-fredholm} gives the following.

\begin{corollary}[Generic nondegeneracy]
\label{cor:appH-fixed-h-bumpy}
For fixed $h\in\mathcal S_0$, there exists a residual set
$\mathscr B_h\subset\EE^\infty$ such that, for every
$\Phi\in\mathscr B_h$ and every smooth closed simple two-sided
$(\Phi,h)$-APMC immersion $F:S\to M$,
\begin{equation}
\operatorname{null}_{\Phi,h}(F)=\dim\ker J_{\Phi,h}^F=0.
\label{eq:appH-bumpy}
\end{equation}
\end{corollary}

\begin{remark}[Strong bumpiness]
\label{thm:strong-bumpy}

We record the following generic nondegeneracy
results for anisotropic minimal surfaces.
The first was established by White for parametric
elliptic functionals in \cite[Section~7]{Whi91b},
while the second follows by adapting the finite-cover
argument of \cite[Lemma~2.6]{Whi17} to our setting,
with the space of Riemannian metrics replaced by
the space  of elliptic integrands.

There exists a residual set
$\mathscr B_*\subset\EE^\infty$ such that every
$\Phi\in\mathscr B_*$ satisfies:
\begin{enumerate}[label=\textup{(\roman*)}]
\item Every smooth closed simple $\Phi$-minimal
immersion has no nontrivial normal Jacobi fields.

\item For every smooth closed embedded one-sided
$\Phi$-minimal surface $S$, with two-sided double
cover $\pi:\widetilde S\to S$, one has
\[
\ker J_\Phi^{\widetilde S}=\{0\}.
\]
\end{enumerate}
We call such integrands \emph{strongly bumpy}.

For (ii), the finite-cover argument of
\cite[Lemma~2.6]{Whi17} applies to the anisotropic
setting. Indeed, let $\Phi_t=e^{t\eta}\Phi$, where
$\eta=d\eta=0$ along $S$ and $\nabla_g^2\eta(\nu,\nu)\ge0$,
with strict positivity on a nonempty open set on $S$.
By \eqref{eq:appH-product}, $S$ remains
$\Phi_t$-minimal. On the two-sided double cover, differentiating
\eqref{eq:appH-product} in a normal direction $u\nu$ at the fixed
immersion gives
\[
J_{\Phi_t}^{\widetilde S}u=J_\Phi^{\widetilde S}u
+t\Phi(x,\nu)\nabla_g^2\eta(\nu,\nu)u.
\]
Indeed, $e^{t\eta}=1$ and $d(e^{t\eta})=0$ along $S$, and
$\nabla_g^2\eta(\nu,\cdot)=\nabla_g^2\eta(\nu,\nu)g(\nu,\cdot)$
there since $d\eta=0$ along $S$. The identity follows from Euler's
identity $g(D_v\widetilde\Phi,\nu)=\Phi$.
Thus, the finite-cover argument of
\cite[Lemma~2.6]{Whi17} extends to this family
of anisotropic integrands and excludes all
nontrivial Jacobi fields on $\widetilde S$
for generic $\Phi$.

\end{remark}

\begin{proposition}[Generic strong self-transversality]
\label{prop:appH-fixed-h-selftrans}
For fixed $h\in\mathcal S_0$, there exists a residual set
$\mathscr T_h\subset\EE^\infty$ such that every smooth closed
simple two-sided $(\Phi,h)$-APMC immersion is strongly
self-transverse whenever $\Phi\in\mathscr T_h$.
\end{proposition}

\begin{proof}
The conclusion is the anisotropic counterpart of
\cite[Theorem~35]{Whi21}, whose proof uses the same argument as
\cite[Theorem~17]{Whi21} for minimal immersions.  Here $g$ and
$h$ are fixed, and we vary $\Phi$ rather than White's conformal
metric parameter $\gamma\in C^\infty(M)$.

Replace the isotropic Jacobi operator by $J_{\Phi,h}^F$.
If $U\subset S$ is as in Lemma~\ref{lem:appH-conformal-jet} and
$w\in C^\infty(S)$ has $\operatorname{spt}(J_{\Phi,h}^Fw)\subset U$,
\eqref{eq:appH-linear-source} gives an $\eta\in C_c^\infty(M)$ with
\[
G_{\Phi,F}(\eta)=-J_{\Phi,h}^Fw.
\]
This replaces \cite[Proposition~7]{Whi21}. The operator
$J_{\Phi,h}^F$ is smooth, second-order elliptic, and has unique
continuation on each connected component of $S$; hence it satisfies
the hypotheses of \cite[\S10, Theorem~29]{Whi21}.
By Corollary~\ref{cor:appH-fixed-h-bumpy}, the proof of
\cite[Theorem~17]{Whi21}, as used for \cite[Theorem~35]{Whi21},
applies with $\EE^\infty$ as the parameter space and gives
$\mathscr T_h$.
\end{proof}

\begin{theorem}
\label{thm:appH-fixed-h-good-pairs}
For each fixed $h\in\mathcal S_0$, there exists a residual set
$\mathscr R_h\subset\EE^\infty$ such that every
$\Phi\in\mathscr R_h$ satisfies:
\begin{enumerate}[label=\textup{(\roman*)}]
\item $h$ is $\Phi$-good;
\item every smooth closed simple two-sided $(\Phi,h)$-APMC
immersion $F:S\to M$ satisfies
\[
\operatorname{null}_{\Phi,h}(F)=0,
\qquad F\text{ is strongly self-transverse}.
\]
\end{enumerate}
In particular, every smooth closed almost-embedded $h$-APMC
boundary $\Sigma=\partial\Omega$ is embedded and
\[
\operatorname{null}_{\Phi,h}(\Sigma)=0.
\]
\end{theorem}

\begin{proof}
By \cite[Definition~16 and the first paragraph of p.~10]{Whi21},
strong self-transversality implies self-transversality.
An almost-embedded immersion has only tangential self-contact;
thus self-transversality implies that it is embedded.
Now take
$\mathscr R_h=\EE_h^{\mathrm{good}}\cap\mathscr B_h\cap\mathscr T_h$.
Proposition~\ref{prop:appH-good-integrands},
Corollary~\ref{cor:appH-fixed-h-bumpy}, and
Proposition~\ref{prop:appH-fixed-h-selftrans} give all the conclusions.
\end{proof}

\noindent
Xiaoxiang Jiao\\
School of Mathematical Sciences, University of Chinese Academy of Sciences\\
19A Yuquan Road, Beijing, 100049, China\\
E-mail: xxjiao@ucas.ac.cn

\vspace{1.5em} 

\noindent
Wenduo Zou\\
School of Mathematical Sciences, University of Chinese Academy of Sciences\\
19A Yuquan Road, Beijing, 100049, China\\
E-mail: zouwenduo23@mails.ucas.ac.cn

\begin{thebibliography}{DDG18}

\bibitem[AFP00]{AFP00}
L.~Ambrosio, N.~Fusco, and D.~Pallara.
\emph{Functions of Bounded Variation and Free Discontinuity Problems}.
Oxford University Press, 2000.

\bibitem[All72]{All72}
W.~K.~Allard.
``On the First Variation of a Varifold''.
\emph{Annals of Mathematics} 95.3 (1972), 417--491.

\bibitem[All74]{All74}
W.~K.~Allard.
``A Characterization of the Area Integrand''.
\emph{Symposia Mathematica}, Vol.~XIV, 1974, 429--444.

\bibitem[All83]{All83}
W.~K.~Allard.
``An A Priori Estimate for the Oscillation of the Normal to a Hypersurface Whose First and Second Variation with Respect to a Parametric Elliptic Integrand is Controlled''.
\emph{Inventiones Mathematicae} 73 (1983), 287--331.

\bibitem[All86]{All86}
W.~K.~Allard.
``An Integrality Theorem and a Regularity Theorem for Surfaces Whose First Variation with Respect to a Parametric Elliptic Integrand is Controlled''.
\emph{Proceedings of Symposia in Pure Mathematics} 44 (1986), 1--28.

\bibitem[AT04]{AT04}
J.~C.~\'{A}lvarez Paiva and A.~C.~Thompson.
``Volumes on Normed and Finsler Spaces''.
In \emph{A Sampler of Riemann--Finsler Geometry}, Mathematical Sciences Research Institute Publications, vol.~50, Cambridge University Press, Cambridge, 2004, 1--48.

\bibitem[Bom82]{Bom82}
E.~Bombieri.
``Regularity theory for almost minimal currents''.
\emph{Archive for Rational Mechanics and Analysis} 78 (1982), 99--130.
DOI: \href{https://doi.org/10.1007/BF00250836}{\nolinkurl{10.1007/BF00250836}}.

\bibitem[CLS22]{CLS22}
O.~Chodosh, Y.~Liokumovich, and L.~Spolaor.
``Singular Behavior and Generic Regularity of Min--Max Minimal Hypersurfaces''.
\emph{Ars Inveniendi Analytica} (2022), Paper No. 2.

\bibitem[CM20]{CM20}
O.~Chodosh and C.~Mantoulidis.
``Minimal Surfaces and the Allen--Cahn Equation on 3-Manifolds: Index, Multiplicity, and Curvature Estimates''.
\emph{Annals of Mathematics} 191.1 (2020), 213--328.

\bibitem[DD24]{DD24}
G.~De Philippis and A.~De Rosa.
``The Anisotropic Min--Max Theory: Existence of Anisotropic Minimal and CMC Surfaces''.
\emph{Communications on Pure and Applied Mathematics} 77.7 (2024), 3184--3226.
Numbering follows the preprint, version 1.
arXiv: \href{https://arxiv.org/abs/2205.12931v1}{2205.12931v1}.

\bibitem[DDG18]{DDG18}
G.~De Philippis, A.~De Rosa, and F.~Ghiraldin.
``Rectifiability of Varifolds with Locally Bounded First Variation with Respect to Anisotropic Surface Energies''.
\emph{Communications on Pure and Applied Mathematics} 71.6 (2018), 1123--1148.

\bibitem[DDH19]{DDH19}
G.~De Philippis, A.~De Rosa, and J.~Hirsch.
``The Area Blow Up Set for Bounded Mean Curvature Submanifolds with Respect to Elliptic Surface Energy Functionals''.
\emph{Discrete and Continuous Dynamical Systems} 39.12 (2019), 7031--7056.
DOI: \href{https://doi.org/10.3934/dcds.2019243}{\nolinkurl{10.3934/dcds.2019243}}.

\bibitem[DDL24]{DDL24}
G.~De Philippis, A.~De Rosa, and Y.~Li.
\emph{Existence and Regularity of Min--Max Anisotropic Minimal Hypersurfaces}.
2024.
arXiv: \href{https://arxiv.org/abs/2409.15232v1}{2409.15232v1} [math.DG].

\bibitem[DFT26]{DFT26}
A.~De Rosa, B.~Firester, and R.~Tsiamis.
\emph{Regularity of Varifolds with Bounded Anisotropic First Variation}.
2026.
arXiv: \href{https://arxiv.org/abs/2609.20459}{2609.20459} [math.AP].

\bibitem[DH26]{DH26}
A.~De Rosa and A.~Halavati.
\emph{The Anisotropic Weyl Law and Grassmannian Equidistribution}.
2026.
arXiv: \href{https://arxiv.org/abs/2610.18599v2}{2610.18599v2} [math.DG].

\bibitem[DHW26]{DHW26}
A.~De Rosa, A.~Halavati, and L.~Wang.
\emph{Min--Max Construction of Anisotropic Minimal Surfaces with Genus Bound}.
2026.
arXiv: \href{https://arxiv.org/abs/2606.30098}{2606.30098} [math.DG].

\bibitem[De 26]{DR26}
A.~De Rosa.
\emph{Lectures on Existence and Regularity of Anisotropic Minimal Surfaces}.
2026.
arXiv: \href{https://arxiv.org/abs/2608.10275}{2608.10275} [math.AP].

\bibitem[DKS20]{DRKS20}
A.~De Rosa, S.~Kolasinski, and M.~Santilli.
``Uniqueness of Critical Points of the Anisotropic Isoperimetric Problem for Finite Perimeter Sets''.
\emph{Archive for Rational Mechanics and Analysis} 238.3 (2020), 1157--1198.

\bibitem[DP26]{DPP26}
G.~De Philippis and A.~Pigati.
``Michael--Simon Inequality for Anisotropic Energies Close to the Area via Multilinear Kakeya-Type Bounds''.
\emph{Ars Inveniendi Analytica} (2026), Paper No. 3, 33 pp.
DOI: \href{https://doi.org/10.15781/g2t81073}{\nolinkurl{10.15781/g2t81073}}.

\bibitem[DP25]{DRP25}
A.~De Rosa and A.~Pigati.
\emph{Anisotropic Min--Max via Phase Transitions}.
2025.
arXiv: \href{https://arxiv.org/abs/2512.07039}{2512.07039} [math.DG].

\bibitem[DM15]{DM15}
G.~De Philippis and F.~Maggi.
``Regularity of Free Boundaries in Anisotropic Capillarity Problems and the Validity of Young's Law''.
\emph{Archive for Rational Mechanics and Analysis} 216.2 (2015), 473--568.
DOI: \href{https://doi.org/10.1007/s00205-014-0813-2}{\nolinkurl{10.1007/s00205-014-0813-2}}.

\bibitem[DM17]{DM17}
G.~De Philippis and F.~Maggi.
``Dimensional estimates for singular sets in geometric variational problems with free boundaries''.
\emph{Journal f{\"u}r die reine und angewandte Mathematik (Crelles Journal)} 2017.725 (2017), 217--234.
DOI: \href{https://doi.org/10.1515/crelle-2014-0100}{\nolinkurl{10.1515/crelle-2014-0100}}.

\bibitem[DT22]{DT22}
A.~De Rosa and R.~Tione.
``Regularity for Graphs with Bounded Anisotropic Mean Curvature''.
\emph{Inventiones Mathematicae} 230.2 (2022), 463--507.
DOI: \href{https://doi.org/10.1007/s00222-022-01129-6}{\nolinkurl{10.1007/s00222-022-01129-6}}.

\bibitem[EG00]{EG00}
H.~Edelsbrunner and D.~R.~Grayson.
``Edgewise Subdivision of a Simplex''.
\emph{Discrete \& Computational Geometry} 24.4 (2000), 707--719.
DOI: \href{https://doi.org/10.1007/s004540010063}{\nolinkurl{10.1007/s004540010063}}.

\bibitem[FT26]{FT26}
B.~Firester and R.~Tsiamis.
\emph{The Anisotropic Michael--Simon Inequality}.
2026.
arXiv: \href{https://arxiv.org/abs/2608.31164v2}{2608.31164v2} [math.DG].

\bibitem[Gua18]{Gua18}
M.~A.~M.~Guaraco.
``Min--Max for Phase Transitions and the Existence of Embedded Minimal Hypersurfaces''.
\emph{Journal of Differential Geometry} 108.1 (2018), 91--133.

\bibitem[Ino24]{Ino24}
T.~Inoue.
``On the Gauss map of anisotropic minimal surfaces
and applications to the Morse index estimates''.
Preprint, arXiv:2412.20502, 2024.

\bibitem[JZ26]{JZ26}
X.~Jiao and W.~Zou.
\emph{Min--Max Theory for Surfaces with Prescribed Anisotropic Mean Curvature}.
2026.
arXiv: \href{https://arxiv.org/abs/2611.39318}{2611.39318} [math.DG].

\bibitem[KP05]{KP05}
M.~Koiso and B.~Palmer.
``Geometry and stability of surfaces with constant
anisotropic mean curvature''.
\emph{Indiana Univ. Math. J.} \textbf{54} (2005),
no.~6, 1817--1852.

\bibitem[Li23]{Li23}
Y.~Li.
``An Improved Morse Index Bound of Min--Max Minimal Hypersurfaces''.
\emph{Calculus of Variations and Partial Differential Equations} 62 (2023), Paper No. 179.

\bibitem[Mag12]{Mag12}
F.~Maggi.
\emph{Sets of Finite Perimeter and Geometric Variational Problems}.
Cambridge University Press, 2012.

\bibitem[MN16]{MN16}
F.~C.~Marques and A.~Neves.
``Morse Index and Multiplicity of Min--Max Minimal Hypersurfaces''.
\emph{Cambridge Journal of Mathematics} 4.4 (2016), 463--511.

\bibitem[MN21]{MN21}
F.~C.~Marques and A.~Neves.
``Morse Index of Multiplicity One Min--Max Minimal Hypersurfaces''.
\emph{Advances in Mathematics} 378 (2021), 107527.

\bibitem[Pit81]{Pit81}
J.~T.~Pitts.
\emph{Existence and Regularity of Minimal Surfaces on Riemannian Manifolds}.
Princeton University Press, 1981.

\bibitem[Ser70]{Ser70}
J.~Serrin.
``On the strong maximum principle for quasilinear second order differential inequalities''.
\emph{Journal of Functional Analysis} 5 (1970), 184--193.
DOI: \href{https://doi.org/10.1016/0022-1236(70)90024-8}{\nolinkurl{10.1016/0022-1236(70)90024-8}}.

\bibitem[Sha17]{Sha17}
B.~Sharp.
``Compactness of Minimal Hypersurfaces with Bounded Index''.
\emph{Journal of Differential Geometry} 106.2 (2017), 317--339.

\bibitem[Sim83]{Sim83}
L.~Simon.
\emph{Lectures on Geometric Measure Theory}.
Australian National University, 1983.

\bibitem[SS81]{SS81}
R.~Schoen and L.~Simon.
``Regularity of Stable Minimal Hypersurfaces''.
\emph{Communications on Pure and Applied Mathematics} 34.6 (1981), 741--797.

\bibitem[SW89]{SW89}
B.~Solomon and B.~White.
``A Strong Maximum Principle for Varifolds that are Stationary with Respect to Even Parametric Elliptic Functionals''.
\emph{Indiana University Mathematics Journal} 38.3 (1989), 683--691.

\bibitem[Whi17]{Whi17}
B.~White.
``On the Bumpy Metrics Theorem for Minimal Submanifolds''.
\emph{American Journal of Mathematics} 139.4 (2017), 1149--1155.

\bibitem[Whi21]{Whi21}
B.~White.
``Generic Transversality of Minimal Submanifolds and Generic Regularity of Two-Dimensional Area-Minimizing Integral Currents''.
\emph{Journal of Differential Geometry} 118.1 (2021), 141--168.

\bibitem[Whi87]{Whi87a}
B.~White.
``Curvature Estimates and Compactness Theorems in 3-Manifolds for Surfaces that are Stationary for Parametric Elliptic Functionals''.
\emph{Inventiones Mathematicae} 88.2 (1987), 243--256.

\bibitem[Whi91a]{Whi91a}
B.~White.
``Existence of Smooth Embedded Surfaces of Prescribed Genus that Minimize Parametric Even Elliptic Functionals on 3-Manifolds''.
\emph{Journal of Differential Geometry} 33.2 (1991), 413--443.
DOI: \href{https://doi.org/10.4310/jdg/1214446325}{\nolinkurl{10.4310/jdg/1214446325}}.



\bibitem[Whi91]{Whi91b}
B.~White.
``The Space of Minimal Submanifolds for Varying Riemannian Metrics''.
\emph{Indiana University Mathematics Journal} 40.1 (1991), 161--200.

\bibitem[Whi94]{Whi94}
B.~White.
``A Strong Minimax Property of Nondegenerate Minimal Submanifolds''.
\emph{Journal f\"ur die reine und angewandte Mathematik} 457 (1994), 203--218.

\bibitem[Zho20]{Zho20}
X.~Zhou.
``On the Multiplicity One Conjecture in Min--Max Theory''.
\emph{Annals of Mathematics} 192.3 (2020), 767--820.
arXiv: \href{https://arxiv.org/abs/1901.01173v2}{1901.01173v2}.

\bibitem[ZZ19]{ZZ19}
X.~Zhou and J.~J.~Zhu.
``Min--Max Theory for Constant Mean Curvature Hypersurfaces''.
\emph{Inventiones Mathematicae} 218.2 (2019), 441--490.

\bibitem[ZZ20]{ZZ20}
X.~Zhou and J.~J.~Zhu.
``Existence of Hypersurfaces with Prescribed Mean Curvature I---Generic Min--Max''.
\emph{Cambridge Journal of Mathematics} 8.2 (2020), 311--362.


\end{thebibliography}
\end{document}